\documentclass[a4paper,11pt]{amsart}
\usepackage[utf8]{inputenc}
\usepackage[T1]{fontenc}
\usepackage{lmodern}
\usepackage{amsmath,amssymb,amsthm,mathtools}
\usepackage[margin=2.75cm]{geometry}
\usepackage{xcolor}
\definecolor{linkblue}{rgb}{0,0,0.5}
\usepackage[colorlinks=true,linkcolor=linkblue,citecolor=linkblue,urlcolor=linkblue,hyperfootnotes=false]{hyperref}
\makeatletter
\def\@cite#1#2{\textup{[{#1\if@tempswa , #2\fi}]}}
\makeatother
\newtheorem{teorema}{Theorem}[section]
\newtheorem{proposicao}[teorema]{Proposition}
\newtheorem{corolario}[teorema]{Corollary}
\newtheorem{lema}[teorema]{Lemma}
\theoremstyle{definition}
\newtheorem{definicao}[teorema]{Definition}
\newtheorem{exemplo}[teorema]{Example}
\theoremstyle{remark}
\newtheorem{observacao}[teorema]{Remark}

\DeclareMathOperator{\Tor}{Tor}
\DeclareMathOperator{\Ext}{Ext}
\DeclareMathOperator{\Hom}{Hom}
\DeclareMathOperator{\RHom}{RHom}
\DeclareMathOperator{\Supp}{Supp}
\DeclareMathOperator{\codim}{codim}
\DeclareMathOperator{\depth}{depth}
\DeclareMathOperator{\pd}{pd}
\DeclareMathOperator{\length}{\ell}
\DeclareMathOperator{\Spec}{Spec}
\newcommand{\Lt}{\otimes^{\mathbf L}}
\newcommand{\m}{\mathfrak m}
\newcommand{\exc}{\operatorname{exc}}

\newcommand{\RGam}{\mathbf R\Gamma}

\DeclareMathOperator{\htp}{ht}

\title{Multiple intersection multiplicities over regular local rings}
\author{N. Caro-Tuesta}
\address{Department of Mathematics, Federal University of Paraíba, Brazil}
\email{napoleon.caro.tuesta@academico.ufpb.br}
\date{December 23, 2026}
\hypersetup{
  pdftitle={Multiple intersection multiplicities over regular local rings},
  pdfauthor={N. Caro-Tuesta},
  pdfkeywords={multiple Tor, intersection multiplicity, derived tensor product, Adams operations, Hilbert-Samuel multiplicity}
}

\begin{document}
\begin{abstract}
We study the Euler characteristic of the derived tensor product of several finitely generated modules over a regular local ring. For finite-length intersections of $s$ modules, a reduction formula expresses the multiple Euler characteristic as a sum of products of localized $(s-1)$-factor Euler characteristics and two-factor multiplicities. Induction on $s$ yields vanishing in excess and nonnegativity in every characteristic, as well as strict positivity for proper intersections in equal or unramified mixed characteristic.  An independent proof of vanishing in excess uses Adams operations. In these characteristics, proper intersections of arbitrary dimension satisfy a lower bound by the product of Hilbert--Samuel multiplicities. For proper finite-length intersections, isolated intersection of the tangent cones implies equality in every characteristic; the converse holds for equidimensional factors in equal characteristic. Matlis duality relates multiple Tor to multiple Ext. We construct two pairs of modules with isomorphic Tor modules in every degree for which adjoining the same third factor gives different Tor modules. For a family of regular closed immersions in a Noetherian scheme, with scheme-theoretic intersection again a regular immersion, we identify the graded algebra of multiple Tor sheaves canonically with the exterior algebra of the conormal kernel. The arguments distinguish numerical multiplicities from the derived information needed to iterate intersections.
\end{abstract}
\maketitle

\section*{Introduction}

Let $X$ be a regular integral scheme of finite type over a field, and let $V$ and $W$ be subvarieties of $X$, that is, closed integral subschemes. Let $Z$ be an irreducible component of their scheme-theoretic intersection $V\cap W=V\times_XW$. With what multiplicity should $Z$ be counted in the intersection? By Serre's dimension inequality \cite[Ch.~V, \S B.6, Thm.~3]{Ser75}, the dimension of $Z$ is at least the expected dimension $\dim X-\codim V-\codim W$. We call the difference the \emph{excess}:
\[
\exc(Z)=\codim V+\codim W-\codim Z\;\ge\;0.
\]
The intersection is \emph{proper} at $Z$ when $\exc(Z)=0$ and \emph{in excess} when $\exc(Z)>0$. One expects the multiplicity of $Z$ to be positive in the proper situation and zero in excess.

Serre defined the multiplicity $i(Z)$ of $Z$ through local algebra: localizing at the generic point $\eta_Z$ of $Z$ (and writing $\mathcal O_{X,Z}$ for $\mathcal O_{X,\eta_Z}$), one obtains a regular local ring $R$ of dimension $n=\codim Z$ and finitely generated modules $M=\mathcal O_{V,Z}$ and $N=\mathcal O_{W,Z}$ such that $M\otimes_RN$ has finite length. The multiplicity of $Z$ is $i(Z)=\chi(M,N)$, where
\[
\chi(M,N)=\sum_{i\ge0}(-1)^i\,\length_R\Tor_i^R(M,N).
\]
The first term, $\length_R(M\otimes_RN)$, is the generic length of the scheme-theoretic intersection at $Z$. The higher Tor modules supply the correction terms, and the sum ends at degree $n$. Serre proved that, in this geometric setting, $\chi$ is positive when $\exc(Z)=0$ and zero when $\exc(Z)>0$.

In local algebra, for nonzero finite modules $M,N$ over a regular local ring $(R,\m)$ of dimension $n$ such that $M\otimes_R N$ has finite length, Serre proved the dimension inequality $\dim M+\dim N\le n$. If $R$ contains a field or is of unramified mixed characteristic, he also proved nonnegativity of $\chi(M,N)$, strict positivity when $\dim M+\dim N=n$, and vanishing otherwise \cite[Ch.~V, \S B.3, B.5--B.6, Theorems~1--3]{Ser75}; see also \cite[Introduction and Theorem~3.1]{Sk}. Roberts \cite{Rob85} and Gillet--Soulé \cite[Theorem~5.4 and Corollary~5.6]{GS87} established vanishing in general, and Gabber proved nonnegativity (unpublished; see \cite{Ber97,Hoc97}). Serre's positivity conjecture asks for strict positivity in the proper case over every regular local ring. Recent preprints of OpenAI, Ma and Lau \cite{OAI,Ma26,Lau26} propose proofs in the remaining ramified case. We have not checked these proofs and do not use them in our unconditional results.

Let $M_1,\dots,M_s$ be finitely generated modules over a regular local ring $R$ of dimension $n$. Following Grothendieck \cite[III, \S6.7, (6.7.11)]{Gro63}, we define the \emph{multiple Tor modules} by
\[
\Tor_i^R(M_1,\dots,M_s)=H_i\big(F^1_\bullet\otimes_R\cdots\otimes_RF^s_\bullet\big),
\]
where $F^j_\bullet\to M_j$ are free resolutions. See also Serre's use of triple Tor in \cite[Ch.~V, \S B.6, Theorem~4]{Ser75}. The regularity of $R$ implies that $\Tor_i^R(M_1,\dots,M_s)=0$ for $i>(s-1)n$. This bound is sharp by Lemma~\ref{lema:fin}; see also Chardin \cite{Cha07}. Moreover, if the tensor product $M_1\otimes_R\cdots\otimes_RM_s$ has finite length, then so does each $\Tor_i^R(M_1,\dots,M_s)$. This hypothesis is equivalent to $\operatorname{Supp}M_1\cap\cdots\cap\operatorname{Supp}M_s\subseteq\{\m\}$.

Under this finite-length hypothesis, Serre's formula for two factors suggests defining
\[
\chi^R(M_1,\dots,M_s)=\sum_{i\ge0}(-1)^i\,\length_R\Tor_i^R(M_1,\dots,M_s).
\]
We call such a family of modules a \emph{finite-length intersection}
and $\chi^R(M_1,\dots,M_s)$ its \emph{multiple Euler characteristic}.
For $s=1$ it equals $\length_R M_1$, and for $s=2$ it is Serre's
intersection multiplicity, $\chi^R(M_1,M_2)=\chi(M_1,M_2)$. For nonzero factors with tensor product of finite length, the analogue of the excess $\exc(Z)$ is
\[
\varepsilon=\sum_{j=1}^s\codim M_j-n,
\]
where $\codim M_j=n-\dim M_j$; for $s=2$ it is $n-\dim M_1-\dim M_2$, which is $\exc(Z)$ in the geometric situation above. Serre's dimension inequality, iterated on the intersections of supports as in Lemma~\ref{lema:dim}, gives $\varepsilon\ge0$. Which properties of Serre's multiplicity survive for $s$ factors? More precisely, is $\chi^R(M_1,\dots,M_s)$ always nonnegative? Is it strictly positive in the proper case ($\varepsilon=0$), and does it vanish in the excess case ($\varepsilon>0$)?

Much of the existing literature on multiple Tor is devoted to rigidity. Over regular local rings containing a field, Chardin \cite[Theorem~1.7(i)]{Cha07} proved rigidity and also characterized the proper Cohen--Macaulay case \cite[Theorem~0.3 and Corollary~1.8]{Cha07}. Banerjee, Chardin and Holanda \cite[Theorem~2.6, Corollary~2.7 and Corollaries~4.7, 4.11]{BCH} revisit these results and establish vanishing for subfamilies and Mayer--Vietoris spectral sequences. Bhatt, Hochster and Ma \cite[Sections~3 and~6]{BHM} use multiple Tor and its associativity spectral sequences in connection with positivity. Our numerical results concern the behavior of $\chi^R$ across characteristics.

We use the derived tensor product
\[
T:=M_1\Lt\cdots\Lt M_s,\qquad H_i(T)=\Tor_i^R(M_1,\dots,M_s),
\]
to organize the numerical and homological results. Replacing intermediate derived products by their degree-zero homology generally loses information; we return to this issue below.

Our approach rests on a reduction formula (see Proposition~\ref{prop:reduction}). Given $s\ge2$ nonzero finite modules with tensor product of finite length, let
\[
W=\bigcap_{j<s}\Supp M_j,\qquad h=\dim M_s,\qquad
A=\{\mathfrak q\in W:\htp\mathfrak q=h\}.
\]
Then $A$ consists of finitely many minimal primes of $W$, and
\begin{equation}
\chi^R(M_1,\dots,M_s)=\sum_{\mathfrak q\in A}
\chi^{R_{\mathfrak q}}\bigl((M_1)_{\mathfrak q},\dots,(M_{s-1})_{\mathfrak q}\bigr)\,\cdot\chi^R(R/\mathfrak q,M_s).
\tag{$*$}\label{eq:star}
\end{equation}
The formula follows from the hyper-Tor spectral sequence, prime filtrations and the classical vanishing theorem for pairs. Unlike an iteration using only ordinary tensor products, it retains the Euler characteristics of the intermediate derived intersections at the relevant generic points. For the corresponding associativity argument for proper triple intersections of cycles, see \cite[Lemma~43.20.1]{Stacks}.

Our main results are Theorems~A, B and C below. The reduction formula~\eqref{eq:star} plays a central role in the proofs of Theorems~A and C, whereas Theorem~B gives an independent proof of vanishing in excess.

\medskip\noindent
\textbf{Theorem A} (see Theorem~\ref{teo:serre}).
Let $(R,\m)$ be regular local of dimension $n$, and let $M_1,\dots,M_s$ be nonzero finite modules with tensor product of finite length. Set $c_j=\codim_R M_j$. Then $\sum_jc_j\ge n$ and $\chi\ge0$ in every characteristic. In excess ($\sum_jc_j>n$), $\chi=0$. In the proper case ($\sum_jc_j=n$), strict positivity holds in equal or unramified mixed characteristic. If the intersection is proper and all factors are Cohen--Macaulay, the higher multiple Tor modules vanish and $\chi=\length_R(M_1\otimes_R\cdots\otimes_RM_s)$ in every characteristic.

Corollary~\ref{cor:positivity} reduces multiple positivity to positivity for pairs over any class of regular local rings closed under localization. The converse follows by adjoining copies of $R$. Hence the recent positivity preprints, if taken as input, would also give strict positivity for proper intersections of several modules in every characteristic.

\medskip\noindent
\textbf{Theorem B} (see Theorem~\ref{teo:adams}).
Under the hypotheses of Theorem~A, the vanishing in excess also follows directly from Gillet--Soulé Adams operations and their weight decomposition, independently of the reduction formula.

\medskip\noindent
\textbf{Theorem C} (see Theorem~\ref{teo:lower-general}).
Let $R$ be a regular local ring of dimension $n$ containing a field or of unramified mixed characteristic. Let $M_1,\dots,M_s$ be nonzero finite modules with $M=\bigotimes_jM_j$ of dimension $d$ and $\sum_j\codim_R M_j=n-d$. Then
\[
\chi_d^R(M_1,\dots,M_s):=\sum_i(-1)^i e_d^R\big(\Tor_i^R(M_1,\dots,M_s)\big)
\ge\prod_j e_R(M_j).
\]
Here $e_d$ is Hilbert--Samuel multiplicity in dimension $d$, extended by zero to modules of smaller dimension. This extends the lower bound for pairs of Serre and Skalit \cite[Theorem~A]{Sk}; the proof uses the reduction formula, prime filtrations and simultaneous superficial sections. Corollary~\ref{cor:quantitative-reduction} reduces the unrestricted quantitative problem to proper finite-length pairs. In the ramified case the required estimate is stronger than strict positivity.

For graded modules over a standard polynomial ring that intersect properly with finite-length tensor product, the graded Bézout identity (Corollary~\ref{cor:bezout}) gives equality. Theorem~\ref{teo:tangent} extends this conclusion to local modules in every characteristic when their associated graded modules have finite-length tensor product. The converse for equidimensional factors in equal characteristic extends Skalit's two-factor criterion via the diagonal.

The derived formulation also gives the dual descriptions of $\chi$ in Theorem~\ref{teo:serreext} and Corollary~\ref{cor:gor}, the extremal degrees of multiple Ext in Theorem~\ref{teo:ext-extremes}, and its nonvanishing interval for finite-length coefficients in Theorem~\ref{teo:rigidez}. The nonvanishing interval follows from rigidity, which we recover from the completed diagonal construction. Proposition~\ref{ex:identical-intermediate} exhibits modules $M,N,N'$ over $k[[x,y,z]]$ with $\Tor_i(M,N)\cong\Tor_i(M,N')$ for every $i$, but different Tor after adjoining the residue field. Thus even the complete list of intermediate Tor modules is insufficient to determine the subsequent Tor modules, whereas it does determine the final Euler characteristic through the reduction formula.

\medskip\noindent\textbf{Geometric interpretation.}
Consider $s$ subvarieties $V_1,\dots,V_s$ of a regular integral scheme $X$ of finite type over a field, with an irreducible component $Z$ of their scheme-theoretic intersection. Localizing at its generic point, put $R=\mathcal O_{X,Z}$ and $M_j=\mathcal O_{V_j,Z}$. The excess is $\exc(Z)=\sum_j\codim_X V_j-\codim_X Z$, and the ordinary tensor product has finite length. Our numerical multiplicity at $Z$ is $i(Z)=\chi^R(M_1,\dots,M_s)$. Theorem~A gives $i(Z)>0$ in the proper case and $i(Z)=0$ in excess, as in Serre's two-factor situation. The vanishing also applies to regular local rings of mixed characteristic.

Suppose now that the $V_j\hookrightarrow X$ are regular closed immersions and that their scheme-theoretic intersection $Z\hookrightarrow X$ is also a regular immersion. The kernel of the surjection of conormal bundles
\[
\bigoplus_j (\mathcal I_j/\mathcal I_j^2)|_Z\longrightarrow
\mathcal I_Z/\mathcal I_Z^2
\]
determines the graded algebra of multiple Tor sheaves (see Theorem~\ref{teo:global-excess}). This is a version over arbitrary Noetherian schemes, with its graded-algebra structure made explicit, of the formula of Scala \cite[Theorem~3.7]{Scala} and Finegan \cite[Theorem~3.3]{Finegan} for local complete intersection subvarieties of a smooth variety in characteristic zero. It does not assert global formality of the derived intersection; compare \cite{Ful,ACH19}.

Our numerical results build on the classical theory of pairs, using both the diagonal construction and Adams operations.

After fixing notation in Section~\ref{sec:conv}, we establish the functorial properties of multiple Tor and its reduction to the diagonal in Section~\ref{sec:func}. The numerical theory, including the reduction formula, the Cohen--Macaulay criterion, the diagonal lower bound and the tangent-cone criterion, is developed in Section~\ref{sec:serre}. The inclusion--exclusion complexes constructed there are used in Section~\ref{sec:matlis} to study multiple Ext and Matlis duality. In Section~\ref{sec:ext} we obtain the dual intersection formula, give the counterexamples, revisit vanishing via Adams operations and extend the multiplicity estimate to arbitrary intersection dimension. We conclude with the geometric interpretation and further questions in Sections~\ref{sec:geom} and~\ref{sec:abertas}.

\section{Conventions}\label{sec:conv}

Rings are commutative with identity and, from Section~\ref{sec:serre} onward, Noetherian. A finite module means a finitely generated module. For modules $M_1,\dots,M_s$ and free resolutions $F^j_\bullet\to M_j$, the multiple Tor modules, introduced by Grothendieck \cite[III, \S6.7, (6.7.11)]{Gro63} and studied, for example, in \cite{BCH,BHM}, are defined by
\[
\Tor^R_i(M_1,\dots,M_s):=H_i(F^1_\bullet\otimes_R\cdots\otimes_R F^s_\bullet).
\]
We write $\Lt$ for the derived tensor product in $D(R)$. Equivalently (see Proposition~\ref{prop:derivado}), $\Tor^R_i(M_1,\dots,M_s)\cong H_i(M_1\Lt\cdots\Lt M_s)$; resolutions are only a way to compute this complex, and one may take this equality as the definition. 

We use cohomological indexing for complexes: a complex has differentials of cohomological degree $+1$; we write $H_i(C):=H^{-i}(C)$ and $C[a]^i:=C^{i+a}$, with differential $(-1)^ad_C$, so a free resolution $F_\bullet\to M$ with $F_i$ in homological degree $i$ is the complex with $F_i$ in cohomological degree $-i$, and $\Ext^{i}(C;N)=\Hom_{D(R)}(C,N[i])$. 

The number of factors is $s\ge1$ (the intersection statements concern $s\ge2$). The empty derived tensor product is $R$. For $r\ge1$, write $[r]=\{1,\dots,r\}$. For a complex $C$, set $\Supp C=\bigcup_i\Supp H_i(C)$. We write $\kappa=R/\m$ for the residue field of a local ring (or $k$ when it also serves as a coefficient field). For finite modules over a regular local ring, the multiple Euler characteristic from the Introduction is defined whenever $\length_R(M_1\otimes_R\cdots\otimes_R M_s)<\infty$. We write $\chi^R$ when the base ring needs to be specified and $\chi$ when it is clear from the context. For a regular local ring $R$ of dimension $n$, one has $\htp\mathfrak p+\dim R/\mathfrak p=n$ for every prime $\mathfrak p$. Thus, for a nonzero finite $R$-module $M$, we put $\codim_R M:=n-\dim M$, equivalently the minimum height of a prime in $\Supp M$. We omit the subscript $R$ in $\codim$, $\length$, $\Tor$ and similar notation when the base ring is clear.

\section{Functoriality and the derived setting}\label{sec:func}

\begin{proposicao}\label{prop:derivado}
Let $F^j_\bullet\to M_j$ be flat resolutions.
The complex $F^1_\bullet\otimes_R\cdots\otimes_R F^s_\bullet$
represents the derived tensor product
\[
T:=M_1\Lt\cdots\Lt M_s
\]
in $D^-(R)$. Consequently, for every $i\ge0$, there is a
natural isomorphism
\[
\Tor_i^R(M_1,\dots,M_s)
\cong H_i(M_1\Lt\cdots\Lt M_s).
\]
\end{proposicao}

\begin{proof}
A complex of flat modules concentrated in nonnegative
homological degrees is K-flat
(see \cite[Propositions~5.2 and~5.4(c)--(d)]{Spa88}).
The tensor product of K-flat complexes is again K-flat
\cite[Proposition~5.4(a)]{Spa88}.
Thus, by \cite[Proposition~6.5(a)]{Spa88}, the tensor
product of the resolutions $F^j_\bullet$ represents
$M_1\Lt\cdots\Lt M_s$, independently of the chosen
resolutions.

For free resolutions, independence can also be
established by the homotopy argument in
\cite[Remark~4.1]{BCH}, which applies equally
to projective resolutions.
See \cite[Section~3]{BHM} for the formulation
of multiple Tor using flat complexes.
\end{proof}

\begin{corolario}\label{cor:prop}
The following statements hold:
\begin{enumerate}
\item[\textup{(a)}] \emph{Functoriality.}
The assignment
\[
(M_1,\dots,M_s)\longmapsto\Tor_i^R(M_1,\dots,M_s)
\]
is functorial, additive in each variable, and symmetric
under permutations. Moreover,
\[
\Tor_0^R(M_1,\dots,M_s)
\cong M_1\otimes_R\cdots\otimes_R M_s.
\]

\item[\textup{(b)}] \emph{Long exact sequence in each variable.}
Given a short exact sequence
\[
0\longrightarrow M_1'\longrightarrow M_1
\longrightarrow M_1''\longrightarrow0,
\]
there is a natural long exact sequence
\begin{multline*}
\cdots\longrightarrow\Tor_i^R(M_1',M_2,\dots,M_s)
\longrightarrow\Tor_i^R(M_1,M_2,\dots,M_s)\\
\longrightarrow\Tor_i^R(M_1'',M_2,\dots,M_s)
\longrightarrow\Tor_{i-1}^R(M_1',M_2,\dots,M_s)
\longrightarrow\cdots.
\end{multline*}
The analogous sequence exists in each of the other
variables.

\item[\textup{(c)}] \emph{Simultaneous derivation.}
The multiple Tor modules are the homology functors
of the simultaneously derived tensor product
multifunctor
\[
(M_1,\dots,M_s)\longmapsto
M_1\otimes_R\cdots\otimes_R M_s,
\]
computed by taking resolutions in all variables.

\item[\textup{(d)}] \emph{Iteration.}
In general, the multiple Tor modules
$\Tor_i^R(M_1,M_2,M_3)$ cannot be identified with
$\Tor_i^R(M_1,M_2\otimes_R M_3)$ for all $i>0$.
There is, however, a first-quadrant hyper-Tor
spectral sequence
\[
E^2_{p,q}
=\Tor_p^R(M_1,\Tor_q^R(M_2,M_3))
\Longrightarrow\Tor_{p+q}^R(M_1,M_2,M_3).
\]
In particular, if $\Tor_q^R(M_2,M_3)=0$ for every
$q>0$, then there are natural isomorphisms
\[
\Tor_i^R(M_1,M_2,M_3)
\cong\Tor_i^R(M_1,M_2\otimes_R M_3)
\]
for every $i\ge0$.

\item[\textup{(e)}] \emph{Flat base change.}
If $S\to R$ is a flat ring homomorphism and
$M_1,\dots,M_s$ are $S$-modules, then there are
natural isomorphisms of $R$-modules
\[
\begin{aligned}
&\Tor_i^R(M_1\otimes_S R,\dots,M_s\otimes_S R)\cong
\Tor_i^S(M_1,\dots,M_s)\otimes_S R
\end{aligned}
\]
for every $i\ge0$.
\end{enumerate}
\end{corolario}

\begin{proof}
The derived description in Proposition~\ref{prop:derivado}
gives functoriality, additivity in each variable, and
symmetry under permutations. The identification of
$\Tor_0^R(M_1,\dots,M_s)$ with the ordinary tensor
product follows from the right exactness of the
tensor product in each variable. The same proposition
also gives the simultaneous derivation asserted
in \textup{(c)}.

Given the short exact sequence in \textup{(b)},
tensoring the associated distinguished triangle
\[
M_1'\longrightarrow M_1\longrightarrow M_1''
\longrightarrow M_1'[1]
\]
with $M_2\Lt\cdots\Lt M_s$ and taking homology
gives the desired long exact sequence.
By symmetry, the same argument applies in each
of the other variables.

Associativity of the derived tensor product gives
\[
M_1\Lt M_2\Lt M_3
\simeq M_1\Lt(M_2\Lt M_3).
\]
Since the homology modules of the inner complex
are $\Tor_q^R(M_2,M_3)$, the hyper-Tor spectral
sequence yields
\[
E^2_{p,q}
=\Tor_p^R(M_1,\Tor_q^R(M_2,M_3))
\Longrightarrow
\Tor_{p+q}^R(M_1,M_2,M_3).
\]
This is a special case of Grothendieck's associativity
spectral sequence
\cite[III, Proposition~6.8.2 and Corollary~6.8.3]{Gro63};
see also \cite[Proposition~1.4]{Cha07},
\cite[Proposition~2.3]{BCH}, and
\cite[Discussion~3.1]{BHM}.
The spectral sequence lies in the first quadrant
and has differentials of bidegree $(-r,r-1)$ on
page $r$. If $\Tor_q^R(M_2,M_3)=0$ for every $q>0$,
the spectral sequence is concentrated in the row
$q=0$ and hence degenerates at the second page,
giving the asserted natural isomorphisms.
The failure of iteration using the ordinary
tensor product in general is illustrated in
Example~\ref{ex:delta} below.

Finally, let $S\to R$ be flat and choose free
resolutions $F^j_\bullet\to M_j$ over $S$.
The complexes $F^j_\bullet\otimes_S R$ are free
resolutions of $M_j\otimes_S R$ over $R$.
There is a natural isomorphism of complexes
of $R$-modules
\[
\begin{aligned}
&(F^1_\bullet\otimes_S R)\otimes_R\cdots
\otimes_R(F^s_\bullet\otimes_S R)\\
&\qquad\cong
(F^1_\bullet\otimes_S\cdots\otimes_S F^s_\bullet)
\otimes_S R.
\end{aligned}
\]
Since homology commutes with the flat functor
$-\otimes_S R$, taking homology gives
the isomorphisms in \textup{(e)}.
This is the affine module case of Grothendieck's
flat base change theorem
\cite[III, Proposition~6.9.2]{Gro63};
see also \cite[Proposition~1.5]{Cha07} and
\cite[Proposition~2.4]{BCH}.
\end{proof}

\begin{exemplo}[Simultaneous versus single-variable derivation]
\label{ex:delta}
Let $k$ be a field and let $R=k[[x]]$, identifying $k$
with the residue field $R/(x)$. Since $R$ is the unit
of the derived tensor product, we have
\[
\Tor_1^R(R,k,k)\cong\Tor_1^R(k,k)\cong k\neq0,
\]
although $R$ is free. Every epimorphism onto $R$
splits, and its image under $\Tor_1^R(-,k,k)$ is
therefore a split epimorphism onto the nonzero
module $k$. In particular, $\Tor_1^R(-,k,k)$ is
not effaceable by epimorphisms.

Thus, in general, the functors
$\Tor_i^R(-,M_2,\dots,M_s)$ cannot be identified
with the left derived functors of
$\Tor_0^R(-,M_2,\dots,M_s)$ in the first variable.
The appropriate notion is simultaneous derivation
(see Corollary~\ref{cor:prop}\textup{(c)}).

The same example also illustrates the failure of
iteration through ordinary tensor products. Indeed,
Lemma~\ref{lema:fin} gives
$\Tor_2^R(k,k,k)\cong k$, whereas
\[
\Tor_2^R(k,k\otimes_R k)
\cong\Tor_2^R(k,k)=0.
\]
\end{exemplo}

\begin{proposicao}[Reduction to the diagonal]\label{prop:diag}
Let $k$ be a field and let $R$ be a $k$-algebra. Put
$S:=R^{\otimes_k s}$ and regard $R$ as an $S$-module
via the multiplication map $\mu\colon S\to R$.
Given $R$-modules $M_1,\dots,M_s$, set
\[
P:=M_1\otimes_k\cdots\otimes_k M_s,
\]
with its natural $S$-module structure.
Then, for every $i\ge0$, there is a natural
isomorphism of $R$-modules
\[
\Tor_i^R(M_1,\dots,M_s)\cong\Tor_i^S(P,R),
\]
where $R$ acts on $\Tor_i^S(P,R)$ through the
second argument.
\end{proposicao}

\begin{proof}
Choose projective resolutions $F^j_\bullet\to M_j$
over $R$. Tensor products over $k$ of projective
$R$-modules are projective over $S$, and the
Künneth formula over the field $k$ shows that
\[
F^1_\bullet\otimes_k\cdots\otimes_k F^s_\bullet
\]
is a projective resolution of $P$ over $S$.
For arbitrary $R$-modules $A_1,\dots,A_s$, the
balancing relations give a natural isomorphism
of $R$-modules
\[
(A_1\otimes_k\cdots\otimes_k A_s)\otimes_S R
\cong A_1\otimes_R\cdots\otimes_R A_s.
\]
Applying this isomorphism degreewise to the above
resolution and taking homology gives the desired
result.
\end{proof}

\begin{observacao}\label{obs:diagcompleto}
Suppose that $R$ is a complete regular local ring
with a coefficient field $k$, so that
$R\cong k[[x_1,\dots,x_n]]$. For finite $R$-modules,
Proposition~\ref{prop:diag} has a completed analogue
in which $S$ and $P$ are formed using the completed
tensor product $\widehat\otimes_k$ in place of
$\otimes_k$. In this case, $S$ is again a regular
local ring.

For two factors, this is Serre's diagonal reduction
\cite[Ch.~V, \S B.2, V-11, p.~134]{Ser75}.
The corresponding construction for several factors
is used by Chardin \cite[proof of Theorem~1.7]{Cha07}
and by Banerjee, Chardin and Holanda
\cite[proof of Theorem~2.6]{BCH}.
It allows us to apply results for ordinary Tor to
multiple Tor whenever their hypotheses are satisfied
by the pair $(P,R)$ over $S$.

The construction with a coefficient field is specific
to equal characteristic. See Lemma~\ref{lema:tensorcompl}
for the completed tensor product construction and the
proof of Proposition~\ref{prop:diag-equal} for the resulting
diagonal isomorphism.
\end{observacao}

\section{Multiple intersection multiplicities}\label{sec:serre}

We first recall two basic properties of multiple Tor.

\begin{lema}[Homological bound and support]\label{lema:fin}
Let $(R,\m,\kappa)$ be a regular local ring of dimension $n$,
of arbitrary characteristic, and let $M_1,\dots,M_s$ be
finitely generated $R$-modules. The following statements hold:
\begin{enumerate}
\item[\textup{(a)}]
$\Tor_i^R(M_1,\dots,M_s)=0$ for $i>(s-1)n$.
Moreover, this bound is sharp:
\[
\Tor_{(s-1)n}^R(\kappa,\dots,\kappa)\cong\kappa.
\]
\item[\textup{(b)}]
If $\length_R(M_1\otimes_R\cdots\otimes_R M_s)<\infty$,
then each $\Tor_i^R(M_1,\dots,M_s)$ has finite length.
\end{enumerate}
\end{lema}

\begin{proof}
Choose finite free resolutions of $M_1,\dots,M_{s-1}$
of length at most $n$. Their tensor product is a bounded
complex of free modules representing
$M_1\Lt\cdots\Lt M_{s-1}$. Tensoring it with $M_s$,
placed in degree zero, therefore computes the full
derived tensor product. The resulting complex is
concentrated in homological degrees $0,\dots,(s-1)n$,
which proves the bound.

To see that the bound is sharp, let
$K=K(x_1,\dots,x_n;R)$ be the Koszul complex on a regular
system of parameters of $R$. Since $K$ resolves $\kappa$,
the complex
\[
K^{\otimes_R(s-1)}\otimes_R\kappa
\]
represents the derived tensor product of $s$ copies
of $\kappa$. Its differentials are zero, and its term
in homological degree $i$ has dimension
$\binom{(s-1)n}{i}$ over $\kappa$. Consequently,
\[
\kappa\Lt\cdots\Lt\kappa
\simeq
\bigoplus_{i=0}^{(s-1)n}
\kappa[i]^{\oplus\binom{(s-1)n}{i}}
\]
in $D(R)$. In particular,
\[
\Tor_i^R(\kappa,\dots,\kappa)
\cong\kappa^{\oplus\binom{(s-1)n}{i}}
\quad\text{for }0\le i\le(s-1)n.
\]
For $i=(s-1)n$ the binomial coefficient equals $1$, so
$\Tor^R_{(s-1)n}(\kappa,\dots,\kappa)\cong\kappa\neq0$,
and the bound is sharp.

For \textup{(b)}, localization commutes with derived
tensor products, so
\[
\Supp\Tor_i^R(M_1,\dots,M_s)
\subseteq\bigcap_{j=1}^s\Supp M_j
=\Supp(M_1\otimes_R\cdots\otimes_R M_s).
\]
Under the finite-length hypothesis, this support is
contained in $\{\m\}$. Since each Tor module is finitely
generated, it has finite length.
\end{proof}

\begin{observacao}
Both the bound and its sharpness in \textup{(a)}
are stated after Corollary~1.3 of \cite{Cha07}
and Corollary~2.2 of \cite{BCH}.
The argument above shows that they hold without
an equicharacteristic assumption and also gives
the complete computation of multiple Tor for
residue-field factors.
\end{observacao}

Recall from Lemma~\ref{lema:fin} that, if the tensor product
$M_1\otimes_R\cdots\otimes_R M_s$ has finite length, then each
$\Tor_i^R(M_1,\dots,M_s)$ has finite length and vanishes
for $i>(s-1)n$.

\begin{definicao}[Multiple Euler characteristic]
The \emph{multiple Euler characteristic} of a finite-length
intersection $M_1,\dots,M_s$ is
\[
\chi^R(M_1,\dots,M_s):=
\sum_{i=0}^{(s-1)n}(-1)^i\,
\length_R\Tor_i^R(M_1,\dots,M_s).
\]
For $s=1$, this is the length of $M_1$, and for $s=2$ it is
Serre's intersection multiplicity.

More generally, if $A$ is a Noetherian local ring and
$N_1,\dots,N_s$ are finite $A$-modules of finite projective
dimension whose tensor product has finite length, we define
$\chi^A(N_1,\dots,N_s)$ by the same alternating sum, taken
over all $i\ge0$. The sum is finite because
$\Tor_i^A(N_1,\dots,N_s)=0$ for
$i>\sum_{j<s}\pd_A N_j$, and each multiple Tor module
has finite length by the support argument in the proof of
Lemma~\ref{lema:fin}\textup{(b)}, which applies verbatim over $A$.
\end{definicao}

\subsection{The reduction formula and the multiple intersection theorem}

\begin{lema}[Dimension inequality]\label{lema:dim}
Let $(R,\m)$ be a regular local ring of dimension $n$.
Given prime ideals $\mathfrak p_1,\dots,\mathfrak p_s$
of $R$, every prime $\mathfrak q$ minimal over their
sum satisfies
\[
\htp\mathfrak q\le\sum_j\htp\mathfrak p_j.
\]
Consequently, if $M_1,\dots,M_s$ are nonzero finite
$R$-modules and $M=\bigotimes_j M_j$, then
\[
\sum_j\codim_R M_j\ge\codim_R M.
\]
In particular, if $M$ has finite length, then
\[
\sum_j\codim_R M_j\ge n.
\]
\end{lema}

\begin{proof}
The case $s=1$ is immediate. For $s=2$, the inequality
is Serre's theorem on heights
\cite[Ch.~V, \S B.6, Theorem~3]{Ser75}.

For $s\ge3$, choose a prime $\mathfrak r$ minimal
over $\mathfrak p_1+\cdots+\mathfrak p_{s-1}$
and contained in $\mathfrak q$.
The minimality of $\mathfrak q$ over the full sum
implies that it is also minimal over
$\mathfrak r+\mathfrak p_s$. The two-prime inequality
and induction give
\[
\htp\mathfrak q
\le\htp\mathfrak r+\htp\mathfrak p_s
\le\sum_{j=1}^s\htp\mathfrak p_j.
\]

Now choose, for each $j$, a prime
$\mathfrak p_j\in\Supp M_j$ of height $\codim_R M_j$,
and let $\mathfrak q$ be a prime minimal over their sum.
Since $\mathfrak q\supseteq\mathfrak p_j$ and
$\Supp M_j$ is closed under specialization,
$\mathfrak q\in\Supp M_j$ for every $j$.
Hence, by Nakayama's lemma,
\[
\mathfrak q\in\bigcap_{j=1}^s\Supp M_j=\Supp M.
\]
In particular, $M\ne0$, and we obtain
\[
\codim_R M\le\htp\mathfrak q
\le\sum_j\codim_R M_j.
\]
If $M$ has finite length, then $\Supp M=\{\m\}$
and $\codim_R M=n$.
\end{proof}

\begin{lema}[Additivity]\label{lema:addchi}
Over a regular local ring $R$ of dimension $n$,
the multiple Euler characteristic is additive in
each variable. More precisely, if
\[
0\longrightarrow M'\longrightarrow M\longrightarrow M''
\longrightarrow0
\]
is a short exact sequence of finite $R$-modules and
$N_2,\dots,N_s$ are finite $R$-modules such that
$M\otimes_R N_2\otimes_R\cdots\otimes_R N_s$
has finite length, then
\[
\chi^R(M,N_2,\dots,N_s)
=\chi^R(M',N_2,\dots,N_s)+\chi^R(M'',N_2,\dots,N_s).
\]
The analogous identity holds in every other variable.
\end{lema}

\begin{proof}
The supports of $M'$ and $M''$ are contained in
$\Supp M$. Since
\[
\Supp(M'\otimes_R N_2\otimes_R\cdots\otimes_R N_s)
=\Supp M'\cap\bigcap_{j=2}^s\Supp N_j,
\]
and similarly for $M$ and $M''$, the tensor products
of $M'$ and $M''$ with the remaining factors also
have finite length.

Consider the long exact sequence of
Corollary~\ref{cor:prop}\textup{(b)}.
By Lemma~\ref{lema:fin}, all the Tor modules occurring
in this sequence have finite length and vanish outside
the range $0\le i\le(s-1)n$. Thus the sequence has
only finitely many nonzero terms, and the alternating
sum of their lengths along the sequence is zero.
This gives the displayed identity.
By symmetry, the same argument applies in every
other variable.
\end{proof}

\begin{proposicao}[Reduction to local Euler characteristics and pairs]
\label{prop:reduction}
Let $(R,\m)$ be a regular local ring of dimension $n$,
and let $M_1,\dots,M_s$ be nonzero finite $R$-modules
with tensor product of finite length, where $s\ge2$. Put
\[
W=\bigcap_{j<s}\Supp M_j,\qquad h=\dim M_s,\qquad
A=\{\mathfrak q\in W:\htp\mathfrak q=h\}.
\]
Every prime in $W$ has height at least $h$, and $A$
consists of finitely many minimal primes of $W$.
Moreover,
\begin{equation}\label{eq:reduction}
\chi^R(M_1,\dots,M_s)=\sum_{\mathfrak q\in A}
\chi^{R_{\mathfrak q}}
\bigl((M_1)_{\mathfrak q},\dots,(M_{s-1})_{\mathfrak q}\bigr)
\cdot\chi^R(R/\mathfrak q,M_s).
\end{equation}
All terms on the right are well defined, and the sum
is understood to be zero when $A=\varnothing$.
\end{proposicao}

\begin{proof}
Let $\mathfrak q\in W$. Since $W$ is closed under
specialization, $V(\mathfrak q)\subseteq W$, and hence
the supports of $R/\mathfrak q$ and $M_s$ meet only
at $\m$. Serre's dimension inequality
\cite[Ch.~V, \S B.6, Theorem~3]{Ser75} gives
\[
\dim R/\mathfrak q+h\le n,
\]
so $\htp\mathfrak q\ge h$. It follows that every
prime in $A$ is minimal in $W$. Since $W$ is closed
in the Noetherian space $\Spec R$, the set $A$ is finite.

For $\mathfrak q\in A$, minimality in $W$ implies
that the common support of the localized modules
$(M_1)_{\mathfrak q},\dots,(M_{s-1})_{\mathfrak q}$
consists of the closed point of $\Spec R_{\mathfrak q}$.
Their tensor product therefore has finite length.
In particular, all the terms in \eqref{eq:reduction}
are well defined.

Set $Y=M_1\Lt\cdots\Lt M_{s-1}$. Consider the
hyper-Tor spectral sequence
\[
E^2_{p,q}=\Tor_p^R(H_q(Y),M_s)
\Longrightarrow H_{p+q}(Y\Lt M_s).
\]
This spectral sequence is bounded because $Y$ is
perfect and $R$ has finite global dimension.
Since localization commutes with derived tensor products,
$\Supp H_q(Y)\subseteq W$. Thus the support of
$\Tor_p^R(H_q(Y),M_s)$ is contained in
$W\cap\Supp M_s=\{\m\}$, and all the second-page
terms have finite length.

The alternating sum of lengths with respect to the
total degree $p+q$ is preserved from the second page
to the abutment. Consequently,
\[
\chi^R(M_1,\dots,M_s)
=\sum_i(-1)^i\chi^R(H_i(Y),M_s).
\]

Choose a prime filtration of each finite module
$H_i(Y)$. Every prime occurring in such a filtration
belongs to $W$. The factors $R/\mathfrak q$ with
$\htp\mathfrak q>h$ contribute zero by Serre's vanishing
theorem, extended independently to all regular local
rings by Roberts \cite[Theorem~1]{Rob85} and by
Gillet and Soul\'e \cite[Corollary~5.6]{GS87}, since
\[
\dim R/\mathfrak q+\dim M_s<n.
\]

For $\mathfrak q\in A$, localizing the prime filtration
at $\mathfrak q$ leaves only factors isomorphic to
the residue field of $R_{\mathfrak q}$, because
$\mathfrak q$ is minimal in $W$. Thus the number
of occurrences of $R/\mathfrak q$ in the filtration
is precisely $\length_{R_{\mathfrak q}}
H_i(Y_{\mathfrak q})$. By additivity
(Lemma~\ref{lema:addchi}), we obtain
\[
\chi^R(H_i(Y),M_s)=
\sum_{\mathfrak q\in A}
\length_{R_{\mathfrak q}}H_i(Y_{\mathfrak q})\,
\chi^R(R/\mathfrak q,M_s).
\]

Substituting this expression into the alternating
sum above and using compatibility of localization
with derived tensor products, we recognize
\[
\sum_i(-1)^i
\length_{R_{\mathfrak q}}H_i(Y_{\mathfrak q})
=
\chi^{R_{\mathfrak q}}
\bigl((M_1)_{\mathfrak q},\dots,
(M_{s-1})_{\mathfrak q}\bigr).
\]
This gives the desired formula.
\end{proof}

The argument above parallels the spectral-sequence proof
of associativity for proper triple intersections of cycles
(see \cite[Tag~0B1L]{Stacks}). The use of prime filtrations
allows us to work with arbitrary finite modules, while
the classical vanishing theorem for pairs eliminates
the terms corresponding to primes of height greater
than $h$.

\begin{lema}[Acyclicity]\label{lema:acyclic}
Let $(B,\mathfrak n)$ be a Noetherian local ring and let
\[
0\longrightarrow F_c\longrightarrow\cdots
\longrightarrow F_0\longrightarrow0
\]
be a complex of finite free $B$-modules, where
$c\le\depth B$. If its homology modules have finite
length in positive degrees, then they vanish in
those degrees.
\end{lema}

\begin{proof}
This is the free-module case of the Peskine--Szpiro
acyclicity lemma \cite[Corollary~1.9]{PS73}.
We give a direct proof.

Recall that a finite module of positive depth has
no nonzero submodule of finite length. Indeed, such
a submodule would contain a nonzero element annihilated
by $\mathfrak n$, contradicting the positive depth
of the ambient module.

We may assume that $c>0$, since the case $c=0$ is
immediate. As $\depth B\ge c>0$, the free module
$F_c$ has no nonzero submodule of finite length.
Consequently, $H_c(F_\bullet)=0$.

Suppose now that $1\le i<c$ and that
$H_j(F_\bullet)=0$ for every $j>i$. Put
$B_i=\operatorname{im}(F_{i+1}\to F_i)$.
If $B_i\ne0$, the exact sequence
\[
0\longrightarrow F_c\longrightarrow\cdots
\longrightarrow F_{i+1}\longrightarrow B_i
\longrightarrow0
\]
is a free resolution of $B_i$ of length at most
$c-i-1$. Successive applications of the depth lemma
give
\[
\depth B_i\ge\depth B-(c-i-1)\ge i+1.
\]
Applying the depth lemma once more to the exact sequence
\[
0\longrightarrow B_i\longrightarrow F_i
\longrightarrow F_i/B_i\longrightarrow0,
\]
we obtain $\depth(F_i/B_i)\ge i$.
The same inequality holds when $B_i=0$, since $F_i$
is free, with the usual convention $\depth(0)=+\infty$.

Thus $F_i/B_i$ has no nonzero submodule of finite
length. Since $H_i(F_\bullet)$ is a submodule of
$F_i/B_i$ of finite length, it must vanish.
Descending induction completes the proof.
\end{proof}

\begin{proposicao}[Proper Cohen--Macaulay intersections]
\label{prop:cm-general}
Let $(R,\m)$ be a regular local ring of dimension $n$
and let $M_1,\dots,M_s$ be nonzero finite $R$-modules.
Put $M=\bigotimes_{j=1}^s M_j$ and $c=\codim_R M$.
The following conditions are equivalent:
\begin{enumerate}
\item[\textup{(a)}]
Each $M_j$ is Cohen--Macaulay and
$\sum_j\codim_R M_j=c$.

\item[\textup{(b)}]
The module $M$ is Cohen--Macaulay and
$\Tor_i^R(M_1,\dots,M_s)=0$ for every $i>0$.

\item[\textup{(c)}]
$\sum_j\pd_R M_j=c$.
\end{enumerate}
Under these equivalent conditions,
\[
M_1\Lt\cdots\Lt M_s\simeq M.
\]
\end{proposicao}

\begin{proof}
Note first that $M\ne0$ by Nakayama's lemma, since
the tensor product of the nonzero vector spaces
$M_j/\m M_j$ over $R/\m$ is nonzero.

Assume (a). By the Auslander--Buchsbaum formula,
$\pd_R M_j=\codim_R M_j$ for every $j$.
Choose a finite free resolution of each $M_j$ of
length $\pd_R M_j$. Their total tensor product $F$
is a finite free complex of length
\[
\sum_j\pd_R M_j=\sum_j\codim_R M_j=c,
\]
with $H_0(F)=M$ and
$H_i(F)\cong\Tor_i^R(M_1,\dots,M_s)$ for every $i\ge0$.

Suppose that some positive homology module of $F$
is nonzero. Since
$\bigcup_{i>0}\Supp H_i(F)$ is a nonempty finite
union of closed subsets of $\operatorname{Spec}R$,
it has a minimal element $\mathfrak q$.
The inclusion
\[
\Supp H_i(F)\subseteq\bigcap_{j=1}^s\Supp M_j
=\Supp M
\]
implies that $\htp\mathfrak q\ge c$.

Since localization commutes with homology,
$H_i(F_{\mathfrak q})\cong H_i(F)_{\mathfrak q}$.
For $i>0$, the primes in the support of this localized
module correspond to primes in $\Supp H_i(F)$
contained in $\mathfrak q$. By the minimality of
$\mathfrak q$, the only such prime is $\mathfrak q$
itself, if any. Thus all positive homology modules
of $F_{\mathfrak q}$ have finite length over
$R_{\mathfrak q}$, and at least one of them is nonzero.

On the other hand, the regularity of $R_{\mathfrak q}$
gives
\[
\depth R_{\mathfrak q}=\htp\mathfrak q\ge c.
\]
Lemma~\ref{lema:acyclic} therefore implies that all
positive homology modules of $F_{\mathfrak q}$ vanish,
a contradiction.

It follows that $F$ is a free resolution of $M$,
so $\pd_R M\le c$. The Auslander--Buchsbaum formula
now gives
\[
\depth M=n-\pd_R M\ge n-c=\dim M.
\]
Since depth cannot exceed dimension, equality holds
and $M$ is Cohen--Macaulay. This proves (b).

Suppose next that (b) holds. The total tensor product
of minimal finite free resolutions of the $M_j$
is then a free resolution of $M$. Moreover, this
resolution is minimal, since the differentials of
the individual resolutions have entries in $\m$,
and so do those of the total tensor product.

Its last nonzero term occurs in degree
$\sum_j\pd_R M_j$, since the tensor product of
nonzero finite free modules is nonzero.
As a minimal free resolution of $M$ has length
$\pd_R M$, we obtain
\[
\pd_R M=\sum_j\pd_R M_j.
\]
Since $M$ is Cohen--Macaulay, the Auslander--Buchsbaum
formula gives $\pd_R M=c$, proving (c).

Finally, assume (c). By Lemma~\ref{lema:dim} and
the Auslander--Buchsbaum formula,
\[
c\le\sum_j\codim_R M_j
\le\sum_j\pd_R M_j=c.
\]
Both inequalities must therefore be equalities.
Since $\codim_R M_j\le\pd_R M_j$ for every $j$,
we obtain
\[
\pd_R M_j=\codim_R M_j
\]
for each $j$, which is equivalent to the
Cohen--Macaulay condition. Thus (a) holds.

The asserted isomorphism in the derived category
follows from the vanishing of the positive homology
in (b).
\end{proof}

\begin{observacao}
For two modules whose tensor product has finite length,
the equivalence of conditions \textup{(a)}--\textup{(c)}
is already contained in Serre's theorem and its
corollary \cite[Ch.~V, \S B.6, Theorem~4 and its
Corollary]{Ser75}, which hold over arbitrary regular
local rings.

For several modules over a regular local ring containing
a field, the corresponding equivalence was established
by Chardin \cite[Theorem~0.3 and Corollary~1.8]{Cha07}
and also appears in the work of Banerjee, Chardin
and Holanda \cite[Corollary~2.7]{BCH}.
In this setting, rigidity allows one to replace
vanishing in all positive degrees in condition
\textup{(b)} by the single condition
$\Tor_1^R(M_1,\dots,M_s)=0$.

The proof given above applies to arbitrary regular
local rings, including those not containing a field,
without relying on rigidity. It does not, however,
establish rigidity of multiple Tor in mixed
characteristic for three or more factors.
\end{observacao}

\begin{teorema}[Theorem A: multiple intersection multiplicities]
\label{teo:serre}
Let $(R,\m)$ be a regular local ring of dimension $n$
and let $M_1,\dots,M_s$ be nonzero finite $R$-modules
whose tensor product has finite length.
Put $c_j=\codim_R M_j$. The following statements hold:
\begin{enumerate}
\item[\textup{(A1)}]
$\sum_jc_j\ge n$.

\item[\textup{(A2)}]
If $\sum_jc_j>n$, then
$\chi^R(M_1,\dots,M_s)=0$.

\item[\textup{(A3)}]
$\chi^R(M_1,\dots,M_s)\ge0$.
If $R$ contains a field or is of unramified mixed
characteristic and $\sum_jc_j=n$, then
$\chi^R(M_1,\dots,M_s)>0$.

\item[\textup{(A4)}]
If $\sum_jc_j=n$ and every $M_j$ is Cohen--Macaulay,
then $\Tor_i^R(M_1,\dots,M_s)=0$ for every $i>0$, and
\[
\chi^R(M_1,\dots,M_s)
=\length_R(M_1\otimes_R\cdots\otimes_R M_s).
\]
\end{enumerate}
\end{teorema}

\begin{proof}
Part \textup{(A1)} follows from Lemma~\ref{lema:dim}.

We prove \textup{(A2)} and \textup{(A3)}
simultaneously by induction on the number of factors.
For a single module, $M_1$ has finite length, so
$c_1=n$ and $\chi^R(M_1)=\length_R M_1>0$.
Thus \textup{(A2)} is vacuous and \textup{(A3)}
holds over every regular local ring.

For two factors, vanishing follows from the work
of Roberts and of Gillet and Soul\'e
\cite{Rob85,GS87}, while nonnegativity is Gabber's
theorem \cite{Ber97,Hoc97}. Strict positivity in
the stated characteristics is due to Serre
\cite{Ser75}; see also \cite[p.~127]{Rob85}.

Suppose now that $s\ge3$ and that \textup{(A2)}
and \textup{(A3)} hold for $s-1$ factors over
every regular local ring, with strict positivity
assumed only over rings containing a field or
of unramified mixed characteristic.

We use the notation of Proposition~\ref{prop:reduction},
so that
\[
h=\dim M_s=n-c_s.
\]
For every $\mathfrak q\in A$, the localized modules
$(M_1)_{\mathfrak q},\dots,(M_{s-1})_{\mathfrak q}$
have a nonzero tensor product of finite length.
Moreover, for $j<s$,
\begin{equation}\label{eq:localcodim}
\codim_{R_{\mathfrak q}}(M_j)_{\mathfrak q}\ge c_j,
\end{equation}
since primes in the support of $(M_j)_{\mathfrak q}$
correspond to primes in $\Supp M_j$ contained in
$\mathfrak q$, and their heights are preserved
under localization.

If $\sum_jc_j>n$, then for every $\mathfrak q\in A$,
\[
\begin{aligned}
\sum_{j<s}\codim_{R_{\mathfrak q}}(M_j)_{\mathfrak q}
&\ge\sum_{j<s}c_j\\
&>n-c_s=h=\dim R_{\mathfrak q}.
\end{aligned}
\]
Thus the first $s-1$ localized factors intersect
with excess, and the induction hypothesis gives
\[
\chi^{R_{\mathfrak q}}
\bigl((M_1)_{\mathfrak q},\dots,
(M_{s-1})_{\mathfrak q}\bigr)=0.
\]
Every summand in the reduction formula
\eqref{eq:reduction} therefore vanishes, proving
\textup{(A2)}.

Nonnegativity follows from the same formula:
the localized Euler characteristic in each summand
is nonnegative by induction, and the intersection
multiplicity $\chi^R(R/\mathfrak q,M_s)$ is
nonnegative by Gabber's theorem.

It remains to prove strict positivity in the proper
case. Suppose that $\sum_jc_j=n$, so that
$\sum_{j<s}c_j=h$. For each $j<s$, choose a prime
$\mathfrak p_j\in\Supp M_j$ of height $c_j$,
and let $\mathfrak q_0$ be a prime minimal over
$\mathfrak p_1+\cdots+\mathfrak p_{s-1}$.
By Lemma~\ref{lema:dim},
\[
\htp\mathfrak q_0
\le\sum_{j<s}\htp\mathfrak p_j=h.
\]
Since $\Supp M_j$ is closed under specialization,
$\mathfrak q_0$ belongs to $W$.
Proposition~\ref{prop:reduction} then gives
$\htp\mathfrak q_0\ge h$. Hence
$\htp\mathfrak q_0=h$, and $\mathfrak q_0\in A$.

Each $\mathfrak p_j$ is contained in $\mathfrak q_0$,
and its height is preserved under localization.
Together with \eqref{eq:localcodim}, this gives
\[
\codim_{R_{\mathfrak q_0}}(M_j)_{\mathfrak q_0}
=c_j\quad\text{for }j<s.
\]
Consequently, the first $s-1$ localized factors
intersect properly over $R_{\mathfrak q_0}$.
The pair $(R/\mathfrak q_0,M_s)$ also intersects
properly over $R$, since
\[
\dim R/\mathfrak q_0+\dim M_s
=(n-h)+h=n.
\]

The class of regular local rings containing a field
or of unramified mixed characteristic is closed
under localization. This is clear in equal
characteristic. If $R$ is unramified of mixed
characteristic $(0,p)$, then every localization
at a prime not containing $p$ contains $\mathbb Q$.
At a prime $\mathfrak q$ containing $p$, the quotient
$R_{\mathfrak q}/pR_{\mathfrak q}$ is regular,
being a localization of the regular ring $R/pR$.
Its dimension is $\dim R_{\mathfrak q}-1$, so $p$
belongs to a regular system of parameters of
$R_{\mathfrak q}$. Thus $R_{\mathfrak q}$ is again
unramified.

Under the characteristic hypothesis in
\textup{(A3)}, the induction hypothesis and Serre's
positivity theorem for pairs therefore show that
both factors in the summand of \eqref{eq:reduction}
indexed by $\mathfrak q_0$ are strictly positive.
All other summands are nonnegative, as shown above.
Hence $\chi^R(M_1,\dots,M_s)>0$.

Finally, under the hypotheses of \textup{(A4)},
Proposition~\ref{prop:cm-general} applies because
\[
\sum_j\codim_R M_j
=n=\codim_R(M_1\otimes_R\cdots\otimes_R M_s).
\]
All positive multiple Tor modules therefore vanish,
and the asserted equality follows from the
definition of the Euler characteristic.
Since the tensor product is nonzero and has finite
length, this also gives strict positivity without
any restriction on the characteristic of $R$.
\end{proof}

\begin{corolario}[Positivity for pairs versus multiple positivity]
\label{cor:positivity}
Let $\mathcal C$ be a class of regular local rings
closed under localization. If strict positivity
holds for properly intersecting pairs over rings
in $\mathcal C$, then it holds for every properly
intersecting finite family of nonzero finite modules
whose tensor product has finite length.

Conversely, for any fixed $s\ge2$, strict positivity
for all such $s$-tuples over rings in $\mathcal C$
implies strict positivity for pairs.
\end{corolario}

\begin{proof}
The proof of Theorem~\ref{teo:serre}\textup{(A3)}
applies without change to the class $\mathcal C$.
Indeed, the localizations occurring in the reduction
formula still belong to $\mathcal C$, and strict
positivity for pairs gives the induction step.

Conversely, let $R\in\mathcal C$ and let $M,N$ be
a properly intersecting pair of nonzero finite modules
with tensor product of finite length.
Adjoining $s-2$ copies of $R$ preserves both
properness and the finite-length condition,
since $\codim_R R=0$.
As $R$ is the unit for the derived tensor product,
\[
\chi^R(M,N,R,\dots,R)=\chi^R(M,N).
\]
Strict positivity for $s$ factors therefore implies
strict positivity for pairs.
\end{proof}

\begin{observacao}[Mixed characteristic]
\label{obs:mista}
The vanishing and nonnegativity assertions remain
valid in ramified mixed characteristic, since their
proofs use only the corresponding theorems for pairs.

As Corollary~\ref{cor:positivity} shows, any extension
of strict positivity for pairs to a class of regular
local rings closed under localization yields the
corresponding extension to proper multiple
intersections. In particular, if the recent proofs
of positivity in the ramified case
\cite{OAI,Ma26,Lau26} are taken as input, then,
together with Serre's classical positivity theorem,
the corollary gives strict positivity over every
regular local ring. We do not examine the proofs
of these preprints here.

Rigidity of multiple Tor in mixed characteristic
is a separate question.
\end{observacao}

\begin{exemplo}[A zero summand in a proper multiple intersection]
\label{ex:zerosummand}
Let $R=k[[x,y,z,w]]$ and consider the modules
\[
\begin{aligned}
M_1&=R/(x)\oplus R/(z,w),\\
M_2&=R/(y)\oplus R/(z,w),\\
M_3&=R/(x+z,y+w).
\end{aligned}
\]
We have
\[
W=\Supp M_1\cap\Supp M_2
=V(x,y)\cup V(z,w).
\]
Since $W\cap\Supp M_3=\{\m\}$, the tensor product
of the three modules has finite length.
Their codimensions are $1,1,2$, respectively,
so the intersection is proper.

As $h=\dim M_3=2$, the set $A$ in
Proposition~\ref{prop:reduction} is
\[
A=\{(x,y),(z,w)\}.
\]

At $\mathfrak q=(z,w)$, the first two localized
modules are both isomorphic to the residue field
of $R_{\mathfrak q}$. Their codimensions therefore
sum to $4$, whereas $\dim R_{\mathfrak q}=2$.
By Theorem~\ref{teo:serre}\textup{(A2)},
\[
\chi^{R_{\mathfrak q}}
\bigl((M_1)_{\mathfrak q},(M_2)_{\mathfrak q}\bigr)=0.
\]
The corresponding summand in the reduction formula
is consequently zero.

At $\mathfrak q=(x,y)$, on the other hand,
the first two localized modules are
$R_{\mathfrak q}/xR_{\mathfrak q}$ and
$R_{\mathfrak q}/yR_{\mathfrak q}$.
They are Cohen--Macaulay and intersect properly,
so Theorem~\ref{teo:serre}\textup{(A4)} gives
\[
\chi^{R_{\mathfrak q}}
\bigl((M_1)_{\mathfrak q},(M_2)_{\mathfrak q}\bigr)=1.
\]
Similarly, the modules $R/(x,y)$ and $M_3$
are Cohen--Macaulay, intersect properly, and have
tensor product isomorphic to $k$. Hence
\[
\chi^R(R/(x,y),M_3)=1.
\]
The reduction formula now gives
$\chi^R(M_1,M_2,M_3)=1$. Thus a proper global intersection need not make
every localized summand in the reduction formula
strictly positive.
\end{exemplo}

\subsection{A second proof by reduction to the diagonal}

\begin{lema}[Completed tensor product]
\label{lema:tensorcompl}
Let $k$ be a field and, for $1\le j\le s$, put
\[
R_j=k[[X_{1,j},\dots,X_{n,j}]].
\]
For $1\le t\le s$, set
\[
S_t=k[[X_{i,j}:1\le i\le n,\ 1\le j\le t]],
\qquad S=S_s.
\]
We regard $R_j$ and $S_t$ as subrings of $S_{t'}$
whenever $j\le t\le t'$.

Given finite $R_j$-modules $M_j$ and finite free
resolutions $F^j_\bullet\to M_j$ over $R_j$, put
\[
N_j=M_j\otimes_{R_j}S,\qquad
P=N_1\otimes_S\cdots\otimes_S N_s.
\]
The module $P$ identifies canonically with the
completed tensor product
\[
M_1\widehat\otimes_k\cdots\widehat\otimes_k M_s.
\]
Moreover, the following statements hold:
\begin{enumerate}
\item[\textup{(a)}]
For $1\le t<s$ and every finite $S_t$-module $L$,
the module $L\otimes_{S_t}S_{t+1}$ is flat over
$R_{t+1}$.

\item[\textup{(b)}]
The complex
\[
G_\bullet=
(F^1_\bullet\otimes_{R_1}S)\otimes_S\cdots
\otimes_S(F^s_\bullet\otimes_{R_s}S)
\]
is a finite free resolution of $P$ over $S$.

\item[\textup{(c)}]
If all the modules $M_j$ are nonzero, then $P\ne0$
and
\[
\dim_S P=\sum_{j=1}^s\dim_{R_j}M_j.
\]
\end{enumerate}
\end{lema}

\begin{proof}
Let $\mathfrak m_j$ be the maximal ideal of $R_j$,
and let $\mathfrak n$ be the maximal ideal of $S$.
For $r\ge1$, put
\[
I_r=\sum_{j=1}^s\mathfrak m_j^rS.
\]
The natural isomorphism
\[
S/I_r\cong\bigotimes_{j=1}^s(R_j/\mathfrak m_j^r),
\]
where the tensor product is over $k$, gives
\[
P/I_rP\cong
\bigotimes_{j=1}^s(M_j/\mathfrak m_j^rM_j).
\]
We have
\[
\mathfrak n^{s(r-1)+1}\subseteq I_r
\subseteq\mathfrak n^r.
\]
Indeed, a monomial of total degree $s(r-1)+1$
has degree at least $r$ in the variables of some
block $j$, and hence belongs to $\mathfrak m_j^rS$.
The ideals $I_r$ and the powers of $\mathfrak n$
are therefore cofinal. Since $P$ is a finite
module over the complete Noetherian local ring $S$,
we obtain
\[
\begin{aligned}
P
&\cong\varprojlim_r P/I_rP\\
&\cong\varprojlim_r
\bigotimes_{j=1}^s(M_j/\mathfrak m_j^rM_j)\\
&=M_1\widehat\otimes_k\cdots\widehat\otimes_k M_s.
\end{aligned}
\]
The last equality follows from the definition
of the completed tensor product, since the diagonal
is cofinal in the defining projective system
(see \cite[Ch.~V, \S B.2, V-8]{Ser75}
for the case of two factors).

Let $L$ be a finite $S_t$-module, choose a finite
free resolution $H_\bullet\to L$ over $S_t$, and put
$L'=L\otimes_{S_t}S_{t+1}$. Since
\[
S_{t+1}=S_t[[X_{1,t+1},\dots,X_{n,t+1}]]
\]
is flat over $S_t$, the complex
$H_\bullet\otimes_{S_t}S_{t+1}$ is a free resolution
of $L'$ over $S_{t+1}$.

Moreover, the identity
\[
S_{t+1}=R_{t+1}[[X_{i,j}:1\le i\le n,\ 1\le j\le t]]
\]
shows that $S_{t+1}$ is flat over $R_{t+1}$.
Each term of $H_\bullet\otimes_{S_t}S_{t+1}$
is free over $S_{t+1}$ and hence flat over
$R_{t+1}$. Thus the same complex is a flat
resolution of $L'$ over $R_{t+1}$.

Since $k$ is the residue field of $R_{t+1}$ and
$S_{t+1}\otimes_{R_{t+1}}k\cong S_t$, there are
natural isomorphisms of complexes
\[
\begin{aligned}
H_\bullet\otimes_{S_t}S_{t+1}\otimes_{R_{t+1}}k
&\cong H_\bullet\otimes_{S_t}
(S_{t+1}\otimes_{R_{t+1}}k)\\
&\cong H_\bullet\otimes_{S_t}S_t\\
&\cong H_\bullet.
\end{aligned}
\]
Consequently, for every $q>0$,
\[
\Tor_q^{R_{t+1}}(L',k)
\cong H_q(H_\bullet)=0.
\]
The homomorphism $R_{t+1}\to S_{t+1}$ is local
between Noetherian local rings, and $L'$ is a finite
$S_{t+1}$-module. The local criterion for flatness
\cite[Lemma~10.99.7, Tag~00MK]{Stacks}
therefore shows that $L'$ is flat over $R_{t+1}$.
This proves \textup{(a)}.

We prove \textup{(b)} and \textup{(c)} simultaneously
by induction on the number of factors.
For $1\le t\le s$, put
\[
P_t=\bigotimes_{j=1}^t(M_j\otimes_{R_j}S_t),
\qquad
G^{(t)}_\bullet
=\bigotimes_{j=1}^t(F^j_\bullet\otimes_{R_j}S_t),
\]
where the tensor products indexed by $j$ are taken
over $S_t$. In particular, $P_s=P$ and
$G^{(s)}_\bullet=G_\bullet$.

For $t=1$, we have $S_1=R_1$, so the assertions
follow immediately. Suppose that they hold for
some $t<s$, and set
\[
P'_t=P_t\otimes_{S_t}S_{t+1}.
\]
By the flatness of $S_{t+1}$ over $S_t$,
the complex $G^{(t)}_\bullet\otimes_{S_t}S_{t+1}$
is a free resolution of $P'_t$. Similarly,
$F^{t+1}_\bullet\otimes_{R_{t+1}}S_{t+1}$
is a free resolution of
$M_{t+1}\otimes_{R_{t+1}}S_{t+1}$.

Since base change commutes with tensor products,
there is a natural isomorphism
\[
G^{(t)}_\bullet\otimes_{S_t}S_{t+1}
\cong\bigotimes_{j=1}^t
(F^j_\bullet\otimes_{R_j}S_{t+1}),
\]
where the tensor product on the right is over
$S_{t+1}$. Consequently,
\[
\begin{aligned}
G^{(t+1)}_\bullet
\cong{}&
\bigl(G^{(t)}_\bullet\otimes_{S_t}S_{t+1}\bigr)\\
&\otimes_{S_{t+1}}
\bigl(F^{t+1}_\bullet\otimes_{R_{t+1}}S_{t+1}\bigr).
\end{aligned}
\]
Tensoring with a bounded complex of free modules
preserves quasi-isomorphisms. Hence the augmentation
\[
G^{(t)}_\bullet\otimes_{S_t}S_{t+1}
\longrightarrow P'_t
\]
induces a quasi-isomorphism
\[
G^{(t+1)}_\bullet
\longrightarrow
P'_t\otimes_{R_{t+1}}F^{t+1}_\bullet.
\]
It follows that, for $q>0$,
\[
\begin{aligned}
H_q(G^{(t+1)}_\bullet)
&\cong H_q(P'_t\otimes_{R_{t+1}}
F^{t+1}_\bullet)\\
&\cong\Tor_q^{R_{t+1}}(P'_t,M_{t+1})=0,
\end{aligned}
\]
where the last equality follows from \textup{(a)}.
Moreover,
\[
H_0(G^{(t+1)}_\bullet)
\cong P'_t\otimes_{R_{t+1}}M_{t+1}
\cong P_{t+1}.
\]
Thus $G^{(t+1)}_\bullet$ is a finite free resolution
of $P_{t+1}$ over $S_{t+1}$.

Suppose now that all the modules $M_j$ are nonzero.
The fibre of $P_{t+1}$ over the residue field
of $S_{t+1}$ is
\[
P_{t+1}\otimes_{S_{t+1}}k
\cong\bigotimes_{j=1}^{t+1}(M_j\otimes_{R_j}k),
\]
where the tensor product on the right is over $k$.
Each factor is nonzero by Nakayama's lemma, so
$P_{t+1}\ne0$.

To compute its dimension, observe that $P'_t$
is a finite $S_{t+1}$-module and is flat over
$R_{t+1}$ by \textup{(a)}. Applying the dimension
formula for flat modules
\cite[Theorem~A.11(b)]{BH98}
to the local homomorphism
$R_{t+1}\to S_{t+1}$ gives
\[
\begin{aligned}
\dim_{S_{t+1}}P_{t+1}
={}&\dim_{R_{t+1}}M_{t+1}\\
&+\dim_{S_{t+1}}
\bigl(P'_t/\mathfrak m_{t+1}P'_t\bigr).
\end{aligned}
\]
Since
$S_{t+1}/\mathfrak m_{t+1}S_{t+1}\cong S_t$, we have
\[
P'_t/\mathfrak m_{t+1}P'_t\cong P_t.
\]
The dimension of this module over $S_{t+1}$
is therefore its dimension over $S_t$.
By the induction hypothesis,
\[
\begin{aligned}
\dim_{S_{t+1}}P_{t+1}
&=\dim_{R_{t+1}}M_{t+1}+\dim_{S_t}P_t\\
&=\sum_{j=1}^{t+1}\dim_{R_j}M_j.
\end{aligned}
\]
This completes the induction and proves both
\textup{(b)} and \textup{(c)}.
\end{proof}

For two factors, parts \textup{(b)} and \textup{(c)}
go back to Serre
\cite[Ch.~V, \S B.2, case~a), V-10--V-11,
pp.~133--134]{Ser75}, who works with completed tensor
products and their derived functors.
The preceding argument gives a direct proof for
an arbitrary number of factors.

\begin{proposicao}[The diagonal method in equal characteristic]
\label{prop:diag-equal}
Let $(R,\m)$ be a regular local ring of dimension $n$
containing a field, and let $M_1,\dots,M_s$ be nonzero
finite $R$-modules whose tensor product has finite length.
Put $c_j=\codim_R M_j$.
The following statements hold:
\begin{enumerate}
\item[\textup{(D1)}]
$\sum_jc_j\ge n$, or equivalently,
$\sum_j\dim M_j\le n(s-1)$.

\item[\textup{(D2)}]
If $\sum_jc_j>n$, then
$\chi^R(M_1,\dots,M_s)=0$.

\item[\textup{(D3)}]
If $\sum_jc_j=n$, then
$\chi^R(M_1,\dots,M_s)>0$.

\item[\textup{(D4)}]
If $\sum_jc_j=n$ and every $M_j$ is Cohen--Macaulay,
then $\Tor_i^R(M_1,\dots,M_s)=0$ for every $i>0$,
and hence
\[
\chi^R(M_1,\dots,M_s)
=\length_R(M_1\otimes_R\cdots\otimes_R M_s).
\]
\end{enumerate}
\end{proposicao}

\begin{proof}
We first pass to the $\m$-adic completion $\widehat R$
of $R$. It is a regular local ring of dimension $n$,
contains a field, and is faithfully flat over $R$.
Write $\widehat M_j=M_j\otimes_R\widehat R$.
By flat base change
(Corollary~\ref{cor:prop}\textup{(e)}),
\[
\Tor_i^{\widehat R}(\widehat M_1,\dots,\widehat M_s)
\cong
\Tor_i^R(M_1,\dots,M_s)\otimes_R\widehat R.
\]
Moreover, for every finite-length $R$-module $N$,
\[
\length_{\widehat R}(N\otimes_R\widehat R)
=\length_R N.
\]
There is also a natural isomorphism
\[
\widehat M_1\otimes_{\widehat R}\cdots
\otimes_{\widehat R}\widehat M_s
\cong
(M_1\otimes_R\cdots\otimes_R M_s)\otimes_R\widehat R.
\]
Thus the tensor product of the completed modules
again has finite length, and the preceding identities
give
\[
\chi^{\widehat R}(\widehat M_1,\dots,\widehat M_s)
=\chi^R(M_1,\dots,M_s).
\]
Completion preserves the dimension and the
Cohen--Macaulay property of finite modules,
so that the integers $c_j$ are unchanged.
Moreover, faithful flatness ensures that a finite
module vanishes if and only if its completion does.
Thus all four assertions may be checked after
completion.

By Cohen's structure theorem, $\widehat R$ is
isomorphic to a formal power series ring over
a coefficient field $k$. We may therefore assume
that $R=k[[X_1,\dots,X_n]]$.

For $1\le j\le s$, let
\[
R_j=k[[X_{1,j},\dots,X_{n,j}]]
\]
be a copy of $R$, and put
\[
S=k[[X_{i,j}:1\le i\le n,\ 1\le j\le s]].
\]
Consider the surjective homomorphism
$\mu\colon S\to R$ defined by $X_{i,j}\mapsto X_i$.
Its kernel is the diagonal ideal
\[
\mathfrak d=(X_{i,j}-X_{i,j+1}:
1\le i\le n,\ 1\le j<s).
\]
Let $f$ denote the sequence of these $n(s-1)$
generators. The change of variables
\[
\begin{aligned}
Y_{i,j}&=X_{i,j}-X_{i,j+1}
&&\text{for }j<s,\\
Y_{i,s}&=X_{i,s}
\end{aligned}
\]
shows that the elements of $f$ form part of a
regular system of parameters of $S$.
In particular, $f$ is an $S$-regular sequence,
and the Koszul complex $K_\bullet(f;S)$ is a
free resolution of $R=S/\mathfrak d$
\cite[Corollary~1.6.14(b)]{BH98}.

Regard $M_j$ as an $R_j$-module via the natural
isomorphism $R_j\cong R$, and put
\[
N_j=M_j\otimes_{R_j}S,\qquad
P=N_1\otimes_S\cdots\otimes_S N_s.
\]
By Lemma~\ref{lema:tensorcompl}, the module $P$
identifies with the completed tensor product
$M_1\widehat\otimes_k\cdots\widehat\otimes_k M_s$.
In particular, $P\ne0$ and
\[
\dim_S P=\sum_{j=1}^s\dim_R M_j.
\]

Choose finite free resolutions $F^j_\bullet\to M_j$
over $R_j$. The same lemma shows that
\[
G_\bullet=
(F^1_\bullet\otimes_{R_1}S)\otimes_S\cdots
\otimes_S(F^s_\bullet\otimes_{R_s}S)
\]
is a finite free resolution of $P$ over $S$.

Since the composite $R_j\to S\xrightarrow{\mu}R$
is an isomorphism, there is a natural isomorphism
of complexes
\[
G_\bullet\otimes_S R
\cong F^1_\bullet\otimes_R\cdots\otimes_R F^s_\bullet,
\]
where each $F^j_\bullet$ is regarded on the right
as a complex of $R$-modules.
Taking homology gives natural isomorphisms
\[
\Tor_i^R(M_1,\dots,M_s)
\cong\Tor_i^S(P,R)\qquad(i\ge0),
\]
where $R$ acts on the right-hand side through
the second argument. In degree zero, this yields
\[
P\otimes_S R\cong M_1\otimes_R\cdots\otimes_R M_s.
\]
In particular, $P\otimes_S R$ has finite length.
Since the length of a finite-length $R$-module
is the same whether computed over $R$ or over $S$,
we obtain
\[
\chi^R(M_1,\dots,M_s)=\chi^S(P,R).
\]

Since $P\otimes_S R$ is nonzero by Nakayama's lemma
and has finite length, the maximal ideal of $S$
is the only prime containing
$\operatorname{Ann}_S P+\mathfrak d$.
We may therefore apply Serre's theorem for regular
local rings of equal characteristic
\cite[Ch.~V, \S B.3, Theorem~1]{Ser75}
to the pair $(P,R)$ over $S$.
The dimension inequality gives
\[
\dim_S P+\dim_S R\le\dim S.
\]
Since $\dim S=ns$ and $\dim_S R=n$, this becomes
\[
\sum_{j=1}^s\dim_R M_j\le n(s-1),
\]
or equivalently, $\sum_jc_j\ge n$.
This proves \textup{(D1)}.

Serre's theorem also gives $\chi^S(P,R)\ge0$ and
\[
\chi^S(P,R)=0
\quad\Longleftrightarrow\quad
\dim_S P+\dim_S R<\dim S.
\]
If $\sum_jc_j>n$, the dimension inequality is strict,
so $\chi^S(P,R)=0$.
If $\sum_jc_j=n$, equality holds in the dimension
inequality, and hence $\chi^S(P,R)>0$.
The identity $\chi^R(M_1,\dots,M_s)=\chi^S(P,R)$
then proves \textup{(D2)} and \textup{(D3)}.

Finally, suppose that $\sum_jc_j=n$ and that
every $M_j$ is Cohen--Macaulay.
By the Auslander--Buchsbaum formula
\cite[Theorem~1.3.3]{BH98},
\[
\pd_R M_j=n-\depth_R M_j=n-\dim_R M_j=c_j.
\]
We may therefore choose each $F^j_\bullet$
of length $c_j$.
The resulting resolution $G_\bullet$ of $P$
has length $\sum_jc_j=n$, so $\pd_S P\le n$.

Applying the Auslander--Buchsbaum formula over $S$,
we obtain
\[
\depth_S P=ns-\pd_S P\ge ns-n.
\]
On the other hand, Lemma~\ref{lema:tensorcompl}
\textup{(c)} gives
\[
\dim_S P
=\sum_{j=1}^s\dim_R M_j
=ns-\sum_{j=1}^s c_j
=ns-n.
\]
Since depth cannot exceed dimension, equality holds
and $P$ is Cohen--Macaulay of dimension $n(s-1)$.

The sequence $f$ consists of $n(s-1)$ elements
of the maximal ideal of $S$, and
\[
P/fP\cong P\otimes_S R
\]
has finite length. Thus $f$ is a system of parameters
of $P$, and hence a $P$-regular sequence
\cite[Theorem~2.1.2(d)]{BH98}.

It follows that the Koszul complex $K_\bullet(f;P)$
has zero homology in positive degrees
\cite[Corollary~1.6.14(a)]{BH98}.
Since $K_\bullet(f;S)$ resolves $R$,
\[
\Tor_i^S(P,R)\cong H_i(K_\bullet(f;P))=0
\qquad\text{for }i>0.
\]
The diagonal isomorphism therefore gives
$\Tor_i^R(M_1,\dots,M_s)=0$ for every $i>0$.
Consequently,
\[
\chi^R(M_1,\dots,M_s)
=\length_R(M_1\otimes_R\cdots\otimes_R M_s),
\]
which proves \textup{(D4)}.
\end{proof}

\begin{proposicao}[Independent diagonal proof of the lower bound]
\label{prop:limite}
Let $(R,\m)$ be a regular local ring of dimension $n$
containing a field, and let $M_1,\dots,M_s$ be nonzero
finite $R$-modules whose tensor product has finite
length. If
\[
\sum_{j=1}^s\codim_R M_j=n,
\]
then
\[
\chi^R(M_1,\dots,M_s)\ge
\prod_{j=1}^s e(M_j),
\]
where $e(M_j)=e(\m,M_j)$ denotes the Hilbert--Samuel
multiplicity of $M_j$.
\end{proposicao}

\begin{proof}
Since completion preserves dimensions, multiple Euler
characteristics and Hilbert--Samuel multiplicities,
we may assume that $R=k[[X_1,\dots,X_n]]$ for a
coefficient field $k$.

Using the diagonal construction of
Proposition~\ref{prop:diag-equal}, put
\[
S=k[[X_{i,j}:1\le i\le n,\ 1\le j\le s]],
\qquad
P=M_1\widehat\otimes_k\cdots\widehat\otimes_k M_s,
\]
and let $\mathfrak n$ be the maximal ideal of $S$.
The diagonal ideal $\mathfrak d$ is generated by
an $S$-regular sequence $f$ of length $n(s-1)$,
with $S/\mathfrak d\cong R$. By
Lemma~\ref{lema:tensorcompl}\textup{(c)} and the
hypothesis on the codimensions,
\[
\dim_S P=\sum_{j=1}^s\dim_R M_j=n(s-1).
\]
Moreover,
\[
P/\mathfrak dP
\cong M_1\otimes_R\cdots\otimes_R M_s
\]
has finite length. Thus the $n(s-1)=\dim_S P$
elements of $f$ form a system of parameters of $P$.

The diagonal isomorphisms of
Proposition~\ref{prop:diag-equal} identify the
multiple Euler characteristic with Serre's
intersection multiplicity:
\[
\chi^R(M_1,\dots,M_s)=\chi^S(P,S/\mathfrak d).
\]
Since the Koszul complex $K_\bullet(f;S)$
is a free resolution of $S/\mathfrak d$, we have
\[
\chi^S(P,S/\mathfrak d)
=\sum_{i\ge0}(-1)^i
\length_S H_i(K_\bullet(f;P)).
\]
As $f$ is a system of parameters of $P$, Serre's
multiplicity formula \cite[Theorem~4.7.6]{BH98}
gives
\[
\chi^S(P,S/\mathfrak d)=e(\mathfrak d,P).
\]

Since $\mathfrak d\subseteq\mathfrak n$, we have
$\mathfrak d^rP\subseteq\mathfrak n^rP$ for every
$r\ge1$, and hence
\[
\length_S(P/\mathfrak d^rP)
\ge\length_S(P/\mathfrak n^rP).
\]
Comparing the leading coefficients of the corresponding
Hilbert--Samuel polynomials gives
\[
e(\mathfrak d,P)\ge e(\mathfrak n,P).
\]

It remains to compute the latter multiplicity.
Iterating the associated graded formula attributed
to Samuel in
\cite[Ch.~V, \S B.2, V-11, p.~134]{Ser75},
we obtain an isomorphism of graded $k$-modules
\[
\operatorname{gr}_{\mathfrak n}(P)
\cong
\bigotimes_{j=1}^s\operatorname{gr}_{\m}(M_j),
\]
where the tensor product is taken over $k$ and
endowed with the total grading.

For each $j$, set $d_j=\dim_R M_j$ and write
the Hilbert series of $\operatorname{gr}_{\m}(M_j)$
in the form
\[
H_j(t)=\frac{U_j(t)}{(1-t)^{d_j}}.
\]
Here $U_j(t)$ is a polynomial, and the
Hilbert--Samuel multiplicity is taken in dimension
$d_j$, so that $U_j(1)=e(M_j)$.

The total grading gives
\[
\begin{aligned}
H_{\operatorname{gr}_{\mathfrak n}(P)}(t)
&=\prod_{j=1}^s H_j(t)\\
&=\frac{\prod_{j=1}^s U_j(t)}
{(1-t)^{\dim_S P}}.
\end{aligned}
\]
Consequently,
\[
e(\mathfrak n,P)
=\prod_{j=1}^s U_j(1)
=\prod_{j=1}^s e(M_j).
\]
Combining these identities and inequalities yields
\[
\chi^R(M_1,\dots,M_s)
=e(\mathfrak d,P)
\ge e(\mathfrak n,P)
=\prod_{j=1}^s e(M_j),
\]
as required.
\end{proof}

\begin{observacao}[Relation with Serre and Skalit]
\label{obs:skalit}
For two factors, Proposition~\ref{prop:limite}
recovers Serre's inequality
\[
\chi^R(M,N)\ge e(M)e(N)
\]
in equal characteristic
\cite[Ch.~V, \S B.3, Compl\'ement, p.~137]{Ser75}.
Skalit \cite[Theorem~A]{Sk} extended this inequality
to unramified mixed characteristic, noting that
the result had previously been known to Gabber.

Theorem~\ref{teo:lower-general} below extends
the estimate to arbitrary numbers of factors and
to proper intersections of positive dimension,
using the reduction formula and superficial
sections. The diagonal argument above provides
an independent proof in equal characteristic.
\end{observacao}

\subsection{Inclusion--exclusion formulas}

Throughout this subsection, $R$ denotes a commutative
Noetherian ring. In the graded setting, all ideals
under consideration are assumed to be homogeneous.

Following \cite[Definition~4.2]{BCH}, we say that
ideals $I_1,\dots,I_r$ of $R$ are
\emph{Tor-independent} if
\[
\Tor_i^R(R/I_1,\dots,R/I_r)=0
\qquad\text{for every }i>0.
\]
Equivalently, the tensor product
$F^1_\bullet\otimes_R\cdots\otimes_R F^r_\bullet$
is a free resolution of $R/(I_1+\cdots+I_r)$,
where $F^j_\bullet\to R/I_j$ are free resolutions.
The ideals are said to be \emph{strongly Tor-independent}
if every subfamily is Tor-independent.

The exact complexes underlying the inclusion--exclusion
formulas below were established by Banerjee, Chardin
and Holanda
\cite[Corollary~4.6 and Proposition~4.8]{BCH}.
We first establish two auxiliary lemmas that will be
used in a derived-tensor proof of their exactness.
These complexes will also be used in the construction
of the Ext spectral sequences in Section~\ref{sec:matlis}.

\begin{lema}[Mixed tensor products]
\label{lema:mixed-ideals}
Let $I_1,\dots,I_r$ be strongly Tor-independent
ideals of $R$, and put $Q_i=R/I_i$.
For disjoint subsets $A,B\subseteq[r]$, the complex
\[
D(A,B)=
\left(\bigotimes_{i\in A}^{\mathbf L} I_i\right)
\Lt
\left(\bigotimes_{j\in B}^{\mathbf L} Q_j\right)
\]
has homology concentrated in degree zero, with
\[
H_0(D(A,B))\cong
\left(\bigotimes_{i\in A} I_i\right)
\otimes_R
\left(\bigotimes_{j\in B} Q_j\right).
\]
Empty tensor products are understood to be $R$.
\end{lema}

\begin{proof}
We argue by induction on $|A|$, simultaneously
for all subsets $B$ disjoint from $A$.
When $A=\varnothing$, the assertion follows
from strong Tor-independence.

Suppose that $A\ne\varnothing$, choose $a\in A$,
and put $A'=A\setminus\{a\}$.
The short exact sequence
\[
0\longrightarrow I_a\longrightarrow R
\longrightarrow Q_a\longrightarrow0
\]
induces a distinguished triangle
\[
\begin{aligned}
D(A,B)&\longrightarrow D(A',B)
\longrightarrow D(A',B\cup\{a\})\\
&\longrightarrow D(A,B)[1].
\end{aligned}
\]
By the induction hypothesis, both $D(A',B)$ and
$D(A',B\cup\{a\})$ have homology concentrated
in degree zero. The induced map
\[
H_0(D(A',B))
\longrightarrow H_0(D(A',B\cup\{a\}))
\]
is obtained by tensoring the quotient map
$R\to Q_a$ with the remaining factors.
It is therefore surjective by right exactness
of the ordinary tensor product.

The long exact homology sequence gives
$H_i(D(A,B))=0$ for $i\ne0,-1$ and identifies
$H_{-1}(D(A,B))$ with the cokernel of the above
map. The surjectivity of this map thus rules out
homology in degree $-1$ as well.
Consequently, $D(A,B)$ has homology concentrated
in degree zero, and the description of $H_0(D(A,B))$
follows from the identification of degree-zero
Tor with the ordinary tensor product.
\end{proof}

\begin{lema}[Comparison for two-term complexes]
\label{lema:two-term-comparison}
For $1\le j\le r$, let $C_j=[A_j\to B_j]$ be a
complex of $R$-modules concentrated in cohomological
degrees $u_j$ and $u_j+1$. Suppose that
\[
\Tor_i^R(L_1,\dots,L_r)=0
\qquad\text{for every }i>0
\]
and every choice of modules $L_j\in\{A_j,B_j\}$.
Then the natural comparison morphism
\[
C_1\Lt\cdots\Lt C_r
\longrightarrow
C_1\otimes_R\cdots\otimes_R C_r
\]
is an isomorphism in $D(R)$, where the ordinary
tensor product of complexes is formed by totalization.
\end{lema}

\begin{proof}
For each $j$, choose free resolutions
$P_j^\bullet\to A_j$ and $Q_j^\bullet\to B_j$
concentrated in nonpositive cohomological degrees.
By the comparison theorem for projective resolutions,
the map $A_j\to B_j$ lifts to a chain map
$P_j^\bullet\to Q_j^\bullet$.

Place these resolutions in columns $u_j$ and $u_j+1$
of a double complex, and let $E_j$ be its total
complex, with the usual signs in the total differential.
The augmentations of the two resolutions induce
a morphism of complexes
\[
E_j\longrightarrow C_j.
\]
The filtration by column degree has two successive
quotients, corresponding to the appropriately shifted
resolutions of $A_j$ and $B_j$. On each quotient,
the induced augmentation is a quasi-isomorphism.
It follows that $E_j\to C_j$ is a quasi-isomorphism.
Moreover, $E_j$ is a complex of free modules bounded
above in cohomological degrees and hence is K-flat.

Consider the tensor product of the augmentations,
\[
E_1\otimes_R\cdots\otimes_R E_r
\longrightarrow
C_1\otimes_R\cdots\otimes_R C_r.
\]
On both sides, use the decreasing filtration by
total column degree: $\mathcal F^p$ consists of
the summands for which the sum of the column
degrees is at least $p$.
These are filtrations by subcomplexes, since the
horizontal differentials increase the column degree
and the vertical differentials preserve it.

For each choice of $\epsilon_j\in\{0,1\}$ such that
\[
\sum_{j=1}^r(u_j+\epsilon_j)=p,
\]
the corresponding summand of the associated graded
morphism is, up to the common cohomological shift
and the signs of totalization, the augmentation
from the tensor product of the chosen free resolutions
to
\[
L_1\otimes_R\cdots\otimes_R L_r,
\]
where $L_j=A_j$ if $\epsilon_j=0$, and $L_j=B_j$
if $\epsilon_j=1$.

By hypothesis, the higher multiple Tor modules
of $L_1,\dots,L_r$ vanish, while the degree-zero
Tor is their ordinary tensor product.
Thus every such augmentation is a quasi-isomorphism,
and so is the induced morphism on each associated
graded complex. Only the vanishing of the higher
multiple Tor modules is required here; no further
assumption on the maps $A_j\to B_j$ is needed.

Although the free resolutions need not be bounded,
the filtration by total column degree is finite.
The long exact cohomology sequences associated
with its successive quotients therefore show that
the tensor product of the augmentations is a
quasi-isomorphism.

Since the complexes $E_j$ are K-flat, their tensor
product represents $C_1\Lt\cdots\Lt C_r$.
The desired comparison is consequently an isomorphism
in $D(R)$.
\end{proof}

\begin{proposicao}[Exact inclusion--exclusion complexes]
\label{prop:exact-ie}
Let $I_1,\dots,I_r$ be strongly Tor-independent
ideals of $R$, with $r\ge1$.
For each nonempty subset $T\subseteq[r]$, put
\[
I_T=\prod_{i\in T}I_i,
\qquad
J_T=\sum_{i\in T}I_i.
\]
The multiplication map identifies
$\bigotimes_{i\in T}I_i$ with $I_T$, and
\[
I_T=\bigcap_{i\in T}I_i.
\]
Moreover, setting
\[
\Xi^p=\bigoplus_{|T|=p}R/J_T,
\qquad
P_p=\bigoplus_{|T|=p}R/I_T
\qquad(1\le p\le r),
\]
we have two exact complexes:
\begin{gather}
0\longrightarrow R/I_{[r]}\longrightarrow \Xi^1
\longrightarrow\cdots\longrightarrow \Xi^r
\longrightarrow0,
\label{eq:ie-sums}\\
0\longrightarrow P_r\longrightarrow\cdots
\longrightarrow P_1
\longrightarrow R/J_{[r]}\longrightarrow0.
\label{eq:ie-products}
\end{gather}
The differentials are the alternating sums of the
natural quotient maps associated with inserting
indices in \eqref{eq:ie-sums} and deleting indices
in \eqref{eq:ie-products}.
The first map in \eqref{eq:ie-sums} is diagonal,
while the last map in \eqref{eq:ie-products}
is induced by summing representatives.
\end{proposicao}

\begin{proof}
Put $Q_i=R/I_i$ and consider the complexes
$C_i=[R\to Q_i]$ in cohomological degrees $0,1$.
The inclusion $I_i\to R$ induces a quasi-isomorphism
$I_i[0]\to C_i$.

Strong Tor-independence ensures that the hypothesis
of Lemma~\ref{lema:two-term-comparison} is satisfied
for every choice of the $Q_i$ and copies of $R$.
Thus the natural comparison
\[
C_1\Lt\cdots\Lt C_r
\longrightarrow C_1\otimes_R\cdots\otimes_R C_r
\]
is an isomorphism in $D(R)$.
On the other hand, Lemma~\ref{lema:mixed-ideals},
applied with $A=[r]$ and $B=\varnothing$, shows
that the natural comparison
\[
I_1\Lt\cdots\Lt I_r
\longrightarrow
(I_1\otimes_R\cdots\otimes_R I_r)[0]
\]
is also an isomorphism in $D(R)$.

By naturality of these comparisons, the ordinary
tensor product of the quasi-isomorphisms
$I_i[0]\to C_i$ is a quasi-isomorphism
\[
(I_1\otimes_R\cdots\otimes_R I_r)[0]
\longrightarrow C_1\otimes_R\cdots\otimes_R C_r.
\]

The ordinary total complex on the right is
\[
C^\bullet=
[R\longrightarrow\Xi^1\longrightarrow\cdots
\longrightarrow\Xi^r],
\]
where $R$ is placed in degree zero.
In positive degrees, its differentials are the
alternating sums of the quotient maps
\[
R/J_T\longrightarrow R/J_{T\cup\{a\}},
\qquad a\notin T.
\]
In particular,
\[
H^0(C^\bullet)
=\ker\left(R\longrightarrow
\bigoplus_{i=1}^r R/I_i\right)
=\bigcap_{i=1}^r I_i,
\]
and $H^p(C^\bullet)=0$ for every $p>0$.

Composing the above quasi-isomorphism with the
quotient map from $C^\bullet$ onto its degree-zero
term $R[0]$ gives the multiplication map
\[
I_1\otimes_R\cdots\otimes_R I_r
\longrightarrow R.
\]
Since the quasi-isomorphism identifies
$I_1\otimes_R\cdots\otimes_R I_r$ with
$H^0(C^\bullet)$, this multiplication map is
injective and has image $\bigcap_{i=1}^r I_i$.
Its image is also the product $I_1\cdots I_r$.
Hence
\[
I_1\otimes_R\cdots\otimes_R I_r
\cong I_1\cdots I_r
=\bigcap_{i=1}^r I_i.
\]
Applying the same argument to each nonempty
subfamily proves the first assertion.
The vanishing of $H^p(C^\bullet)$ for $p>0$,
together with this identification of $H^0(C^\bullet)$,
gives the exact sequence \eqref{eq:ie-sums}.

For the second sequence, consider the complexes
$D_i=[I_i\to R]$ in homological degrees $1,0$.
The quotient map $R\to Q_i$ induces a
quasi-isomorphism $D_i\to Q_i[0]$.
By Lemma~\ref{lema:mixed-ideals}, the higher
multiple Tor modules vanish for every choice
of the terms of the $D_i$.
We may therefore apply
Lemma~\ref{lema:two-term-comparison}, regarding
the $D_i$ as complexes in cohomological degrees
$-1,0$. Their ordinary tensor product represents
\[
Q_1\Lt\cdots\Lt Q_r
\simeq (R/J_{[r]})[0],
\]
where the last isomorphism follows from strong
Tor-independence.

By the multiplication isomorphisms already established,
this tensor product identifies with the homological
complex $L_\bullet$ whose terms are
\[
L_p=\bigoplus_{|T|=p}I_T
\quad(p\ge1),
\qquad
L_0=R.
\]
Its differentials are the alternating sums of
the inclusions
\[
I_T\longrightarrow I_{T\setminus\{a\}},
\qquad a\in T,
\]
with the convention $I_\varnothing=R$.
Consequently,
\[
H_p(L_\bullet)=0\quad(p>0),
\qquad
H_0(L_\bullet)\cong R/J_{[r]}.
\]

Let $U_\bullet$ be the augmented simplex complex
with terms
\[
U_p=\bigoplus_{|T|=p}R
\quad(0\le p\le r)
\]
and the same signed deletion maps.
Equivalently, $U_\bullet$ is the tensor product
of $r$ copies of the two-term complex
$[R\xrightarrow{\mathrm{id}}R]$ in homological
degrees $1,0$. It is therefore contractible.

The natural inclusions $I_T\subseteq R$ give
an inclusion of complexes
$L_\bullet\subseteq U_\bullet$.
Writing $V_\bullet=U_\bullet/L_\bullet$, we have
a short exact sequence of complexes
\[
0\longrightarrow L_\bullet
\longrightarrow U_\bullet
\longrightarrow V_\bullet
\longrightarrow0,
\]
where
\[
V_p=P_p\quad(p\ge1),
\qquad V_0=0.
\]
The differential of $V_\bullet$ is induced by
the alternating quotient maps
\[
R/I_T\longrightarrow R/I_{T\setminus\{a\}},
\qquad a\in T,\quad |T|\ge2.
\]

Since $U_\bullet$ is acyclic, the long exact
homology sequence gives isomorphisms
\[
H_p(V_\bullet)\cong H_{p-1}(L_\bullet)
\qquad(p\ge1).
\]
These homology modules vanish for $p\ge2$.
As $V_0=0$, the homology of $V_\bullet$ is
concentrated in degree one, where
\[
H_1(V_\bullet)
=\operatorname{coker}(P_2\to P_1)
\cong R/J_{[r]},
\]
with $P_2=0$ when $r=1$.

The last isomorphism is induced by the connecting
homomorphism. Since the differential $U_1\to U_0$
is the summation map, the corresponding augmentation
\[
P_1=\bigoplus_{i=1}^r R/I_i
\longrightarrow R/J_{[r]}
\]
is obtained by summing representatives.
This gives the exact sequence \eqref{eq:ie-products}
and completes the proof.
\end{proof}

\begin{proposicao}[Inclusion--exclusion identities]
\label{prop:ie}
Let $I_1,\dots,I_r$ be strongly Tor-independent
ideals of $R$, and retain the notation of
Proposition~\ref{prop:exact-ie}.
Let $\lambda$ be an invariant with values in an
abelian group, defined on a class of finite
$R$-modules closed under direct summands and
containing all the terms and images of the
exact complexes \eqref{eq:ie-sums} and
\eqref{eq:ie-products}.
Assume that $\lambda$ is additive on short exact
sequences in this class. Then
\[
\lambda(R/I_{[r]})
=\sum_{\varnothing\ne T\subseteq[r]}
(-1)^{|T|-1}\lambda(R/J_T)
\]
and
\[
\lambda(R/J_{[r]})
=\sum_{\varnothing\ne T\subseteq[r]}
(-1)^{|T|-1}\lambda(R/I_T).
\]
\end{proposicao}

\begin{proof}
Since all the terms and images of the two exact
complexes belong to the given class, we may
decompose these complexes into short exact
sequences and apply additivity of $\lambda$.
The resulting alternating sums give
\[
\begin{aligned}
\lambda(R/I_{[r]})
&=\sum_{p=1}^r(-1)^{p-1}\lambda(\Xi^p),\\
\lambda(R/J_{[r]})
&=\sum_{p=1}^r(-1)^{p-1}\lambda(P_p).
\end{aligned}
\]
As the class is closed under direct summands,
additivity on short exact sequences gives
additivity on the finite direct sums $\Xi^p$
and $P_p$. Thus
\[
\lambda(\Xi^p)
=\sum_{|T|=p}\lambda(R/J_T),
\qquad
\lambda(P_p)
=\sum_{|T|=p}\lambda(R/I_T).
\]
Substituting these expressions into the preceding
alternating sums gives the desired identities.
\end{proof}

The proposition applies, for instance, to length
when all the modules involved have finite length,
and to Hilbert series over a standard graded
algebra over a field, since the maps in the
two complexes preserve degree.

When $(R,\m)$ is local, one may also take
$\lambda=e_d$, the Hilbert--Samuel multiplicity
in dimension $d$, defined by $e_d(N)=e(\m,N)$
if $\dim_R N=d$, and $e_d(N)=0$ if
$\dim_R N<d$ or $N=0$.
This invariant is additive on short exact sequences
of finite modules of dimension at most $d$
\cite[Corollary~4.7.7]{BH98}.

It therefore suffices to assume that
$\dim_R R/I_i\le d$ for every $i$.
Indeed, for every nonempty subset $T\subseteq[r]$,
\[
\Supp(R/I_T)=\bigcup_{i\in T}\Supp(R/I_i),
\qquad
\Supp(R/J_T)=\bigcap_{i\in T}\Supp(R/I_i).
\]
It follows that all the terms and images of
\eqref{eq:ie-sums} and \eqref{eq:ie-products}
have dimension at most $d$.

\begin{exemplo}[Hilbert series]
Let $R=k[X_1,\dots,X_n]$ be endowed with the
standard grading, and let $J_1,\dots,J_s$ be
nonempty, pairwise disjoint subsets of $[n]$.
For $1\le i\le s$, put $B_i=(X_j:j\in J_i)$,
and for each nonempty subset $T\subseteq[s]$, set
\[
d_T=\sum_{i\in T}|J_i|.
\]

For any subfamily of the ideals $B_i$, the
concatenation of the corresponding sequences
of variables is a regular sequence.
The tensor product of their Koszul resolutions
is the Koszul complex of this concatenated
sequence. Thus the ideals $B_1,\dots,B_s$
are strongly Tor-independent; see also
\cite[proof of Proposition~4.17]{BCH}.

Since $R/\sum_{i\in T}B_i$ is a polynomial
ring in $n-d_T$ variables, its Hilbert series is
\[
H_{R/\sum_{i\in T}B_i}(t)
=\frac{1}{(1-t)^{n-d_T}}.
\]
Applying Proposition~\ref{prop:ie} to the
Hilbert series gives
\[
H_{R/B_1\cdots B_s}(t)
=\sum_{\varnothing\ne T\subseteq[s]}
\frac{(-1)^{|T|-1}}{(1-t)^{n-d_T}}.
\]
For instance, when $n=s=2$, $J_1=\{1\}$ and
$J_2=\{2\}$, the formula gives
\[
H_{R/(X_1X_2)}(t)
=\frac{2}{1-t}-1
=\frac{1+t}{1-t}.
\]

The same formula can be obtained directly by
counting monomials. Since the sets $J_i$ are
pairwise disjoint, a monomial belongs to
$B_1\cdots B_s$ if and only if it contains
at least one variable from each $J_i$.
Consequently, the monomials outside this product
are precisely those that omit all the variables
of at least one $J_i$. Applying inclusion--exclusion
to these sets of monomials gives the formula above.
\end{exemplo}

\subsection{The graded case: Hilbert series and Bézout's formula}

\begin{proposicao}[Alternating Hilbert series]
\label{prop:hilbalt}
Let $R=k[X_1,\dots,X_n]$ be endowed with the
standard grading, and let $M_1,\dots,M_s$ be
finitely generated graded $R$-modules.
Then the multiple Tor modules
$\Tor_i^R(M_1,\dots,M_s)$ are finitely generated
graded $R$-modules, and
\[
\sum_{i\ge0}(-1)^i
H_{\Tor_i^R(M_1,\dots,M_s)}(t)
=
H_R(t)^{1-s}\prod_{j=1}^s H_{M_j}(t),
\]
where $H_R(t)=(1-t)^{-n}$.
\end{proposicao}

\begin{proof}
By Hilbert's syzygy theorem, each $M_j$ admits
a finite graded free resolution
$F^j_\bullet\to M_j$.
For finitely generated graded free $R$-modules
$A_1,\dots,A_s$, the identity
\[
R(-a_1)\otimes_R\cdots\otimes_R R(-a_s)
\cong R(-a_1-\cdots-a_s)
\]
gives
\[
H_{A_1\otimes_R\cdots\otimes_R A_s}(t)
=H_R(t)^{1-s}\prod_{j=1}^s H_{A_j}(t).
\]

The total tensor product
\[
G_\bullet=F^1_\bullet\otimes_R\cdots
\otimes_R F^s_\bullet
\]
is a bounded complex of finitely generated
graded free modules whose homology consists
of the multiple Tor modules.
In particular, these homology modules are
finitely generated and graded.

Since
\[
G_\ell=
\bigoplus_{p_1+\cdots+p_s=\ell}
F^1_{p_1}\otimes_R\cdots\otimes_R F^s_{p_s},
\]
the additivity of Hilbert series and the preceding
formula give
\[
H_{G_\ell}(t)
=H_R(t)^{1-s}
\sum_{p_1+\cdots+p_s=\ell}
\prod_{j=1}^s H_{F^j_{p_j}}(t).
\]

Taking alternating sums and using the
Euler--Poincaré formula, we obtain
\[
\begin{aligned}
\sum_{i\ge0}(-1)^i
H_{\Tor_i^R(M_1,\dots,M_s)}(t)
&=\sum_{\ell\ge0}(-1)^\ell H_{G_\ell}(t)\\
&=H_R(t)^{1-s}
\prod_{j=1}^s
\left(\sum_{p\ge0}(-1)^p
H_{F^j_p}(t)\right).
\end{aligned}
\]
Since each $F^j_\bullet$ resolves $M_j$, we have
\[
\sum_{p\ge0}(-1)^p H_{F^j_p}(t)=H_{M_j}(t).
\]
Substitution gives the desired identity.
\end{proof}

\begin{corolario}[Bézout-type formula]
\label{cor:bezout}
Under the hypotheses of
Proposition~\ref{prop:hilbalt}, suppose that
every $M_j$ is nonzero and that
$M_1\otimes_R\cdots\otimes_R M_s$ has finite
length.
Let $\m=(X_1,\dots,X_n)$ be the homogeneous
maximal ideal of $R$, and write
\[
\chi=\chi^{R_\m}
\bigl((M_1)_\m,\dots,(M_s)_\m\bigr).
\]
Put $c_j=n-\dim_R M_j$, and let $e(M_j)$ denote
the graded multiplicity of $M_j$, characterized
by
\[
H_{M_j}(t)
=e(M_j)(1-t)^{-\dim_R M_j}
+O\bigl((1-t)^{1-\dim_R M_j}\bigr)
\]
as $t\to1$.
Then $\sum_{j=1}^s c_j\ge n$ and
\[
\chi=
\begin{cases}
0,
&\text{if }\displaystyle\sum_{j=1}^s c_j>n,\\[4pt]
\displaystyle\prod_{j=1}^s e(M_j),
&\text{if }\displaystyle\sum_{j=1}^s c_j=n.
\end{cases}
\]
\end{corolario}

\begin{proof}
Localization at $\m$ preserves the dimension
of every nonzero finitely generated graded
$R$-module.
Moreover, its graded multiplicity agrees with
the Hilbert--Samuel multiplicity of the
localized module.

For each $j$, write
\[
H_{M_j}(t)
=\frac{U_j(t)}{(1-t)^{n-c_j}},
\]
where $U_j(t)\in\mathbb Z[t,t^{-1}]$ and
$U_j(1)=e(M_j)>0$
\cite[Corollary~4.1.8 and Proposition~4.1.9]{BH98}.
By Proposition~\ref{prop:hilbalt},
\[
\begin{aligned}
\sum_{i\ge0}(-1)^i
H_{\Tor_i^R(M_1,\dots,M_s)}(t)
&=(1-t)^{n(s-1)}
\prod_{j=1}^s
\frac{U_j(t)}{(1-t)^{n-c_j}}\\
&=\left(\prod_{j=1}^s U_j(t)\right)
(1-t)^{\sum_{j=1}^s c_j-n}.
\end{aligned}
\]

Each multiple Tor module is annihilated by
$\operatorname{Ann}_R M_j$ for every $j$,
since the scalar action can be taken through
any factor of the derived tensor product.
Consequently,
\[
\Supp\Tor_i^R(M_1,\dots,M_s)
\subseteq
\bigcap_{j=1}^s\Supp M_j
=\Supp(M_1\otimes_R\cdots\otimes_R M_s).
\]
As the ordinary tensor product has finite length
and the multiple Tor modules are finitely
generated, each of them has finite length.

Every finite-length graded $R$-module $N$
is supported at $\m$ and satisfies
\[
H_N(1)=\dim_k N
=\length_R N
=\length_{R_\m}N_\m.
\]
Its Hilbert series is a Laurent polynomial,
since nonzero homogeneous components may
occur in negative degrees.

Consequently, the alternating sum
\[
P(t)=\sum_{i\ge0}(-1)^i
H_{\Tor_i^R(M_1,\dots,M_s)}(t)
\]
is a Laurent polynomial.
By compatibility of multiple Tor with
localization, we have $P(1)=\chi$.

Since
\[
P(t)=\left(\prod_{j=1}^s U_j(t)\right)
(1-t)^{\sum_{j=1}^s c_j-n}
\]
and $\prod_{j=1}^s U_j(1)\ne0$, regularity of
$P(t)$ at $t=1$ forces
\[
\sum_{j=1}^s c_j\ge n.
\]
This gives another proof of
Theorem~\ref{teo:serre}\textup{(A1)}
in the graded setting.

Evaluating at $t=1$ now gives $\chi=0$ if
$\sum_{j=1}^s c_j>n$, whereas in the case of
equality we obtain
\[
\chi=\prod_{j=1}^s U_j(1)
=\prod_{j=1}^s e(M_j).
\]
\end{proof}

\begin{exemplo}[Graded intersections]
\label{ex:grad}
The following computations, based on Koszul
resolutions, illustrate
Proposition~\ref{prop:hilbalt} in arbitrary
characteristic.

\begin{enumerate}
\item[\textup{(a)}]
Let $R=k[x,y]$ and consider the modules
$M_1=R/(x)$, $M_2=R/(y)$ and $M_3=R/(x+y)$.
Their derived tensor product is represented
by the Koszul complex on $x,y,x+y$.
Since $x+y$ is redundant, a homogeneous change
of basis identifies this complex with
\[
K_\bullet(x,y;R)\otimes_R
[R(-1)\xrightarrow{0}R],
\]
where the two-term factor is placed in homological
degrees $1,0$.
As $x,y$ is a regular sequence, we obtain
\[
\Tor_0^R(M_1,M_2,M_3)\cong k,
\qquad
\Tor_1^R(M_1,M_2,M_3)\cong k(-1),
\]
and all higher multiple Tor modules vanish.
The alternating sum of their Hilbert series is
\[
1-t=(1-t)^4(1-t)^{-3},
\]
as predicted by Proposition~\ref{prop:hilbalt}.
In particular, $\chi=0$;
see also Example~\ref{ex:retas}.

\item[\textup{(b)}]
Let $R=k[x,y]$ and take $M_1=M_2=M_3=k$.
Tensoring two Koszul resolutions of $k$ with
the third factor $k$ gives a complex with
zero differentials. Hence
\[
\Tor_i^R(k,k,k)
\cong k(-i)^{\oplus\binom{4}{i}}
\qquad(0\le i\le4),
\]
and these modules vanish for $i>4$.
The alternating sum of their Hilbert series is
\[
\sum_{i=0}^4(-1)^i\binom{4}{i}t^i
=(1-t)^4=H_R(t)^{-2}H_k(t)^3.
\]
Compare Example~\ref{ex:kkk}.

\item[\textup{(c)}]
Let $R=k[x,y,z]$ and take
$M_1=M_2=R/(x)$ and $M_3=R/(y)$.
Since $x,y$ is a regular sequence,
$\Tor_i^R(M_1,M_3)=0$ for every $i>0$, and hence
\[
M_1\Lt M_3\simeq R/(x,y).
\]
By associativity and symmetry of the derived
tensor product,
\[
M_1\Lt M_2\Lt M_3
\simeq R/(x,y)\Lt R/(x).
\]
Tensoring the Koszul resolution of $R/(x)$
with $R/(x,y)$ gives the complex
\[
[k[z](-1)\xrightarrow{0}k[z]]
\]
in homological degrees $1,0$.
Consequently,
\[
\Tor_0^R(M_1,M_2,M_3)\cong k[z],
\qquad
\Tor_1^R(M_1,M_2,M_3)\cong k[z](-1),
\]
and all higher multiple Tor modules vanish.
The alternating sum of their Hilbert series is
\[
\frac{1}{1-t}-\frac{t}{1-t}
=1
=H_R(t)^{-2}\prod_{j=1}^3 H_{M_j}(t).
\]
Here the ordinary tensor product has infinite
length, so Proposition~\ref{prop:hilbalt}
applies, but Corollary~\ref{cor:bezout} does not.
\end{enumerate}

For an instance of proper intersection, consider
$R/(x^2)$ and $R/(y)$ over $R=k[x,y]$.
Corollary~\ref{cor:bezout} gives
\[
\chi=2\cdot1=2
=\length_R\bigl(R/(x^2,y)\bigr).
\]
\end{exemplo}

\subsection{A tangent-cone criterion for equality}

We begin by lifting graded free resolutions to
filtered free resolutions. This construction
does not require any assumption on the characteristic.

\begin{lema}[Lifting graded free resolutions]
\label{lema:filtered-resolution}
Let $(R,\m)$ be a complete regular local ring,
put $G=\operatorname{gr}_{\m}R$, and let $M$ be
a finite $R$-module with its $\m$-adic filtration.
There exists a finite free resolution
$F_\bullet\to M$, equipped with decreasing
filtrations on its terms, such that the augmentation
and all differentials are strict filtered maps
and
\[
\operatorname{gr}F_\bullet
\longrightarrow\operatorname{gr}_{\m}M
\]
is a minimal graded free resolution over $G$.
\end{lema}

\begin{proof}
For a filtered module $L$, write
\[
\operatorname{gr}^t L
=\mathcal F^tL/\mathcal F^{t+1}L.
\]
Recall that a filtered map $f:E\to L$ is strict if
\[
f(\mathcal F^tE)=f(E)\cap\mathcal F^tL
\]
for every integer $t$.
All filtrations considered below are exhaustive,
separated and complete. They are also good, in the
sense that their terms are finite submodules and
\[
\m\mathcal F^tL\subseteq\mathcal F^{t+1}L,
\]
with equality for all sufficiently large $t$.
In particular, the topology defined by a good
filtration on a finite module coincides with its
$\m$-adic topology.

Let $L$ be a finite module equipped with such a
filtration. Choose lifts
$v_\nu\in\mathcal F^{a_\nu}L$ of a minimal
homogeneous generating set of $\operatorname{gr}L$,
where $a_\nu$ is the degree of the corresponding
generator. Set $E=\bigoplus_\nu Re_\nu$ and equip
it with the shifted filtration
\[
\mathcal F^tE
=\bigoplus_\nu\m^{\max(t-a_\nu,0)}e_\nu.
\]
Then
\[
\operatorname{gr}E
\cong\bigoplus_\nu G(-a_\nu).
\]
The homomorphism $f:E\to L$ defined by
$e_\nu\mapsto v_\nu$ is filtered, and the
induced map $\operatorname{gr}f$ is surjective
by construction.

Given $y\in\mathcal F^tL$, choose
$x_0\in\mathcal F^tE$ such that
$y-f(x_0)\in\mathcal F^{t+1}L$.
Continuing in this way, we obtain elements
$x_j\in\mathcal F^{t+j}E$ satisfying
\[
y-f(x_0+\cdots+x_j)
\in\mathcal F^{t+j+1}L.
\]
Since $E$ is a finite free module over the
complete ring $R$, the series $\sum_{j\ge0}x_j$
converges to an element $x\in\mathcal F^tE$.
Continuity of $f$ and separation of the
filtration on $L$ give $f(x)=y$.
Thus
\[
f(\mathcal F^tE)=\mathcal F^tL
\]
for every $t$, proving that $f$ is surjective
and strict.

Equip $K=\ker f$ with the induced filtration
\[
\mathcal F^tK=K\cap\mathcal F^tE.
\]
By the Artin--Rees lemma, this filtration is
good. Since $K$ is finite over the complete
Noetherian local ring $R$, it is also complete
and separated for the induced filtration.

The sequence
\[
0\longrightarrow\operatorname{gr}K
\longrightarrow\operatorname{gr}E
\longrightarrow\operatorname{gr}L
\longrightarrow0
\]
is exact. Indeed, if $x\in\mathcal F^tE$ and
$f(x)\in\mathcal F^{t+1}L$, strictness gives
$x'\in\mathcal F^{t+1}E$ such that $f(x')=f(x)$.
Then $x-x'\in\mathcal F^tK$ represents the
original class of $x$ in $\operatorname{gr}^tE$.
Injectivity of the first map follows from the
definition of the induced filtration.

Starting with $L=M$, we repeat this construction
on each successive kernel. At every stage the
graded free module is chosen using a minimal
homogeneous generating set of the corresponding
graded kernel. The resulting associated graded
complex is therefore a minimal graded free
resolution of $\operatorname{gr}_{\m}M$.
The differentials of the lifted resolution are
strict, since the successive kernels carry the
induced filtrations.

As $R$ is regular, $G$ is a polynomial ring
over the residue field of $R$, and Hilbert's
syzygy theorem ensures that the minimal graded
resolution terminates after at most $\dim R$
steps. At that point the remaining kernel has
zero associated graded module. Since its
filtration is exhaustive and separated, the
kernel itself is zero. This completes the
construction of the required filtered free
resolution.
\end{proof}

\begin{teorema}[Equality from the associated graded modules]
\label{teo:tangent}
Let $(R,\m,k)$ be a regular local ring of
dimension $n$, and put $G=\operatorname{gr}_{\m}R$.
Let $M_1,\dots,M_s$ be nonzero finite
$R$-modules such that
$M_1\otimes_R\cdots\otimes_R M_s$ has finite
length and
\[
\sum_{j=1}^s\codim_R M_j=n.
\]
If the $G$-module
\[
\operatorname{gr}_{\m}(M_1)\otimes_G\cdots
\otimes_G\operatorname{gr}_{\m}(M_s)
\]
has finite length, then
\[
\chi^R(M_1,\dots,M_s)
=\prod_{j=1}^s e_R(M_j).
\]

Conversely, if $R$ contains a field and every
$M_j$ is equidimensional, then equality implies
that the displayed tensor product has finite
length.
\end{teorema}

\begin{proof}
Completion preserves dimensions, the multiple Euler
characteristic, Hilbert--Samuel multiplicities and
the associated graded modules.

For the converse, we also need that completion
preserves equidimensionality in the present setting.
Since a regular local ring is Cohen--Macaulay,
it is universally catenary
\cite[Lemma~10.105.9, Tag~00NM]{Stacks}.
For every prime ideal $\mathfrak p$ of $R$,
the quotient $R/\mathfrak p$ is therefore
universally catenary
\cite[Lemma~10.105.7, Tag~00NK]{Stacks},
and hence formally catenary by Ratliff's theorem
\cite[Proposition~15.111.5, Tag~0AW6]{Stacks}.

Applying the definition of formal catenarity
\cite[Definition~15.111.1, Tag~0AW2]{Stacks}
to the minimal prime $(0)$ of the domain
$R/\mathfrak p$, we conclude that
\[
\widehat{R/\mathfrak p}
\cong\widehat R/\mathfrak p\widehat R
\]
is equidimensional of dimension $\dim R/\mathfrak p$.

Suppose now that $M_j$ is equidimensional.
By flatness of completion, every minimal prime
$\mathfrak q$ of $\Supp_{\widehat R}\widehat M_j$
lies over a minimal prime $\mathfrak p$ of
$\Supp_R M_j$ and is minimal over
$\mathfrak p\widehat R$. Consequently,
\[
\dim\widehat R/\mathfrak q
=\dim R/\mathfrak p
=\dim_R M_j.
\]
Thus $\widehat M_j$ is equidimensional.
We may therefore assume throughout the proof
that $R$ is complete.

Since $R$ is regular, $G$ is a polynomial ring
over $k$ in $n$ variables.
For each $j$, let $F^j_\bullet\to M_j$ be a
filtered free resolution provided by
Lemma~\ref{lema:filtered-resolution}.
Consider their total tensor product
\[
F_\bullet=
F^1_\bullet\otimes_R\cdots\otimes_R F^s_\bullet,
\]
equipped with the total filtration.

More explicitly, if $e_1,\dots,e_s$ are
filtered free basis elements of respective
degrees $a_1,\dots,a_s$, the induced filtration
on the free summand generated by
$e_1\otimes\cdots\otimes e_s$ is
\[
\mathcal F^t
R(e_1\otimes\cdots\otimes e_s)
=
\m^{\max(t-a_1-\cdots-a_s,0)}
(e_1\otimes\cdots\otimes e_s).
\]
Thus the shifts add under tensor products,
and the associated graded complex identifies with
\[
\operatorname{gr}F_\bullet
\cong
\operatorname{gr}F^1_\bullet\otimes_G\cdots
\otimes_G\operatorname{gr}F^s_\bullet.
\]
In particular,
\[
H_i(\operatorname{gr}F_\bullet)
\cong
\Tor_i^G
\bigl(\operatorname{gr}_{\m}M_1,\dots,
\operatorname{gr}_{\m}M_s\bigr).
\]

Suppose that the ordinary tensor product of the
associated graded modules has finite length.
By the support property of multiple Tor, every
homology module of $\operatorname{gr}F_\bullet$
has finite length. Since the complex is bounded,
there exists an integer $b$ such that
\[
H_i(\operatorname{gr}F_\bullet)_t=0
\qquad\text{for every }i\text{ and }t\ge b.
\]

We claim that the subcomplex
$\mathcal F^bF_\bullet$ is acyclic.
Indeed, let $u\in\mathcal F^bF_i$ be a cycle.
Its class in $\operatorname{gr}^bF_i$
is a boundary, so there exists
$v_0\in\mathcal F^bF_{i+1}$ such that
\[
u-d_{i+1}(v_0)\in\mathcal F^{b+1}F_i.
\]
This difference is again a cycle.
Repeating the argument, we obtain elements
$v_j\in\mathcal F^{b+j}F_{i+1}$ satisfying
\[
u-d_{i+1}(v_0+\cdots+v_j)
\in\mathcal F^{b+j+1}F_i.
\]
Completeness of $F_{i+1}$ ensures that the
series $\sum_{j\ge0}v_j$ converges to some
$v\in\mathcal F^bF_{i+1}$.
By continuity of the differential and separation
of the filtration, $d_{i+1}(v)=u$.
Hence every cycle of $\mathcal F^bF_\bullet$
is a boundary, proving the claim.

The quotient complex
$F_\bullet/\mathcal F^bF_\bullet$ therefore
has the same homology as $F_\bullet$.
Its terms have finite length, and their induced
filtrations have only finitely many nonzero
successive quotients, since each $F_i$ is a finite
free module with finitely many filtration shifts.

By the Euler--Poincaré formula,
\[
\begin{aligned}
\chi^R(M_1,\dots,M_s)
&=\sum_i(-1)^i
\length_R(F_i/\mathcal F^bF_i)\\
&=\sum_{t<b}\sum_i(-1)^i
\dim_k\operatorname{gr}^tF_i\\
&=\sum_i(-1)^i
\length_G H_i(\operatorname{gr}F_\bullet).
\end{aligned}
\]
The last equality follows by applying the
Euler--Poincaré formula in each internal degree
and using the vanishing of the graded homology
in degrees $t\ge b$.
Here we also use the fact that a finite-length
graded $G$-module is supported at the homogeneous
maximal ideal and has length equal to its
$k$-dimension.

Since passage to associated graded modules
preserves dimension and multiplicity, we have
\[
\sum_{j=1}^s
\codim_G\operatorname{gr}_{\m}M_j=n,
\qquad
e_G(\operatorname{gr}_{\m}M_j)=e_R(M_j).
\]
Corollary~\ref{cor:bezout}, applied over $G$,
therefore gives
\[
\begin{aligned}
\chi^R(M_1,\dots,M_s)
&=\sum_i(-1)^i
\length_G H_i(\operatorname{gr}F_\bullet)\\
&=\prod_{j=1}^s
e_G(\operatorname{gr}_{\m}M_j)
=\prod_{j=1}^s e_R(M_j).
\end{aligned}
\]
This proves the sufficient condition.

For the converse, suppose that $R$ contains a
field, that every $M_j$ is equidimensional,
and that
\[
\chi^R(M_1,\dots,M_s)=\prod_{j=1}^s e_R(M_j).
\]
Since $R$ is complete, we may write
$R=k[[X_1,\dots,X_n]]$ for a coefficient field
$k$.
Using the diagonal construction of
Proposition~\ref{prop:diag-equal}, put
\[
S=k[[X_{i,j}:1\le i\le n,\ 1\le j\le s]],
\qquad
P=M_1\widehat\otimes_k\cdots
\widehat\otimes_k M_s,
\]
and regard $R=S/\mathfrak d$ as an $S$-module
via the diagonal map.

By \cite[Corollary~2.9]{Sk}, the completed tensor
product over a field of two equidimensional
finite modules over power-series rings is
equidimensional. Iterating this result shows
that $P$ is equidimensional.
The diagonal quotient $R=S/\mathfrak d$ is
also equidimensional, and its maximal ideal
is the image of the maximal ideal $\m_S$ of $S$.
Since $R$ is regular, we have $e_S(R)=1$.

The dimension formula of
Lemma~\ref{lema:tensorcompl}\textup{(c)} gives
\[
\dim_S P+\dim_S R
=\sum_{j=1}^s\dim_R M_j+n
=ns
=\dim S.
\]
Moreover, the diagonal isomorphism
\[
P\otimes_S R
\cong M_1\otimes_R\cdots\otimes_R M_s
\]
shows that $P\otimes_S R$ has finite length.

The multiplicity computation in the proof of
Proposition~\ref{prop:limite} gives
\[
e_S(P)=\prod_{j=1}^s e_R(M_j).
\]
Together with the diagonal formula and the
assumed equality, this yields
\[
\begin{aligned}
\chi^S(P,R)
&=\chi^R(M_1,\dots,M_s)\\
&=\prod_{j=1}^s e_R(M_j)
=e_S(P)e_S(R).
\end{aligned}
\]

We may therefore apply Skalit's two-factor
equality theorem \cite[Theorem~B]{Sk} to the
pair $(P,R)$ over the equicharacteristic regular
local ring $S$. It follows that
\[
\dim\left(
\operatorname{gr}_{\m_S}P
\otimes_{\operatorname{gr}_{\m_S}S}
\operatorname{gr}_{\m_S}R
\right)=0.
\]

By the associated graded formula for completed
tensor products over a field
\cite[Ch.~V, \S B.2, V-11, p.~134]{Ser75},
we have
\[
\operatorname{gr}_{\m_S}P
\cong
\operatorname{gr}_{\m}M_1\otimes_k\cdots
\otimes_k\operatorname{gr}_{\m}M_s,
\]
with the total grading.
The map
\[
\operatorname{gr}_{\m_S}S
\longrightarrow\operatorname{gr}_{\m_S}R=G
\]
induced by the diagonal identifies the different
copies of each variable.
Consequently, there is a natural isomorphism
\[
\begin{aligned}
&\operatorname{gr}_{\m_S}P
\otimes_{\operatorname{gr}_{\m_S}S}
\operatorname{gr}_{\m_S}R\\
&\qquad\cong
\operatorname{gr}_{\m}M_1\otimes_G\cdots
\otimes_G\operatorname{gr}_{\m}M_s.
\end{aligned}
\]
The module on the right is therefore a
zero-dimensional finite graded $G$-module
and hence has finite length.
\end{proof}

\begin{observacao}
For two factors, the sufficient condition is
the isolated tangent-cone intersection criterion
of Tennison \cite{Ten79}; see also \cite{Sk}.
The filtered argument above establishes the
corresponding implication for arbitrary finite
modules and any number of factors, without
requiring a coefficient field or an assumption
on ramification.

The converse follows from Skalit's Theorem~B
via the multiple diagonal construction.
The equidimensionality hypothesis cannot be
omitted in general, even for two factors
\cite[Example~3.12]{Sk}.
Adjoining copies of $R$ extends his counterexample
to any number of factors $s\ge2$, since $R$ and
$G=\operatorname{gr}_{\m}R$ are the respective
tensor units.

In mixed characteristic, the general converse
remains beyond the scope of our argument;
see \cite[Theorems~C--E]{Sk} for partial results
in the two-factor case.
\end{observacao}

\section{Matlis duality and multiple Ext modules}\label{sec:matlis}

Matlis duality relates multiple Ext to multiple Tor
and provides another expression for the multiple
Euler characteristic. We also study Mayer--Vietoris
spectral sequences, rigidity with finite-length
coefficients, and the lowest and highest nonvanishing
degrees of multiple Ext with coefficients in the
ring itself.

Let $(R,\m,\kappa)$ be a Noetherian local ring and
let $E=E_R(\kappa)$ be the injective hull of its
residue field. We write
\[
(-)^\vee=\Hom_R(-,E)
\]
for the Matlis duality functor. Since $E$ is an
injective cogenerator, this functor is exact and
faithful.

Recall that, for every finite $R$-module $M$,
there is a natural isomorphism
$M^{\vee\vee}\cong\widehat M$, under which the
evaluation map corresponds to the canonical map
from $M$ to its $\m$-adic completion.
This follows from Matlis duality over the complete
local ring $\widehat R$
\cite[\S~3.2]{BH98}, using the natural identification
of $E_R(\kappa)$ with $E_{\widehat R}(\kappa)$
and the isomorphism
\[
\Hom_R(M,E)
\cong
\Hom_{\widehat R}(\widehat M,E).
\]

\begin{definicao}[Multiple Ext]
Let $M_1,\dots,M_t$ and $N$ be $R$-modules,
and choose free resolutions $F^j_\bullet\to M_j$
for $1\le j\le t$. For every $i\ge0$, we define
the \emph{multiple Ext modules} by
\[
\Ext_R^i(M_1,\dots,M_t;N)
:=
H^i\bigl(
\Hom_R(F^1_\bullet\otimes_R\cdots\otimes_R
F^t_\bullet,N)
\bigr).
\]
Since the total tensor product of the resolutions
represents $M_1\Lt\cdots\Lt M_t$ and is a K-projective
complex, there is a natural isomorphism
\[
\Ext_R^i(M_1,\dots,M_t;N)
\cong
\Hom_{D(R)}(M_1\Lt\cdots\Lt M_t,N[i]).
\]
In particular, the definition is independent of
the chosen resolutions.

For $t=1$, these are the usual Ext modules.
For $t=0$, in accordance with the convention that
the empty derived tensor product is $R$, we have
\[
\Ext_R^i(\,;N)=
\begin{cases}
N,& i=0,\\
0,& i>0.
\end{cases}
\]
\end{definicao}

\begin{proposicao}[Formal properties]
\label{prop:extformal}
The following statements hold:
\begin{enumerate}
\item[\textup{(a)}]
For every $i\ge0$, the assignment
\[
(M_1,\dots,M_t;N)
\longmapsto
\Ext_R^i(M_1,\dots,M_t;N)
\]
is additive in each variable, contravariant in
each $M_j$, and covariant in $N$. A short exact
sequence in any of these variables induces
a natural long exact sequence of multiple Ext
modules.

\item[\textup{(b)}]
For every $0\le a\le t$, there is a natural
first-quadrant spectral sequence
\[
\begin{aligned}
E_2^{p,q}
&=
\Ext_R^p\bigl(
M_1,\dots,M_a;
\Ext_R^q(M_{a+1},\dots,M_t;N)
\bigr)\\
&\Longrightarrow
\Ext_R^{p+q}(M_1,\dots,M_t;N).
\end{aligned}
\]
\end{enumerate}
\end{proposicao}

\begin{proof}
The description of multiple Ext in the derived
category gives the functoriality and additivity
asserted in \textup{(a)}. A short exact sequence
in any of the variables determines a distinguished
triangle in $D(R)$. Applying the corresponding
derived tensor and derived Hom functors and
taking cohomology gives the desired long exact
sequence.

For \textup{(b)}, put
\[
A=M_1\Lt\cdots\Lt M_a,
\qquad
B=M_{a+1}\Lt\cdots\Lt M_t,
\]
where an empty derived tensor product is understood
to be $R$. Derived tensor--Hom adjunction gives
a natural isomorphism
\[
\RHom(A\Lt B,N)
\simeq
\RHom(A,\RHom(B,N)).
\]
The complex $Y=\RHom(B,N)$ belongs to $D^+(R)$,
and its cohomology is given by
\[
H^q(Y)
\cong
\Ext_R^q(M_{a+1},\dots,M_t;N).
\]

Choose a complex $P_\bullet$ of free $R$-modules
in nonnegative homological degrees representing
$A$, and a complex $Y^\bullet$ in nonnegative
cohomological degrees representing $Y$.
Since $P_\bullet$ is K-projective, the total
complex of the first-quadrant double complex
\[
C^{p,q}=\Hom_R(P_p,Y^q)
\]
represents $\RHom(A,Y)$.

Each $P_p$ is free, so $\Hom_R(P_p,-)$ is exact
and consequently
\[
H^q\bigl(\Hom_R(P_p,Y^\bullet)\bigr)
\cong
\Hom_R(P_p,H^q(Y)).
\]
Taking cohomology first in the $Y$-direction
therefore gives
\[
E_1^{p,q}=\Hom_R(P_p,H^q(Y)).
\]
Taking cohomology in the other direction yields
\[
\begin{aligned}
E_2^{p,q}
&=H^p\bigl(\Hom_R(P_\bullet,H^q(Y))\bigr)\\
&\cong H^p\bigl(\RHom(A,H^q(Y))\bigr)\\
&\cong
\Ext_R^p\bigl(
M_1,\dots,M_a;
\Ext_R^q(M_{a+1},\dots,M_t;N)
\bigr).
\end{aligned}
\]

Since the double complex lies in the first
quadrant, only finitely many terms occur in
each total degree. The spectral sequence
therefore converges to the cohomology of its
total complex, namely
\[
\begin{aligned}
H^{p+q}\bigl(\RHom(A,Y)\bigr)
&\cong
H^{p+q}\bigl(\RHom(A\Lt B,N)\bigr)\\
&\cong
\Ext_R^{p+q}(M_1,\dots,M_t;N),
\end{aligned}
\]
as asserted.
\end{proof}

\begin{proposicao}[Matlis duality]
\label{prop:matlis}
Let $M_1,\dots,M_t$ and $N$ be $R$-modules.
The following statements hold:
\begin{enumerate}
\item[\textup{(a)}]
For every $i\ge0$, there is a natural isomorphism
\[
\Tor_i^R(M_1,\dots,M_t,N)^\vee
\cong
\Ext_R^i(M_1,\dots,M_t;N^\vee).
\]

\item[\textup{(b)}]
If $M_1,\dots,M_t$ are finitely generated,
then, for every $i\ge0$, there is a natural
isomorphism
\[
\Tor_i^R(M_1,\dots,M_t,N^\vee)
\cong
\Ext_R^i(M_1,\dots,M_t;N)^\vee.
\]
\end{enumerate}
Both isomorphisms are natural in all module
arguments. For $t=1$, they recover the classical
duality formulas relating ordinary Tor and Ext.
\end{proposicao}

\begin{proof}
Choose free resolutions $F^j_\bullet\to M_j$
and consider their total tensor product
\[
F_\bullet
=F^1_\bullet\otimes_R\cdots\otimes_R F^t_\bullet.
\]
This is a complex of free modules concentrated
in nonnegative homological degrees and represents
\[
T'=M_1\Lt\cdots\Lt M_t.
\]
In particular, $F_\bullet$ is both K-projective
and K-flat.

Since $F_\bullet$ is K-flat, the complex
$F_\bullet\otimes_R N$ represents $T'\Lt N$.
The tensor--Hom adjunction gives a natural
isomorphism of complexes
\[
\Hom_R(F_\bullet\otimes_R N,E)
\cong
\Hom_R(F_\bullet,N^\vee).
\]
Moreover, injectivity of $E$ implies that,
for every complex $C_\bullet$ of $R$-modules,
\[
H^i\bigl(\Hom_R(C_\bullet,E)\bigr)
\cong H_i(C_\bullet)^\vee.
\]
Applying this to $C_\bullet=F_\bullet\otimes_R N$
and taking cohomology in the preceding adjunction
isomorphism, we obtain
\[
\begin{aligned}
\Tor_i^R(M_1,\dots,M_t,N)^\vee
&\cong
H^i\bigl(\Hom_R(F_\bullet\otimes_R N,E)\bigr)\\
&\cong
H^i\bigl(\Hom_R(F_\bullet,N^\vee)\bigr)\\
&=\Ext_R^i(M_1,\dots,M_t;N^\vee).
\end{aligned}
\]
This proves \textup{(a)} without any finiteness
assumption on the modules.

Suppose now that $M_1,\dots,M_t$ are finitely
generated. Since $R$ is Noetherian, we may choose
their free resolutions to consist of finite-rank
free modules. Each term $F_p$ of the total
tensor product is then free of finite rank.

For every $p$, the natural evaluation map
\[
F_p\otimes_R N^\vee
\longrightarrow
\Hom_R(\Hom_R(F_p,N),E),
\]
defined by
\[
x\otimes\varphi
\longmapsto
\bigl(g\longmapsto\varphi(g(x))\bigr),
\]
is an isomorphism because $F_p$ is finite free.
These isomorphisms assemble, with the usual
complex conventions, into a natural isomorphism
of complexes
\[
F_\bullet\otimes_R N^\vee
\cong
\Hom_R(\Hom_R(F_\bullet,N),E).
\]
Taking homology and using the exactness of
the Matlis duality functor gives
\[
\begin{aligned}
\Tor_i^R(M_1,\dots,M_t,N^\vee)
&\cong
H_i\bigl(
\Hom_R(\Hom_R(F_\bullet,N),E)
\bigr)\\
&\cong
H^i\bigl(\Hom_R(F_\bullet,N)\bigr)^\vee\\
&=\Ext_R^i(M_1,\dots,M_t;N)^\vee.
\end{aligned}
\]
This proves \textup{(b)}. Naturality follows
from the naturality of the adjunction and
evaluation maps used in the two constructions.
\end{proof}

Note that the only property of $E$ used in the
preceding proof is its injectivity. Thus both
duality formulas remain valid for an arbitrary
injective $R$-module $E$, with $(-)^\vee$
interpreted as $\Hom_R(-,E)$.

For the numerical formula below, we return to
$E=E_R(\kappa)$, so that $\kappa^\vee\cong\kappa$
and Matlis duality preserves the length of
finite-length modules.

\begin{corolario}[Euler characteristic via multiple Ext]
Let $R$ be a regular local ring and let
$M_1,\dots,M_s$ be finitely generated $R$-modules
whose tensor product has finite length.
Then
\[
\chi^R(M_1,\dots,M_s)
=
\sum_{i\ge0}(-1)^i
\length_R
\Ext_R^i(M_1,\dots,M_{s-1};M_s^\vee).
\]
\end{corolario}

\begin{proof}
By Proposition~\ref{prop:matlis}\textup{(a)},
there are natural isomorphisms
\[
\Ext_R^i(M_1,\dots,M_{s-1};M_s^\vee)
\cong
\Tor_i^R(M_1,\dots,M_s)^\vee.
\]
By Lemma~\ref{lema:fin}, the multiple Tor modules
have finite length and vanish in sufficiently
high degrees.

Since $\kappa^\vee\cong\kappa$ and Matlis duality
is exact, each multiple Ext module has finite
length, and
\[
\length_R
\Ext_R^i(M_1,\dots,M_{s-1};M_s^\vee)
=
\length_R\Tor_i^R(M_1,\dots,M_s).
\]
Moreover, these Ext modules vanish in sufficiently
high degrees. The asserted identity therefore
follows by taking alternating sums.
\end{proof}

The preceding corollary does not require
$M_s^\vee$ to be finitely generated. Although
the Matlis dual of a finite module is Artinian,
it need not be finitely generated over $R$.
For example, when $R=k[[x]]$, we have
\[
R^\vee=E_R(k)\cong k((x))/k[[x]],
\]
which is not finitely generated over $R$.

\subsection{Mayer--Vietoris spectral sequences for Ext}

The two exact complexes of
Proposition~\ref{prop:exact-ie} give rise to
Mayer--Vietoris spectral sequences for Ext,
relating the sums and products of strongly
Tor-independent ideals. Analogous patterns occur
in the Mayer--Vietoris spectral sequences for
\v{C}ech cohomology studied by Chardin, Holanda
and Na\'eliton \cite[Theorem~1.1]{CHN}.
In our setting, the connection with the corresponding
Tor spectral sequences is provided by Matlis duality.

\begin{proposicao}
\label{prop:mvext}
Let $I_1,\dots,I_r$ be strongly Tor-independent
ideals of $R$. For every $R$-module $N$, there
exist two natural convergent spectral sequences,
with $1\le p\le r$ and $q\ge0$:
\begin{enumerate}
\item[\textup{(1)}]
\[
\begin{aligned}
E_1^{p,q}
&=
\bigoplus_{i_1<\cdots<i_p}
\Ext_R^q
\bigl(R/(I_{i_1}+\cdots+I_{i_p}),N\bigr)\\
&\Longrightarrow
\Ext_R^{q-p+1}(R/I_1\cdots I_r,N);
\end{aligned}
\]

\item[\textup{(2)}]
\[
\begin{aligned}
E_1^{p,q}
&=
\bigoplus_{i_1<\cdots<i_p}
\Ext_R^q
\bigl(R/I_{i_1}\cdots I_{i_p},N\bigr)\\
&\Longrightarrow
\Ext_R^{p+q-1}
\bigl(R/(I_1+\cdots+I_r),N\bigr).
\end{aligned}
\]
\end{enumerate}
In the displayed indexing, the differentials
on page $a\ge1$ have bidegrees $(-a,1-a)$
in \textup{(1)} and $(a,1-a)$ in \textup{(2)}.

Applying Matlis duality to these spectral sequences
gives the Tor spectral sequences of
\cite[Corollaries~4.7 and~4.11]{BCH},
with coefficient module $N^\vee$.
\end{proposicao}

\begin{proof}
Retain the notation of Proposition~\ref{prop:exact-ie}
and put $\Xi^0=R/I_1\cdots I_r$. The exact sequence
\[
0\longrightarrow\Xi^0\longrightarrow\Xi^1
\longrightarrow\cdots\longrightarrow\Xi^r
\longrightarrow0
\]
identifies $\Xi^0$ in $D(R)$ with the complex
\[
Q^\bullet=[\Xi^1\longrightarrow\cdots
\longrightarrow\Xi^r],
\]
where $\Xi^p$ is placed in cohomological degree
$p-1$.

Choose an injective resolution $N\to J^\bullet$.
The total complex of
\[
\Hom_R(Q^\bullet,J^\bullet)
\]
represents $\RHom(Q^\bullet,N)$.
Taking cohomology first in the $J^\bullet$-direction
gives
\[
E_1^{p,q}
=\Ext_R^q(\Xi^p,N).
\]
Since $\Xi^p$ occurs in cohomological degree $p-1$
in $Q^\bullet$, the term $\Hom_R(\Xi^p,J^q)$
has total degree $q-p+1$. Thus the spectral
sequence converges to
\[
H^{q-p+1}\bigl(\RHom(Q^\bullet,N)\bigr)
\cong
\Ext_R^{q-p+1}
(R/I_1\cdots I_r,N).
\]
Expanding $\Xi^p$ as the direct sum of the
quotients by the corresponding sums of ideals
gives \textup{(1)}.

For the second sequence, the exactness of
\[
0\longrightarrow P_r\longrightarrow\cdots
\longrightarrow P_1
\longrightarrow R/(I_1+\cdots+I_r)
\longrightarrow0
\]
identifies $R/(I_1+\cdots+I_r)$ in $D(R)$ with
\[
P^\bullet=[P_r\longrightarrow\cdots
\longrightarrow P_1],
\]
where $P_p$ is placed in cohomological degree
$1-p$.

The total complex of
$\Hom_R(P^\bullet,J^\bullet)$ therefore
represents
\[
\RHom\bigl(R/(I_1+\cdots+I_r),N\bigr).
\]
Taking cohomology first in the $J^\bullet$-direction
now gives
\[
E_1^{p,q}=\Ext_R^q(P_p,N),
\]
with total degree $p+q-1$. Hence the resulting
spectral sequence converges to
\[
\Ext_R^{p+q-1}
\bigl(R/(I_1+\cdots+I_r),N\bigr),
\]
which gives \textup{(2)} after expanding $P_p$.

In both cases, the first-page differentials
are induced by the maps of the corresponding
exact complex through the contravariant functor
$\Ext_R^q(-,N)$, with the signs determined by
totalization. On page $a$, the differential $d_a$
changes the column index $p$ by $-a$ in
\textup{(1)} and by $a$ in \textup{(2)}.
Since it increases the total cohomological
degree by one, the index $q$ changes by
$1-a$ in both cases, giving the stated bidegrees.

In \textup{(1)}, we index the columns by $p$
rather than $r-p$ (written as $n-p$ in
\cite[Theorem~1.1]{CHN}); in \textup{(2)},
we retain the indexing of \cite{CHN}.
The change of indexing in \textup{(1)} accounts
for the reversal of the horizontal direction
of the differentials.

Each filtration is finite, so the corresponding
spectral sequence converges.

It remains to explain the relation with the
Tor spectral sequences. Since Matlis duality
is exact, dualizing the injective resolution
$N\to J^\bullet$ gives an exact augmented
complex
\[
\cdots\longrightarrow (J^1)^\vee
\longrightarrow (J^0)^\vee
\longrightarrow N^\vee\longrightarrow0.
\]
Moreover, each $(J^q)^\vee$ is flat.
Indeed, for every ideal $\mathfrak a$ of $R$,
Proposition~\ref{prop:matlis}\textup{(b)} gives
\[
\Tor_1^R(R/\mathfrak a,(J^q)^\vee)
\cong
\Ext_R^1(R/\mathfrak a,J^q)^\vee=0,
\]
where the last equality follows from the
injectivity of $J^q$. By the ideal criterion
for flatness, $(J^q)^\vee$ is flat.
Consequently, $(J^\bullet)^\vee$, regarded
as a homological complex, is a flat resolution
of $N^\vee$.

Since the modules $\Xi^p$ and $P_p$ are finitely
generated, the natural evaluation isomorphisms
of Proposition~\ref{prop:matlis}\textup{(b)}
in degree zero give
\[
\begin{aligned}
\Hom_R(\Xi^p,J^q)^\vee
&\cong \Xi^p\otimes_R(J^q)^\vee,\\
\Hom_R(P_p,J^q)^\vee
&\cong P_p\otimes_R(J^q)^\vee.
\end{aligned}
\]
These isomorphisms are compatible with the
differentials and filtrations of the double
complexes, with the corresponding homological
indexing.

Thus dualizing the two Ext spectral sequences
identifies them with the spectral sequences
obtained by tensoring the complexes $Q^\bullet$
and $P^\bullet$ with the flat resolution
$(J^\bullet)^\vee$ of $N^\vee$.
These are precisely the Tor spectral sequences
of \cite[Corollaries~4.7 and~4.11]{BCH}
with coefficient module $N^\vee$.
\end{proof}

The Tor spectral sequences may also be obtained
directly for an arbitrary coefficient module $L$
by tensoring $Q^\bullet$ and $P^\bullet$ with
a flat resolution of $L$.

Conversely, applying Matlis duality to these
Tor spectral sequences gives the corresponding
Ext spectral sequences with coefficient module
$L^\vee$. Indeed, the Matlis dual of a flat
resolution of $L$ is an injective resolution
of $L^\vee$, and tensor--Hom adjunction identifies
the resulting double complexes.

In particular, starting with the Ext spectral
sequences with coefficient module $N$ and
dualizing twice gives the corresponding Ext
spectral sequences with coefficient module
$N^{\vee\vee}$. If $N$ is Matlis reflexive,
the canonical evaluation isomorphism
$N\cong N^{\vee\vee}$ recovers the original
spectral sequences. No reflexivity assumption
is needed for the initial passage from Ext to Tor.

\subsection{Rigidity for multiple Ext modules}

Classical Tor rigidity goes back to Auslander
\cite{Aus61} and was established for arbitrary
regular local rings by Lichtenbaum
\cite[Corollary~1]{Lic66}.
For multiple Tor over regular local rings
containing a field, the corresponding result
was proved by Chardin
\cite[Theorem~1.7(i)]{Cha07} using reduction
to the diagonal; see also
\cite[Theorem~2.6(1)(a)]{BCH}.
We recall the Koszul homology argument underlying
this result and then use Matlis duality to
determine the nonvanishing degrees of multiple
Ext with finite-length coefficients.

\begin{lema}[Rigidity of Koszul homology]
\label{lema:koszul-rigidity}
Let $(S,\mathfrak n)$ be a Noetherian local ring,
let $L$ be a finite $S$-module, and let
$f=(f_1,\dots,f_m)$ be a sequence of elements
of $\mathfrak n$. If
\[
H_i(K_\bullet(f;L))=0
\]
for some $i\ge0$, then
\[
H_j(K_\bullet(f;L))=0
\qquad\text{for every }j\ge i.
\]
\end{lema}

\begin{proof}
We argue by induction on the length $m$ of the
sequence $f$; see also
\cite[Exercise~1.6.31]{BH98}, which describes
the nonvanishing range of Koszul homology.
The assertion is immediate when $m=0$.

Suppose that $m\ge1$ and put
$f'=(f_1,\dots,f_{m-1})$.
Write $H_q(f';L)$ for the homology of
$K_\bullet(f';L)$, and use analogous notation
for $f$.

The Koszul complex $K_\bullet(f;L)$ is the
mapping cone of multiplication by $f_m$ on
$K_\bullet(f';L)$. The associated long exact
homology sequence gives short exact sequences
\[
\begin{aligned}
0&\longrightarrow
H_q(f';L)/f_mH_q(f';L)\\
&\longrightarrow H_q(f;L)\\
&\longrightarrow
(0:_{H_{q-1}(f';L)}f_m)
\longrightarrow0,
\end{aligned}
\]
where $H_{-1}(f';L)=0$.

If $H_i(f;L)=0$, then
\[
H_i(f';L)=f_mH_i(f';L).
\]
Since $H_i(f';L)$ is finite and
$f_m\in\mathfrak n$, Nakayama's lemma implies
that $H_i(f';L)=0$.
By the induction hypothesis,
\[
H_q(f';L)=0
\qquad\text{for every }q\ge i.
\]
Consequently, for $q>i$, both outer terms
in the short exact sequence above vanish,
and hence $H_q(f;L)=0$.
Together with the assumed vanishing in
degree $i$, this proves the assertion.
\end{proof}

\begin{corolario}[Rigidity of multiple Tor]
\label{cor:tor-rigidity}
Let $R$ be a regular local ring containing
a field, and let $L_1,\dots,L_s$ be finite
$R$-modules. If
\[
\Tor_i^R(L_1,\dots,L_s)=0
\]
for some $i\ge0$, then
\[
\Tor_j^R(L_1,\dots,L_s)=0
\qquad\text{for every }j\ge i.
\]
\end{corolario}

\begin{proof}
For each $b$, put
$\widehat L_b=L_b\otimes_R\widehat R$.
By flat base change
(Corollary~\ref{cor:prop}\textup{(e)}),
there are natural isomorphisms
\[
\Tor_j^R(L_1,\dots,L_s)\otimes_R\widehat R
\cong
\Tor_j^{\widehat R}
(\widehat L_1,\dots,\widehat L_s).
\]
Since completion is faithfully flat, it
suffices to prove the assertion over
$\widehat R$.

By Cohen's structure theorem, we may write
\[
\widehat R\cong k[[X_1,\dots,X_n]],
\]
where $k$ is a coefficient field and
$n=\dim R$.
Consider the completed diagonal construction
used in the proof of
Proposition~\ref{prop:diag-equal}, and put
\[
S=k[[X_{a,b}:1\le a\le n,\ 1\le b\le s]]
\]
and
\[
P=\widehat L_1\widehat\otimes_k\cdots
\widehat\otimes_k\widehat L_s.
\]
The diagonal homomorphism $S\to\widehat R$
has kernel generated by the regular sequence
\[
f=(X_{a,b}-X_{a,b+1}:
1\le a\le n,\ 1\le b<s).
\]
By Lemma~\ref{lema:tensorcompl} and the
diagonal isomorphism, we have
\[
\begin{aligned}
\Tor_j^{\widehat R}
(\widehat L_1,\dots,\widehat L_s)
&\cong \Tor_j^S(P,\widehat R)\\
&\cong H_j(K_\bullet(f;P)).
\end{aligned}
\]
The second isomorphism follows from the fact
that $K_\bullet(f;S)$ is a free resolution
of $\widehat R$ over $S$.

Notice that this construction does not
require the ordinary tensor product of the
modules to have finite length.
Since $P$ is a finite $S$-module and the
entries of $f$ belong to the maximal ideal
of $S$, Lemma~\ref{lema:koszul-rigidity}
applies. The assertion follows over
$\widehat R$ and hence, by faithful
flatness, over $R$.
\end{proof}

Before applying rigidity to multiple Ext, we
determine its highest nonvanishing degree.
This requires neither regularity of the ring
nor a finite-length hypothesis on the
coefficient module.

\begin{proposicao}[Highest nonvanishing degree]
\label{prop:top-ext}
Let $R$ be a Noetherian local ring, let
$M_1,\dots,M_s$ be nonzero finite $R$-modules
of finite projective dimension, and let $N$
be a nonzero finite $R$-module. Then
\[
\max\{i:\Ext^i_R(M_1,\dots,M_s;N)\ne0\}
=
\sum_{j=1}^s\pd_R M_j.
\]
\end{proposicao}

\begin{proof}
Choose minimal finite free resolutions
$F^j_\bullet\to M_j$ and put
\[
F_\bullet
=
F^1_\bullet\otimes_R\cdots\otimes_R F^s_\bullet,
\qquad
b=\sum_{j=1}^s\pd_R M_j.
\]
The differentials of $F_\bullet$ have entries
in the maximal ideal $\m$. Moreover,
\[
F_b\ne0,
\qquad
F_i=0\quad\text{for }i>b.
\]
Consequently,
\[
\Ext^b_R(M_1,\dots,M_s;N)
=
\operatorname{coker}
\bigl(
\Hom_R(F_{b-1},N)
\longrightarrow
\Hom_R(F_b,N)
\bigr),
\]
where $F_{-1}=0$ if $b=0$.

The image of this map is contained in
$\m\Hom_R(F_b,N)$. Since $F_b$ is a nonzero
finite free module and $N$ is finite and
nonzero, Nakayama's lemma gives
\[
\Ext^b_R(M_1,\dots,M_s;N)\ne0.
\]
The groups in higher degrees vanish because
$F_\bullet$ is concentrated in homological
degrees $0,\dots,b$.
\end{proof}

\begin{teorema}[Nonvanishing interval for finite-length coefficients]
\label{teo:rigidez}
Let $R$ be a regular local ring containing
a field, let $M_1,\dots,M_t$ be nonzero
finite $R$-modules, and let $N$ be a nonzero
$R$-module of finite length.
Put
\[
b=\sum_{j=1}^t\pd_R M_j.
\]
The following statements hold:
\begin{enumerate}
\item[\textup{(a)}]
If $\Ext_R^i(M_1,\dots,M_t;N)=0$ for some
$i\ge0$, then
\[
\Ext_R^j(M_1,\dots,M_t;N)=0
\qquad\text{for every }j\ge i.
\]

\item[\textup{(b)}]
If $\Ext_R^i(M_1,\dots,M_t;N)=0$ for some
$i\ge0$, then
\[
\Ext_R^i(M_{\sigma(1)},\dots,
M_{\sigma(u)};N)=0
\]
for every $1\le u<t$ and every injection
$\sigma\colon[u]\to[t]$.

\item[\textup{(c)}]
The nonvanishing degrees of multiple Ext
are precisely those in the interval
$0\le i\le b$; that is,
\[
\Ext_R^i(M_1,\dots,M_t;N)\ne0
\quad\Longleftrightarrow\quad
0\le i\le b.
\]
\end{enumerate}
\end{teorema}

\begin{proof}
Since $N$ is nonzero and has finite length,
the same is true of its Matlis dual $N^\vee$.
By Proposition~\ref{prop:matlis}\textup{(b)},
there are natural isomorphisms
\[
\Ext_R^i(M_1,\dots,M_t;N)^\vee
\cong
\Tor_i^R(M_1,\dots,M_t,N^\vee).
\]
The faithfulness of Matlis duality and
Corollary~\ref{cor:tor-rigidity} therefore
give \textup{(a)}.

By Proposition~\ref{prop:top-ext},
\[
\Ext_R^b(M_1,\dots,M_t;N)\ne0,
\]
while all groups in degrees greater than $b$
vanish. If a multiple Ext module vanished
in some degree $0\le i<b$, then \textup{(a)}
would force vanishing in degree $b$, a
contradiction. This proves \textup{(c)}.

Finally, suppose that
$\Ext_R^i(M_1,\dots,M_t;N)=0$ for some
$i\ge0$. By \textup{(c)}, we must have
$i>b$. For every injection
$\sigma\colon[u]\to[t]$, we have
\[
\sum_{j=1}^u\pd_R M_{\sigma(j)}\le b<i.
\]
Another application of
Proposition~\ref{prop:top-ext} gives
\[
\Ext_R^i(M_{\sigma(1)},\dots,
M_{\sigma(u)};N)=0,
\]
which proves \textup{(b)}.
\end{proof}

\begin{observacao}
When $t=1$ and $N$ has finite length,
Matlis duality and Lichtenbaum's rigidity
theorem \cite[Corollary~1]{Lic66} give the
same nonvanishing interval over every
regular local ring, without any restriction
on the characteristic.

For an arbitrary number of factors, the
interval also holds in every characteristic
whenever $N\ne0$ and $\m N=0$.
To see this, let
\[
d_j=\pd_R M_j
\]
and choose a minimal free resolution
$F^j_\bullet\to M_j$ for each $j$.
Since $M_j\ne0$, we have $F^j_0\ne0$.
In fact, every term $F^j_q$ with
$0\le q\le d_j$ is nonzero.
Otherwise, exactness and minimality
would give
\[
F^j_{q+1}
=\operatorname{im}
(F^j_{q+2}\longrightarrow F^j_{q+1})
\subseteq\m F^j_{q+1}.
\]
By Nakayama's lemma, $F^j_{q+1}=0$,
and the same argument would force all
subsequent terms to vanish.
Hence the resolution would have length
smaller than $q\le d_j=\pd_R M_j$,
a contradiction.

Every integer $i$ with $0\le i\le b$
can be written as a sum $i=q_1+\cdots+q_t$
with $0\le q_j\le d_j$.
The corresponding tensor product
$F^1_{q_1}\otimes_R\cdots\otimes_R F^t_{q_t}$
is a nonzero summand of $F_i$.
Consequently,
\[
F_i\ne0
\quad\Longleftrightarrow\quad
0\le i\le b.
\]
Since $\m N=0$ and the differentials of
$F_\bullet$ have entries in $\m$, all
differentials of $\Hom_R(F_\bullet,N)$
are zero. Therefore
\[
\Ext_R^i(M_1,\dots,M_t;N)
\cong\Hom_R(F_i,N),
\]
which is nonzero precisely when
$0\le i\le b$.

In particular, all the conclusions of
Theorem~\ref{teo:rigidez} hold in this
special case. For general finite-length
coefficients and $t>1$, the equal-characteristic
hypothesis is used in our argument to
exclude gaps in the nonvanishing degrees
by means of multiple Tor rigidity, rather
than to determine the highest nonvanishing
degree.

The subfamily assertion in
Theorem~\ref{teo:rigidez}\textup{(b)}
concerns vanishing in the same degree
$i$ for the full family and its subfamilies.
While the corresponding result for multiple
Tor in \cite[Theorem~2.6(1)(b)]{BCH}
is obtained through reduction to the
diagonal, here the assertion follows directly
from the nonvanishing interval in
\textup{(c)} and the projective-dimension
bounds for subfamilies.
\end{observacao}

\subsection{The proper Cohen--Macaulay case and local duality}

\begin{proposicao}[Multiple Ext and canonical modules]
\label{prop:canonico}
Let $R$ be a regular local ring, and let
$M_1,\dots,M_s$ be nonzero finite Cohen--Macaulay
$R$-modules meeting properly, that is,
\[
c:=\sum_{j=1}^s\codim_R M_j=\codim_R M,
\qquad
M=M_1\otimes_R\cdots\otimes_R M_s.
\]
Then
\[
\Ext^i_R(M_1,\dots,M_s;R)
\cong
\begin{cases}
\omega_M,& i=c,\\
0,& i\ne c,
\end{cases}
\]
where $\omega_M$ denotes the canonical module
of $M$.
\end{proposicao}

\begin{proof}
By Proposition~\ref{prop:cm-general}, the module
$M$ is Cohen--Macaulay and
$\Tor_i^R(M_1,\dots,M_s)=0$ for every $i>0$.
Consequently, the canonical augmentation induces
an isomorphism
\[
M_1\Lt\cdots\Lt M_s\simeq M
\]
in $D(R)$, and hence
\[
\Ext^i_R(M_1,\dots,M_s;R)
\cong\Ext^i_R(M,R).
\]
Since $R$ is Gorenstein and $M$ is Cohen--Macaulay
of codimension $c$, we have
$\Ext^i_R(M,R)=0$ for $i\ne c$, while
$\omega_M=\Ext^c_R(M,R)$ is the canonical
module of $M$.
\end{proof}

\begin{observacao}[Local duality for complexes]
\label{obs:duallocal}
Suppose that $(R,\m)$ is a complete regular
local ring of dimension $n$, and let
$M_1,\dots,M_s$ be finite $R$-modules.
Put
\[
T=M_1\Lt\cdots\Lt M_s\in D^b_f(R).
\]
Since the normalized dualizing complex of
$R$ is $R[n]$, Grothendieck's local duality
gives natural isomorphisms
\[
H^j_{\m}(T)^\vee
\cong H^{n-j}(\RHom_R(T,R))
\cong\Ext^{n-j}_R(M_1,\dots,M_s;R).
\]
Here $H^j_{\m}(T)$ denotes the $j$th cohomology
module of $\mathbf R\Gamma_{\m}(T)$;
see \cite[Ch.~VI]{Har66} and
\cite[Lemma~47.18.4, Tag~0AAK]{Stacks}.
For the module case, see also
\cite[Theorem~3.5.8]{BH98}.

Since
\[
H^{-q}(T)\cong\Tor_q^R(M_1,\dots,M_s),
\]
the cohomology spectral sequence for
$\mathbf R\Gamma_{\m}(T)$ takes the form
\[
E_2^{p,-q}
=
H^p_{\m}\bigl(\Tor_q^R(M_1,\dots,M_s)\bigr)
\Longrightarrow H^{p-q}_{\m}(T).
\]
Applying Matlis duality and reindexing by
$a=n-p$, we obtain a convergent spectral
sequence
\[
\widetilde E_2^{a,q}
=
\Ext^a_R\bigl(\Tor_q^R(M_1,\dots,M_s),R\bigr)
\Longrightarrow
\Ext^{a+q}_R(M_1,\dots,M_s;R).
\]
Both spectral sequences are bounded, since $T$
has bounded finite cohomology and $R$ has
finite global dimension.

The latter spectral sequence can also be
obtained directly by applying $\RHom_R(-,R)$
to the canonical truncation filtration of $T$.
Its construction therefore does not require
$R$ to be complete or the use of local duality.

It is analogous to the spectral sequence
used over the diagonal ring $S$ in the
proof of \cite[Theorem~2.6(2)]{BCH}, with
second page
\[
{}^hE_2^{p,q}
\cong
\Ext^q_S\bigl(\Tor_p^R(M_1,\dots,M_s),\omega_S\bigr).
\]
The extreme nonvanishing degrees of multiple
Ext with coefficients in $R$ can, however,
be determined directly, without passing to
the completion or using the diagonal
construction.
\end{observacao}

\begin{teorema}[Extreme nonzero degrees of multiple Ext]
\label{teo:ext-extremes}
Let $R$ be a regular local ring, and let
$M_1,\dots,M_s$ be nonzero finite $R$-modules.
Put
\[
M=M_1\otimes_R\cdots\otimes_R M_s,
\qquad
c=\codim_R M,
\qquad
b=\sum_{j=1}^s\pd_R M_j.
\]
Then
\[
\begin{aligned}
\min\{i:\Ext^i_R(M_1,\dots,M_s;R)\ne0\}
&=c,\\
\max\{i:\Ext^i_R(M_1,\dots,M_s;R)\ne0\}
&=b.
\end{aligned}
\]
Moreover, the canonical augmentation
\[
T=M_1\Lt\cdots\Lt M_s\longrightarrow M
\]
induces natural isomorphisms
\[
\Ext^i_R(M,R)
\xrightarrow{\ \sim\ }
\Ext^i_R(M_1,\dots,M_s;R)
\]
for every $i\le c$.
\end{teorema}

\begin{proof}
The highest nonvanishing degree is given by
Proposition~\ref{prop:top-ext}, with $N=R$.
To determine the lowest one, consider the
canonical truncation triangle
\[
U\longrightarrow T\longrightarrow M
\longrightarrow U[1],
\qquad
U=\tau^{\le-1}T.
\]
For every $q\ge1$, the finite module
\[
H^{-q}(T)\cong\Tor_q^R(M_1,\dots,M_s)
\]
has support contained in $\Supp M$, since
localization commutes with derived tensor
products and
\[
\Supp M=\bigcap_{j=1}^s\Supp M_j.
\]

Since $R$ is a regular local ring of dimension
$n=\dim R$, we have
\[
\htp\mathfrak p+\dim R/\mathfrak p=n
\]
for every prime ideal $\mathfrak p$ of $R$.
Consequently,
\[
c=\codim_R M
=\min\{\htp\mathfrak p:\mathfrak p\in\Supp M\}.
\]
In particular, every prime in
$\Supp H^{-q}(T)$ has height at least $c$.
As $R$ is regular, the grade formula gives
\[
\begin{aligned}
\operatorname{grade}_R H^{-q}(T)
&=\inf_{\mathfrak p\in\Supp H^{-q}(T)}
  \depth R_{\mathfrak p}\\
&\ge c
\end{aligned}
\]
whenever $H^{-q}(T)\ne0$.
Consequently,
\[
\begin{aligned}
H^i\bigl(\RHom_R(H^{-q}(T)[q],R)\bigr)
&\cong\Ext^{i-q}_R(H^{-q}(T),R)\\
&=0
\qquad\text{for }i<c+q.
\end{aligned}
\]

The complex $U$ admits a finite Postnikov
filtration whose successive quotients are
the shifted cohomology modules
$H^{-q}(T)[q]$, with $q\ge1$.
The preceding vanishing, together with
the long exact cohomology sequences associated
with the filtration, shows that
\[
H^i(\RHom_R(U,R))=0
\qquad\text{for }i\le c.
\]

Applying $\RHom_R(-,R)$ to the truncation
triangle gives a distinguished triangle
\[
\RHom_R(M,R)
\longrightarrow\RHom_R(T,R)
\longrightarrow\RHom_R(U,R)
\longrightarrow\RHom_R(M,R)[1].
\]
The associated long exact cohomology sequence
therefore yields the natural isomorphisms
\[
\Ext^i_R(M,R)
\xrightarrow{\ \sim\ }
\Ext^i_R(M_1,\dots,M_s;R)
\]
for every $i\le c$.

The grade formula also gives
\[
\Ext^i_R(M,R)=0
\qquad\text{for }i<c.
\]
It remains to verify nonvanishing in degree
$c$. Since $M\ne0$ by Nakayama's lemma and
$c$ is the minimum of the heights of the
primes in $\Supp M$, we may choose
$\mathfrak p\in\Supp M$ of height $c$.
The prime $\mathfrak p$ is minimal in
$\Supp M$, so $M_{\mathfrak p}$ is a nonzero
module of finite length over the regular
local ring $R_{\mathfrak p}$ of dimension $c$.

Since $\depth_{R_{\mathfrak p}}M_{\mathfrak p}=0$,
the Auslander--Buchsbaum formula gives
\[
\pd_{R_{\mathfrak p}}M_{\mathfrak p}=c.
\]
By Proposition~\ref{prop:top-ext}, applied
to a single module with coefficients in
$R_{\mathfrak p}$,
\[
\Ext^c_{R_{\mathfrak p}}
(M_{\mathfrak p},R_{\mathfrak p})\ne0.
\]
Since $M$ is finitely generated over the
Noetherian ring $R$, it admits a resolution
by finite free modules, and localization
gives
\[
\Ext^c_R(M,R)_{\mathfrak p}
\cong
\Ext^c_{R_{\mathfrak p}}
(M_{\mathfrak p},R_{\mathfrak p})\ne0.
\]
Thus $\Ext^c_R(M,R)\ne0$, and the natural
isomorphism in degree $c$ gives
\[
\Ext^c_R(M_1,\dots,M_s;R)\ne0.
\]
This completes the proof.
\end{proof}

\begin{corolario}[A dual Cohen--Macaulay criterion]
\label{cor:cm-ext}
Under the hypotheses of
Theorem~\ref{teo:ext-extremes}, the following
conditions are equivalent:
\begin{enumerate}
\item[\textup{(a)}]
Every $M_j$ is Cohen--Macaulay and the
intersection is proper.

\item[\textup{(b)}]
The tensor product
$M=M_1\otimes_R\cdots\otimes_R M_s$
is Cohen--Macaulay and
$\Tor_i^R(M_1,\dots,M_s)=0$ for every $i>0$.

\item[\textup{(c)}]
$\displaystyle\sum_{j=1}^s\pd_R M_j=\codim_R M$.

\item[\textup{(d)}]
$\Ext^\bullet_R(M_1,\dots,M_s;R)$ is
concentrated in a single degree.
\end{enumerate}
Under these conditions, the unique nonzero
multiple Ext module occurs in degree
$c=\codim_R M$, and there is a natural
isomorphism
\[
\Ext^c_R(M_1,\dots,M_s;R)\cong\omega_M.
\]
\end{corolario}

\begin{proof}
The equivalence of \textup{(a)}, \textup{(b)}
and \textup{(c)} is
Proposition~\ref{prop:cm-general}.
By Theorem~\ref{teo:ext-extremes}, multiple Ext
is concentrated in a single degree if and
only if its lowest and highest nonvanishing
degrees coincide, that is,
\[
\codim_R M=\sum_{j=1}^s\pd_R M_j.
\]
Thus \textup{(c)} and \textup{(d)} are
equivalent.
The identification of the unique nonzero
group with $\omega_M$ follows from
Proposition~\ref{prop:canonico}.
\end{proof}

\begin{observacao}
Unlike the situation for finite-length
coefficients in Theorem~\ref{teo:rigidez},
the nonvanishing degrees of multiple Ext
with coefficients in $R$ need not form
an interval.

Indeed, let $R$ be a regular local ring
of dimension $n\ge2$, with residue field
$\kappa$. Since $R$ is free and $\kappa$
is Cohen--Macaulay of codimension $n$,
\[
\Ext^i_R(R\oplus\kappa,R)
\cong
\begin{cases}
R,& i=0,\\
\kappa,& i=n,\\
0,& \text{otherwise}.
\end{cases}
\]
Thus all the intermediate Ext modules vanish.
Since $R$ is the unit of the derived tensor
product, adjoining copies of $R$ gives
\[
\Ext^i_R(R\oplus\kappa,R,\dots,R;R)
\cong
\Ext^i_R(R\oplus\kappa,R).
\]
Hence the same example exhibits gaps in the
nonvanishing degrees of multiple Ext for
any number of factors.
\end{observacao}

\begin{exemplo}[Failure of rigidity for arbitrary finite coefficients]
\label{ex:ext-rigidity}
Let $R=k[[x,y]]$, and consider the modules
\[
M_1=R/(x),\qquad M_2=R/(y),\qquad N=R.
\]
Since $x,y$ form a regular sequence,
\[
M_1\Lt M_2\simeq k.
\]
The residue field $k$ is Cohen--Macaulay
of codimension two, so
\[
\Ext^i_R(M_1,M_2;R)
\cong
\begin{cases}
k,& i=2,\\
0,& i\ne2.
\end{cases}
\]
In particular,
\[
\Ext^1_R(M_1,M_2;R)=0,
\qquad
\Ext^2_R(M_1,M_2;R)\ne0.
\]
On the other hand, the free resolution
\[
0\longrightarrow R\xrightarrow{x}R
\longrightarrow M_1\longrightarrow0
\]
gives
\[
\Ext^1_R(M_1;R)\cong R/(x)\ne0.
\]
Thus vanishing in degree one neither forces
vanishing in higher degrees nor persists
upon passing to a subfamily.
Moreover, although
$\pd_R M_1+\pd_R M_2=2$, the nonvanishing
degrees do not form the interval prescribed
by Theorem~\ref{teo:rigidez}\textup{(c)}.
Hence none of the three assertions of
that theorem extends to arbitrary finite
coefficient modules.
\end{exemplo}

\section{Serre's formula via Ext, K-theory and excess intersection}
\label{sec:ext}

\subsection{Euler characteristic, duality and K-theory}

For a complex $C\in D(R)$ with bounded homology
of finite length, we define its Euler characteristic by
\[
\chi(C)=\sum_i(-1)^i\length_R H_i(C).
\]
If $M_1,\dots,M_s$ are finite modules over a
regular local ring $R$ and their tensor product
has finite length, then Lemma~\ref{lema:fin}
ensures that the derived tensor product
\[
T=M_1\Lt\cdots\Lt M_s
\]
has bounded homology of finite length. Thus
\[
\chi^R(M_1,\dots,M_s)=\chi(T).
\]

\begin{teorema}[Serre's formula via Ext over $R$]
\label{teo:serreext}
Let $(R,\m)$ be a regular local ring of dimension
$n$, and let $M_1,\dots,M_s$ be finite $R$-modules
whose tensor product has finite length.
Then
\[
\Ext_R^j(M_1,\dots,M_s;R)=0
\qquad\text{for }j<n,
\]
and, for every $i\ge0$, there are natural isomorphisms
\[
\Ext_R^{n+i}(M_1,\dots,M_s;R)
\cong
\Tor_i^R(M_1,\dots,M_s)^\vee.
\]
In particular,
\[
\chi^R(M_1,\dots,M_s)
=
(-1)^n\sum_j(-1)^j
\length_R\Ext_R^j(M_1,\dots,M_s;R).
\]
\end{teorema}

\begin{proof}
Since $R$ is regular, the complex
$T=M_1\Lt\cdots\Lt M_s$ is perfect.
Moreover, for every $q$,
\[
\begin{aligned}
\Supp H_q(T)
&\subseteq\bigcap_{j=1}^s\Supp M_j\\
&=\Supp(M_1\otimes_R\cdots\otimes_R M_s)\\
&\subseteq\{\m\}.
\end{aligned}
\]
Consequently, $T_{\mathfrak p}\simeq0$ for
every prime $\mathfrak p\ne\m$.
As localization commutes with derived Hom
from a perfect complex, the cohomology
modules of
\[
T^*:=\RHom_R(T,R)
\]
are finite and supported at $\m$. Hence
\[
\RGam_{\m}(T^*)\simeq T^*.
\]

As $T$ is perfect, derived Hom from $T$
commutes with derived local cohomology. We
therefore have natural isomorphisms
\[
\begin{aligned}
T^*
&\simeq\RGam_{\m}\RHom_R(T,R)\\
&\simeq\RHom_R(T,\RGam_{\m}R).
\end{aligned}
\]
Since $R$ is a Gorenstein local ring of dimension
$n$, its local cohomology is concentrated in
degree $n$, where it is isomorphic to the
injective hull $E=E_R(R/\m)$. Thus
\[
\RGam_{\m}R\simeq E[-n],
\]
and consequently
\[
T^*\simeq\RHom_R(T,E)[-n].
\]
Taking cohomology and using the injectivity
of $E$, we obtain
\[
\begin{aligned}
\Ext_R^j(M_1,\dots,M_s;R)
&=H^j(T^*)\\
&\cong H^{j-n}(\RHom_R(T,E))\\
&\cong H_{j-n}(T)^\vee.
\end{aligned}
\]
As $T$ has no negative homology, the right-hand
side vanishes for $j<n$. Taking $j=n+i$ gives
the asserted duality.

Finally, Matlis duality preserves the length
of finite-length modules, so
\[
\begin{aligned}
\chi^R(M_1,\dots,M_s)
&=\sum_{i\ge0}(-1)^i
\length_R\Ext_R^{n+i}(M_1,\dots,M_s;R)\\
&=(-1)^n\sum_j(-1)^j
\length_R\Ext_R^j(M_1,\dots,M_s;R).
\end{aligned}
\]
This proves the formula.
\end{proof}

When the factors in Theorem~\ref{teo:serreext}
are nonzero, combining its duality isomorphisms
with Proposition~\ref{prop:top-ext} determines
the highest nonvanishing degree of multiple
Tor:
\[
\max\{i:\Tor_i^R(M_1,\dots,M_s)\ne0\}
=
\sum_{j=1}^s\pd_R M_j-n.
\]
For two factors, this is Serre's theorem
\cite[Ch.~V, \S B.6, Theorem~4]{Ser75},
whose proof, attributed to Grothendieck,
uses triple Tor with the residue field.
In equal characteristic, the formula is also
the finite-length case of
\cite[Theorem~1.7(ii)]{Cha07} and
\cite[Theorem~2.6(2)]{BCH}, since the dimension
bound in those results forces the correction
term to vanish.

This degree has a useful interpretation in
terms of the excess and the Cohen--Macaulay
defects of the factors. Under the same hypotheses,
put
\[
\varepsilon=\sum_{j=1}^s\codim_R M_j-n,
\qquad
\delta_j=\dim_R M_j-\depth_R M_j.
\]
By the Auslander--Buchsbaum formula,
\[
\pd_R M_j=\codim_R M_j+\delta_j.
\]
Consequently,
\[
\max\{i:\Tor_i^R(M_1,\dots,M_s)\ne0\}
=
\varepsilon+\sum_{j=1}^s\delta_j.
\]

In particular, the highest nonvanishing degree
is at least the excess, and equality holds
precisely when every factor is Cohen--Macaulay.
An intersection with positive excess therefore
always has nonzero higher Tor, even though
its Euler characteristic vanishes.
In the proper case, the highest nonvanishing
degree is exactly the sum of the Cohen--Macaulay
defects. These conclusions hold in every
characteristic for nonzero finite modules
over a regular local ring whose tensor product
has finite length.

\begin{corolario}[Duality over Gorenstein and Cohen--Macaulay rings]
\label{cor:gor}
Let $(R,\m)$ be a Noetherian local ring of
dimension $n$, and let $M_1,\dots,M_s$ be finite
$R$-modules of finite projective dimension
whose tensor product has finite length.
The following statements hold:
\begin{enumerate}
\item[\textup{(a)}]
If $R$ is Gorenstein, then
\[
\Ext_R^j(M_1,\dots,M_s;R)=0
\qquad\text{for }j<n,
\]
and there are natural isomorphisms
\[
\Ext_R^{n+i}(M_1,\dots,M_s;R)
\cong\Tor_i^R(M_1,\dots,M_s)^\vee
\]
for every $i\ge0$. In particular,
\[
\chi^R(M_1,\dots,M_s)
=
(-1)^n\sum_j(-1)^j
\length_R\Ext_R^j(M_1,\dots,M_s;R).
\]

\item[\textup{(b)}]
If $R$ is Cohen--Macaulay with canonical module
$\omega$, then
\[
\Ext_R^j(M_1,\dots,M_s;\omega)=0
\qquad\text{for }j<n,
\]
and there are natural isomorphisms
\[
\Ext_R^{n+i}(M_1,\dots,M_s;\omega)
\cong\Tor_i^R(M_1,\dots,M_s)^\vee
\]
for every $i\ge0$. Consequently,
\[
\chi^R(M_1,\dots,M_s)
=
(-1)^n\sum_j(-1)^j
\length_R\Ext_R^j(M_1,\dots,M_s;\omega).
\]
\end{enumerate}
\end{corolario}

\begin{proof}
Since each $M_j$ has finite projective dimension,
the complex $T=M_1\Lt\cdots\Lt M_s$ is perfect.
Let $Z=R$ in the Gorenstein case and $Z=\omega$
in the Cohen--Macaulay case.

The cohomology modules of
\[
\RHom_R(T,Z)\simeq T^*\Lt Z
\]
are finite and supported at $\m$.
As in the proof of Theorem~\ref{teo:serreext},
the perfectness of $T$ gives
\[
\begin{aligned}
\RHom_R(T,Z)
&\simeq\RGam_{\m}\RHom_R(T,Z)\\
&\simeq\RHom_R(T,\RGam_{\m}Z).
\end{aligned}
\]

In both cases, $Z$ is a canonical module of
$R$, and
\[
\RGam_{\m}Z\simeq E[-n],
\]
where $E=E_R(R/\m)$.
To see this, we may pass to the completion
$\widehat R$, which preserves the injective
hull of the residue field and the local
cohomology of finite modules. The completion
$\widehat Z=Z\otimes_R\widehat R$ is a canonical
module of $\widehat R$
\cite[Theorem~3.3.5(c)]{BH98}.

Since $\widehat Z$ is Cohen--Macaulay of
dimension $n$, its local cohomology vanishes
outside degree $n$
\cite[Theorem~3.5.7]{BH98}.
By local duality
\cite[Theorem~3.5.8]{BH98},
\[
\begin{aligned}
H^n_{\m\widehat R}(\widehat Z)
&\cong
\Hom_{\widehat R}
\bigl(\Hom_{\widehat R}(\widehat Z,\widehat Z),E\bigr)\\
&\cong\Hom_{\widehat R}(\widehat R,E)
\cong E,
\end{aligned}
\]
where the second isomorphism follows from
the canonical isomorphism
\[
\widehat R\cong
\Hom_{\widehat R}(\widehat Z,\widehat Z)
\]
\cite[Theorem~3.3.4(d)]{BH98}.
This proves the asserted description of
$\RGam_{\m}Z$.

It follows that
\[
\RHom_R(T,Z)\simeq\RHom_R(T,E)[-n].
\]
Taking cohomology and using the exactness
of Matlis duality gives the desired
isomorphisms. The Euler characteristic
formulas follow because Matlis duality
preserves length.
\end{proof}

\begin{exemplo}[Three lines]
\label{ex:retas}
Let $R=k[[x,y]]$ and consider
\[
M_1=R/(x),\qquad
M_2=R/(y),\qquad
M_3=R/(x+y).
\]
Since $x,y$ form a regular sequence,
\[
M_1\Lt M_2\simeq k.
\]
Tensoring the free resolution of $M_3$
with $k$ gives the complex
\[
0\longrightarrow k\xrightarrow{\,0\,}k
\longrightarrow0
\]
in homological degrees $1$ and $0$.
Hence
\[
\Tor_i^R(M_1,M_2,M_3)
\cong
\begin{cases}
k,& i=0,1,\\
0,& \text{otherwise}.
\end{cases}
\]
It follows that
\[
\chi^R(M_1,M_2,M_3)=0,
\]
in agreement with
Theorem~\ref{teo:serre}\textup{(A2)}, since
$\sum_j\codim_R M_j=3>2$.

By Theorem~\ref{teo:serreext}, we also have
\[
\Ext_R^j(M_1,M_2,M_3;R)
\cong
\begin{cases}
k,& j=2,3,\\
0,& \text{otherwise}.
\end{cases}
\]
Thus the Euler characteristic vanishes
although the individual Tor modules do not.
\end{exemplo}

\begin{exemplo}[Three residue-field factors]
\label{ex:kkk}
Let $R=k[[x,y]]$ and $M_1=M_2=M_3=k$.
By Lemma~\ref{lema:fin},
\[
\Tor_i^R(k,k,k)
\cong k^{\oplus\binom4i}
\qquad\text{for }0\le i\le4,
\]
and the higher Tor modules vanish.

Since $\sum_{i=0}^4(-1)^i\binom4i=0$, we have
$\chi^R(k,k,k)=0$, as expected
from $\sum_j\codim_R M_j=6>2$.
By Theorem~\ref{teo:serreext},
\[
\Ext_R^{2+i}(k,k,k;R)
\cong k^{\oplus\binom4i}
\qquad\text{for }0\le i\le4.
\]
In particular,
$\Tor_4^R(k,k,k)\cong k$ and
$\Ext_R^6(k,k,k;R)\cong k$.
\end{exemplo}

\begin{observacao}[Characteristic independence]
\label{obs:semequi}
Theorem~\ref{teo:serreext},
Corollary~\ref{cor:gor} and
Proposition~\ref{prop:canonico} do not require
a coefficient field. In particular, over
regular local rings the Ext expression for
the Euler characteristic is valid in every
characteristic. Through this expression,
the vanishing and nonnegativity conclusions
of Theorem~\ref{teo:serre} can be restated
in terms of multiple Ext. The same applies
to strict positivity in the proper case,
under the hypotheses of that theorem and
Corollary~\ref{cor:positivity}.

By contrast, the general rigidity statement
of Theorem~\ref{teo:rigidez} relies on the
equal-characteristic rigidity theorem for
multiple Tor, due to Chardin \cite{Cha07};
see also \cite{BCH}.
\end{observacao}

The preceding examples illustrate the information
retained by multiple Tor beyond its Euler
characteristic. There is a further distinction
that becomes important when the factors are
introduced successively: the intermediate
derived tensor product cannot, in general,
be recovered from its homology modules alone.

\begin{exemplo}[A nonformal perfect complex]
\label{ex:nformal}
Let $R=k[[x,y]]$, and let
$K=K_\bullet(x,y;R)$ be the Koszul resolution
of $k$. Consider the chain map
\[
f\colon K\longrightarrow K[2]
\]
whose component in homological degree two is
the identity $K_2=R\to K_0=R$, and whose other
components are zero.
This map represents a generator
\[
\xi\in\Ext_R^2(k,k)\cong k.
\]

Put $C=\operatorname{cone}(f)[-1]$.
In the derived category, the associated
triangle takes the form
\[
k[1]\longrightarrow C\longrightarrow k
\xrightarrow{\ \xi\ }k[2].
\]
Thus $C$ is perfect, with
\[
H_i(C)\cong
\begin{cases}
k,& i=0,1,\\
0,& \text{otherwise}.
\end{cases}
\]
These are precisely the homology modules of
$k\oplus k[1]$.

For a complex $D$, write
\[
\Tor_i^R(D,k):=H_i(D\Lt k).
\]
Since $C$ is a bounded complex of free modules,
$C\otimes_R k$ computes $C\Lt k$.
Tensoring the cone construction with $k$
gives
\[
C\otimes_R k
\cong
\operatorname{cone}(f\otimes_R k)[-1].
\]
The complex $K\otimes_R k$ has zero differential,
and the map $f\otimes_R k$ is the identity
in degree two and zero elsewhere.

The underlying graded vector space of
$C\otimes_R k$ has two summands,
$K\otimes_R k$ and $(K\otimes_R k)[1]$,
with respective degree ranges $0,1,2$
and $1,2,3$.
The only nonzero differential identifies
the one-dimensional summand in degree two
of the first complex with the one-dimensional
summand in degree one of the shifted complex.
Consequently,
\[
\begin{aligned}
\sum_i\dim_k\Tor_i^R(C,k)t^i
&=(1+t)^2+t(1+t)^2-t-t^2\\
&=1+2t+2t^2+t^3.
\end{aligned}
\]
The total dimension of this homology is six.

By comparison,
\[
\begin{aligned}
\sum_i\dim_k\Tor_i^R(k\oplus k[1],k)t^i
&=(1+t)^2+t(1+t)^2\\
&=(1+t)^3,
\end{aligned}
\]
which has total dimension eight.

In particular, $C\not\simeq k\oplus k[1]$
in $D(R)$, even though their homology modules
are isomorphic in every degree.
The hyper-Tor spectral sequence
\[
E^2_{p,q}
=\Tor_p^R(H_q(C),k)
\Longrightarrow\Tor_{p+q}^R(C,k)
\]
therefore has a nonzero differential
\[
d^2\colon E^2_{2,0}\longrightarrow E^2_{0,1}.
\]
The next example shows that such a differential
can already occur when the intermediate complex
is a derived tensor product of modules.
\end{exemplo}

\begin{exemplo}[A hyper-Tor sequence with a nonzero differential]
\label{ex:modules-nformal}
Let $R=k[[x,y]]$ and put
\[
M_1=R/(x^2),\qquad M_2=R/(xy),\qquad N=k.
\]
Since $x^2$ and $xy$ are nonzerodivisors in $R$,
the tensor product of the length-one free
resolutions of $M_1$ and $M_2$ is the Koszul
complex
\[
C=K_\bullet(x^2,xy;R).
\]
Its homology is given by
\[
H_0(C)=R/(x^2,xy),\qquad
H_1(C)\cong R/(x),
\]
and $H_i(C)=0$ for $i\ge2$.

Indeed, the kernel of the first Koszul
differential
\[
(x^2,xy)\colon R^2\longrightarrow R
\]
is generated by $(-y,x)$, whereas the submodule
of boundaries is generated by $x(-y,x)$.
The second Koszul differential is injective
because $R$ is a domain.
This gives the asserted homology modules.

The minimal free resolution of $H_0(C)$
has ranks $1,2,1$, as seen from the resolution
\[
0\longrightarrow R
\xrightarrow{\binom{-y}{x}}
R^2\xrightarrow{(x^2,xy)}
R\longrightarrow H_0(C)\longrightarrow0.
\]
The module $H_1(C)\cong R/(x)$ has a minimal
free resolution of ranks $1,1$.

Consider the hyper-Tor spectral sequence
\[
E^2_{p,q}
=\Tor_p^R(H_q(C),k)
\Longrightarrow
\Tor_{p+q}^R(M_1,M_2,k).
\]
The dimensions of its rows $q=0,1$ are
respectively $(1,2,1)$ and $(1,1,0)$,
and the remaining rows vanish.

On the other hand, the differentials of
$C\otimes_R k$ are zero, so the abutment
has Poincar\'e polynomial
\[
1+2t+t^2.
\]
The only possible nonzero higher differential
is
\[
d^2\colon E^2_{2,0}\longrightarrow E^2_{0,1}.
\]
Both its source and target are one-dimensional,
and the dimension of the abutment in total
degree one forces this differential to be
an isomorphism.

In particular, replacing $C$ by
$H_0(C)\oplus H_1(C)[1]$ would give the
different Poincar\'e polynomial
\[
1+3t+2t^2.
\]
Thus the hyper-Tor spectral sequence need not
degenerate at its second page, even when the
intermediate complex is a derived tensor
product of modules.
The following proposition strengthens this
observation by comparing two families with
isomorphic intermediate Tor modules.
\end{exemplo}

\begin{proposicao}[Identical intermediate Tor modules, different triple Tor]
\label{ex:identical-intermediate}
Let $k$ be an arbitrary field and put
$R=k[[x,y,z]]$.
There exist nonzero finite $R$-modules
$M,N,N'$, with $M=R/(z)$, such that
\[
\Tor_i^R(M,N)\cong\Tor_i^R(M,N')
\cong
\begin{cases}
k^{\oplus2},& i=0,1,\\
0,& i\ge2,
\end{cases}
\]
whereas the dimensions of
$\Tor_i^R(M,N,k)$ and $\Tor_i^R(M,N',k)$,
for $0\le i\le4$, are respectively
\[
(2,6,8,6,2)
\qquad\text{and}\qquad
(2,8,12,8,2).
\]
Both families vanish in degrees $i>4$.
In particular, the full collection of
intermediate Tor modules does not determine
the Tor modules obtained by adjoining the
same further factor.
\end{proposicao}

\begin{proof}
Put $V=k^2$. We define an $R$-module $N$
on the vector space $V\oplus V$ by
\[
\begin{aligned}
x(u,v)&=(0,Au),\\
y(u,v)&=(0,Bu),\\
z(u,v)&=(0,u),
\end{aligned}
\]
where
\[
A=\begin{pmatrix}0&1\\0&0\end{pmatrix},
\qquad
B=\begin{pmatrix}0&0\\1&0\end{pmatrix}.
\]
Define $N'$ in the same way, replacing
$A$ and $B$ by zero.

In both cases, the variables map the first
copy of $V$ into the second and annihilate
the second copy. In particular, their
actions commute, and all products of two
elements of $\m=(x,y,z)$ act by zero.
The actions therefore factor through
$R/\m^2$ and define finite $R$-modules.
Notice also that
\[
N'\cong(R/(x,y,z^2))^{\oplus2}.
\]

The free resolution
\[
0\longrightarrow R\xrightarrow{z}R
\longrightarrow M\longrightarrow0
\]
shows that
\[
\begin{aligned}
\Tor_0^R(M,N)&\cong N/zN,\\
\Tor_1^R(M,N)&\cong(0:_N z),
\end{aligned}
\]
with analogous formulas for $N'$.
Since multiplication by $z$ identifies the
first copy of $V$ with the second and
annihilates the second copy, its kernel
and cokernel are two-dimensional and are
annihilated by $\m$. Hence
\[
\Tor_i^R(M,N)\cong\Tor_i^R(M,N')
\cong
\begin{cases}
k^{\oplus2},& i=0,1,\\
0,& i\ge2.
\end{cases}
\]

The example also admits a graded version over
$k[x,y,z]$: assign degree zero to the first
copy of $V$, degree one to the second, and
use the graded resolution of $R/(z)$.
In this version the corresponding intermediate
Tor modules are isomorphic as graded modules,
with $\Tor_0$ concentrated in degree zero
and $\Tor_1$ in degree two.

To compute the Betti numbers of $N$ and $N'$,
consider the Koszul complex on $x,y,z$ with
coefficients in these modules.
In either case, its terms have respective
dimensions
\[
(4,12,12,4).
\]
Each differential maps the summands coming
from the first copy of $V$ into those coming
from the second, and vanishes on the latter.
The first and third differentials both have
rank two, since the action of $z$ from the
first copy to the second is the identity.

For $N$, in the ordered exterior bases
$(x\wedge y,x\wedge z,y\wedge z)$ and
$(x,y,z)$, the possibly nonzero part of the
second differential is represented by
\[
D_2=
\begin{pmatrix}
-B&-I&0\\
A&0&-I\\
0&A&B
\end{pmatrix},
\]
where $I$ denotes the $2\times2$ identity
matrix.

A vector $(a,b,c)\in V^{\oplus3}$ in the
kernel of $D_2$ satisfies
\[
b=-Ba,\qquad c=Aa,\qquad (BA-AB)a=0.
\]
But
\[
BA-AB=
\begin{pmatrix}
-1&0\\
0&1
\end{pmatrix}
\]
is invertible over every field, including
fields of characteristic two. Hence $D_2$
is invertible and the second Koszul
differential has rank six.

For $N'$, replacing $A$ and $B$ by zero
gives
\[
D_2'=
\begin{pmatrix}
0&-I&0\\
0&0&-I\\
0&0&0
\end{pmatrix},
\]
which has rank four.
The ranks of the first and third differentials
remain equal to two.

Writing
\[
P_Q(t)=\sum_{i\ge0}
\dim_k\Tor_i^R(Q,k)t^i,
\]
we thus obtain
\[
\begin{aligned}
P_N(t)&=2+4t+4t^2+2t^3,\\
P_{N'}(t)&=2+6t+6t^2+2t^3.
\end{aligned}
\]

Finally, choose minimal free resolutions of
$M$ and $N$ and tensor their total product
with $k$. All the differentials become zero,
so the Poincar\'e polynomial of the resulting
multiple Tor modules is the product of the
Betti polynomials of $M$ and $N$.
Since $P_M(t)=1+t$, we have
\[
\begin{aligned}
\sum_i\dim_k\Tor_i^R(M,N,k)t^i
&=(1+t)P_N(t)\\
&=2+6t+8t^2+6t^3+2t^4.
\end{aligned}
\]
Similarly,
\[
\begin{aligned}
\sum_i\dim_k\Tor_i^R(M,N',k)t^i
&=(1+t)P_{N'}(t)\\
&=2+8t+12t^2+8t^3+2t^4.
\end{aligned}
\]
These formulas give both the asserted
dimensions and the vanishing in degrees
greater than four.

In particular, the complexes $M\Lt N$ and
$M\Lt N'$ cannot be isomorphic in $D(R)$,
since derived tensoring with $k$ would
preserve such an isomorphism.
\end{proof}

\begin{observacao}
When an intermediate derived tensor product
$C$ has homology only in degrees zero and
one, its canonical truncation triangle
\[
H_1(C)[1]\longrightarrow C\longrightarrow H_0(C)
\xrightarrow{\ \xi\ }H_1(C)[2]
\]
contains the additional information encoded
by the Postnikov extension class
\[
\xi\in\Ext_R^2(H_0(C),H_1(C)).
\]
Applying $-\Lt L$ to this triangle explains
why the homology obtained after adjoining
another factor can depend on $\xi$, rather
than merely on the two homology modules.

Proposition~\ref{ex:identical-intermediate}
realizes this phenomenon with actual families
of finite modules. Although the final Tor
modules in the two examples have different
dimensions, both alternating sums are zero:
\[
2-6+8-6+2=0,
\qquad
2-8+12-8+2=0.
\]
This also follows from
Theorem~\ref{teo:serre}\textup{(A2)}, since
the sum of the codimensions of the three
factors is $7>3$ in each case.

More generally, let $M_1,\dots,M_s$ be
nonzero finite modules over a regular local
ring $R$, with $s\ge2$ and with tensor product
of finite length. Put
\[
Y=M_1\Lt\cdots\Lt M_{s-1}.
\]
Taking Euler characteristics in the hyper-Tor
spectral sequence used in the proof of
Proposition~\ref{prop:reduction} gives
\[
\chi^R(M_1,\dots,M_s)
=
\sum_q(-1)^q\chi^R(H_q(Y),M_s).
\]
Every term on the right is well defined,
since
\[
\Supp H_q(Y)\cap\Supp M_s
\subseteq
\Supp(M_1\otimes_R\cdots\otimes_R M_s)
=\{\m\},
\]
and the sum is finite by regularity of $R$.
An intermediate homology module that vanishes
contributes zero.

Thus the intermediate Tor modules, together
with the last factor, determine the final
Euler characteristic, but not necessarily
the individual final Tor modules.
\end{observacao}

\begin{observacao}[Examples of the duality formula]
For $R=k[[x]]$ and $M_1=M_2=k$, one has
\[
\Tor_0^R(k,k)\cong\Tor_1^R(k,k)\cong k.
\]
The corresponding Ext modules are
\[
\Ext_R^1(k,k;R)\cong\Ext_R^2(k,k;R)\cong k,
\]
as follows from Theorem~\ref{teo:serreext}.

For a single residue-field factor $\kappa$
over a regular local ring of dimension $n$,
the theorem recovers the familiar identity
\[
\Ext_R^n(\kappa,R)\cong\kappa.
\]

In the proper Cohen--Macaulay case with
tensor product of finite length, put
$M=M_1\otimes_R\cdots\otimes_R M_s$.
Proposition~\ref{prop:canonico} and
Theorem~\ref{teo:serreext} then give
\[
\Ext_R^n(M_1,\dots,M_s;R)
\cong\omega_M\cong M^\vee.
\]
\end{observacao}

\begin{observacao}[Connection with K-theory]
\label{obs:ktheory}
The preceding results admit a natural
interpretation in K-theory with supports.
\begin{enumerate}
\item[\textup{(a)}]
For a closed subset $Z\subseteq\operatorname{Spec}R$,
let $K_0^Z(R)$ denote the Grothendieck group
of perfect complexes whose homology is
supported on $Z$ \cite{TT90}.
The derived tensor product induces pairings
\[
K_0^{Z_1}(R)\times K_0^{Z_2}(R)
\longrightarrow K_0^{Z_1\cap Z_2}(R).
\]

When $R$ is regular local, the alternating
length of the homology induces an isomorphism
\[
K_0^{\{\m\}}(R)\xrightarrow{\ \sim\ }\mathbb Z.
\]
Indeed, over a regular local ring every finite
module is perfect, and d\'evissage identifies
the supported Grothendieck group at the
closed point with the Grothendieck group
of finite-length modules.

Thus, for a family $M_1,\dots,M_s$ whose
tensor product has finite length,
$\chi^R(M_1,\dots,M_s)$ is the image of
the product
\[
[M_1]\cdots[M_s]\in K_0^{\{\m\}}(R)
\]
under the alternating-length isomorphism.

The product of supported classes is associative,
so the Euler characteristic is independent of
how the factors are grouped in K-theory.
The individual Tor modules, however, contain
finer information: replacing an intermediate
derived tensor product by the direct sum of
its shifted homology modules can change the
final Tor modules, although it preserves the
corresponding supported K-theory class and,
consequently, the Euler characteristic whenever
it is defined; see Examples~\ref{ex:nformal}
and~\ref{ex:modules-nformal}, and
Proposition~\ref{ex:identical-intermediate}.

\item[\textup{(b)}]
In the proper Cohen--Macaulay case,
Proposition~\ref{prop:cm-general} gives
\[
M_1\Lt\cdots\Lt M_s
\simeq M_1\otimes_R\cdots\otimes_R M_s.
\]
Hence the product $[M_1]\cdots[M_s]$ is
represented by the ordinary tensor product
itself.

\item[\textup{(c)}]
The Adams operations of Gillet and Soul\'e
\cite{GS87} provide another explanation
of vanishing in excess.
They act multiplicatively on rational
K-theory with supports, and the class of
a finite module of codimension $c$ belongs
to the sum of the weight spaces of weights
at least $c$.

Since $K_0^{\{\m\}}(R)_{\mathbb Q}$ is
concentrated in weight $n=\dim R$, the
product of $s$ supported classes satisfying
\[
\sum_{j=1}^s\codim_R M_j>n
\]
vanishes in $K_0^{\{\m\}}(R)_{\mathbb Q}$.
As $K_0^{\{\m\}}(R)\cong\mathbb Z$ is
torsion-free, the product also vanishes
integrally.

This argument is developed in
Theorem~\ref{teo:adams} of
Section~\ref{sec:adams}, giving an independent
proof of the vanishing assertion
\textup{(A2)} of Theorem~\ref{teo:serre}
in every characteristic, based on the
properties \textup{(G1)}--\textup{(G2)}
of Adams operations from \cite{GS87}.
\end{enumerate}
\end{observacao}

\subsection{Vanishing in any characteristic via Adams operations}
\label{sec:adams}

We now give a proof of vanishing in excess
that does not rely on the reduction formula.
The argument uses the Adams operations of
Gillet and Soul\'e on K-theory with supports
and their associated weight decomposition.

Let $R$ be a regular local ring and let
$Z\subseteq\operatorname{Spec}R$ be a closed
subset. As in Remark~\ref{obs:ktheory}, we
write $K_0^Z(R)$ for the Grothendieck group
of perfect complexes with homology supported
on $Z$, with relations induced by distinguished
triangles. The derived tensor product gives
pairings
\[
K_0^Z(R)\times K_0^{Z'}(R)
\longrightarrow K_0^{Z\cap Z'}(R).
\]
Since every finite $R$-module $M$ has finite
projective dimension, it determines a class
\[
[M]\in K_0^{\Supp M}(R),
\]
represented by any finite free resolution of $M$.

We use two results of Gillet and Soul\'e:
the existence and basic properties of Adams
operations
\cite[Theorem~4.6, \S4.11 and Proposition~4.12]{GS87},
and the weight decomposition of rational
K-theory with supports
\cite[Proposition~5.3]{GS87}.
For a convenient formulation of these results,
see \cite[Theorem~4.3, Definition~4.4 and Theorem~4.5]{Wal}.
Further background on the coniveau filtration,
its multiplicativity and the action of Adams
operations on K-theory can be found in
Gillet's survey \cite[\S\S2.3.3 and~2.5.10]{Gil}.

We recall the precise properties needed
in the proof.
\begin{enumerate}
\item[\textup{(G1)}]
For each integer $u\ge1$, the Adams operations
of Gillet and Soul\'e give additive endomorphisms
\[
\psi^u\colon K_0^Z(R)\longrightarrow K_0^Z(R)
\]
for every commutative Noetherian ring $R$
and every closed subset
$Z\subseteq\operatorname{Spec}R$.

These operations are natural with respect
to derived pullback along ring homomorphisms
and the corresponding maps of supported
K-groups. They are compatible with the
product of supported classes, in the sense
that
\[
\psi^u(\alpha\beta)
=\psi^u(\alpha)\psi^u(\beta)
\]
for $\alpha\in K_0^Z(R)$ and
$\beta\in K_0^{Z'}(R)$, where the products
are taken in $K_0^{Z\cap Z'}(R)$.

Moreover, if $r$ is a nonzerodivisor in $R$
and
\[
K(r)=[R\xrightarrow{\,r\,}R]
\]
is the corresponding Koszul complex in
homological degrees $1$ and $0$, then
\[
\psi^u[K(r)]=u[K(r)]
\quad\text{in }K_0^{V(r)}(R).
\]
This is the normalization property (A4) in
\cite[\S4.11]{GS87}; the formulation in
\cite[Definition~4.4]{Wal} allows arbitrary
elements $r\in R$, although only the case
of nonzerodivisors is needed here.

\item[\textup{(G2)}]
Let $R$ be a regular local ring of dimension
$n$, and let $Z=V(I)$ be a nonempty closed
subset of $\operatorname{Spec}R$.
For any fixed integer $u\ge2$, the rational
supported K-group admits a decomposition
\[
K_0^Z(R)_{\mathbb Q}
=
\bigoplus_{i=\htp I}^{n}K_0^Z(R)^{(i)},
\]
where $K_0^Z(R)_{\mathbb Q}
=K_0^Z(R)\otimes_{\mathbb Z}\mathbb Q$ and
\[
K_0^Z(R)^{(i)}
=
\ker\bigl(
\psi^u-u^i\operatorname{id}
\bigr).
\]
The kernel is taken on $K_0^Z(R)_{\mathbb Q}$,
and $\psi^u$ denotes the rational extension
of the corresponding Adams operation.
\end{enumerate}

The construction of the Adams operations
is given in \cite{GS87}. A proof of the
weight decomposition from their axioms
can also be found in
\cite[Theorem~4.5]{Wal}.

\begin{lema}[The weight at the closed point]
\label{lema:peson}
Let $(R,\m,\kappa)$ be a regular local ring
of dimension $n$.
The Euler characteristic induces an
isomorphism
\[
K_0^{\{\m\}}(R)\xrightarrow{\ \sim\ }\mathbb Z
\]
sending $[\kappa]$ to $1$.
Moreover, for every integer $u\ge1$, the
Adams operation $\psi^u$ acts on
$K_0^{\{\m\}}(R)$ as multiplication by $u^n$.
In particular,
\[
K_0^{\{\m\}}(R)_{\mathbb Q}
=
K_0^{\{\m\}}(R)^{(n)}
\]
for every fixed $u\ge2$.
\end{lema}

\begin{proof}
Since $R$ is regular, every finite $R$-module
is perfect. If $C$ is a perfect complex with
homology supported at $\m$, its canonical
truncation triangles have perfect terms
with the same support, and give
\[
[C]=\sum_i(-1)^i[H_i(C)]
\]
in $K_0^{\{\m\}}(R)$.

Each $H_i(C)$ has finite length, so a
composition series gives
\[
[H_i(C)]
=\length_R H_i(C)\,[\kappa].
\]
Consequently,
\[
[C]
=
\left(\sum_i(-1)^i\length_R H_i(C)\right)
[\kappa].
\]
The Euler characteristic
\[
\chi\colon K_0^{\{\m\}}(R)\longrightarrow\mathbb Z,
\qquad
[C]\longmapsto\sum_i(-1)^i\length_R H_i(C),
\]
is well defined by additivity along distinguished
triangles and sends $[\kappa]$ to $1$.
It follows that
$K_0^{\{\m\}}(R)\cong\mathbb Z$, with generator
$[\kappa]$.

Let $x_1,\dots,x_n$ be a regular system of
parameters of $R$. Since the Koszul complex
on this sequence resolves $\kappa$, we have
\[
[\kappa]
=[K(x_1)]\cdots[K(x_n)]
\]
in $K_0^{\{\m\}}(R)$.
By \textup{(G1)},
\[
\begin{aligned}
\psi^u[\kappa]
&=\psi^u[K(x_1)]\cdots\psi^u[K(x_n)]\\
&=u^n[K(x_1)]\cdots[K(x_n)]\\
&=u^n[\kappa].
\end{aligned}
\]
When $n=0$, the ring $R$ is a field and
the assertion is the usual normalization
$\psi^u[R]=[R]$ of Adams operations on
$K_0(R)$.

As $[\kappa]$ generates the supported
K-group, the result follows.
\end{proof}

\begin{teorema}[Theorem B: vanishing for $s$ factors]
\label{teo:adams}
Let $(R,\m)$ be a regular local ring of
dimension $n$, and let $M_1,\dots,M_s$ be
nonzero finite $R$-modules whose tensor
product has finite length.
If
\[
\sum_{j=1}^s\codim_R M_j>n,
\]
then
\[
\chi^R(M_1,\dots,M_s)=0.
\]
\end{teorema}

\begin{proof}
We adapt the vanishing argument of Gillet
and Soul\'e
\cite[Theorem~5.4 and Corollary~5.6]{GS87}
to a family of $s$ modules.

For each $j$, put
\[
c_j=\codim_R M_j,
\qquad
Z_j=\Supp M_j,
\]
and choose an ideal $I_j$ such that
$Z_j=V(I_j)$.
Since $R$ is regular local, we have
\[
\htp\mathfrak p+\dim R/\mathfrak p=n
\]
for every prime ideal $\mathfrak p$ of $R$.
Consequently,
\[
\htp I_j
=\min_{\mathfrak p\in Z_j}\htp\mathfrak p
=n-\dim_R M_j
=c_j.
\]

Fix the Adams operation $\psi^2$.
By \textup{(G2)}, the class of $M_j$ admits
a decomposition
\[
[M_j]=\sum_{i=c_j}^n a_{j,i},
\]
where
\[
a_{j,i}\in K_0^{Z_j}(R)^{(i)},
\qquad
\psi^2(a_{j,i})=2^ia_{j,i}.
\]

Since the modules are nonzero and their
tensor product has finite length,
\[
\bigcap_{j=1}^s Z_j
=
\Supp(M_1\otimes_R\cdots\otimes_R M_s)
=\{\m\}.
\]
Thus, for every multi-index
$\mathbf i=(i_1,\dots,i_s)$ with
$c_j\le i_j\le n$, the product
\[
b_{\mathbf i}
=a_{1,i_1}\cdots a_{s,i_s}
\]
belongs to $K_0^{\{\m\}}(R)_{\mathbb Q}$.
The multiplicativity in \textup{(G1)}
gives
\[
\begin{aligned}
\psi^2(b_{\mathbf i})
&=\psi^2(a_{1,i_1})\cdots
  \psi^2(a_{s,i_s})\\
&=2^{i_1+\cdots+i_s}b_{\mathbf i}.
\end{aligned}
\]
On the other hand, Lemma~\ref{lema:peson}
shows that $\psi^2$ acts on
$K_0^{\{\m\}}(R)_{\mathbb Q}$ as multiplication
by $2^n$. Therefore
\[
(2^{i_1+\cdots+i_s}-2^n)b_{\mathbf i}=0.
\]
By hypothesis,
\[
i_1+\cdots+i_s
\ge\sum_{j=1}^s c_j>n.
\]
The scalar $2^{i_1+\cdots+i_s}-2^n$ is
therefore nonzero, and hence invertible in
$\mathbb Q$. It follows that
$b_{\mathbf i}=0$ for every $\mathbf i$.

Putting $T=M_1\Lt\cdots\Lt M_s$, we obtain
\[
[T]=[M_1]\cdots[M_s]
=\sum_{\mathbf i}b_{\mathbf i}
=0
\]
in $K_0^{\{\m\}}(R)_{\mathbb Q}$.
Since $K_0^{\{\m\}}(R)\cong\mathbb Z$
is torsion-free, the class $[T]$ also
vanishes in the integral supported K-group.
Applying the Euler characteristic yields
\[
\chi^R(M_1,\dots,M_s)=\chi([T])=0,
\]
as desired.
\end{proof}

\begin{observacao}
The proof of Theorem~\ref{teo:adams} does
not use Proposition~\ref{prop:reduction}.
It follows directly from the multiplicativity
of Adams operations and the weight
decomposition of supported K-groups.
For $s=2$, this is the classical argument
of Gillet and Soul\'e.

The choice of $\psi^2$ is valid in every
characteristic, including characteristic
two: the Adams operations of Gillet and
Soul\'e are defined without requiring
$2$ to be invertible in $R$, and the
weight decomposition and the comparison
of eigenvalues take place over $\mathbb Q$.

Only one Adams operation is needed in the
proof, so no independence of the weight
decomposition from the choice of operation
is required; see \cite[Remark~4.10]{Wal}.

Finally, the argument establishes vanishing
in excess but does not address nonnegativity
or strict positivity. The Adams operations
used here act on K-theory classes with
supports, rather than on the individual
homology modules of a perfect complex.
\end{observacao}

\subsection{Excess intersection: Serre's formula with multiplicities}
\label{sec:excesso}

Let $(R,\m)$ be a Noetherian local ring and
fix an integer $d\ge0$. For a finite
$R$-module $H$ of dimension at most $d$,
we write $e_d(H)$ for its Hilbert--Samuel
multiplicity in dimension $d$, defined by
\[
e_d(H)=
\begin{cases}
e(\m,H),& H\ne0\text{ and }\dim_R H=d,\\
0,& H=0\text{ or }\dim_R H<d.
\end{cases}
\]

We recall two classical properties of this
invariant
\cite[Corollaries~4.7.7--4.7.8]{BH98};
see also
\cite[Lemmas~43.15.2--43.15.3,
Tags~0AZW and~0AZX]{Stacks}.
First, $e_d$ is additive on short exact
sequences of finite modules of dimension
at most $d$. Second, the associativity
formula gives
\[
e_d(H)=
\sum_{\substack{\mathfrak p\in\Supp H\\
                \dim R/\mathfrak p=d}}
\length_{R_{\mathfrak p}}H_{\mathfrak p}
\,e_d(R/\mathfrak p).
\]
The primes occurring in this sum are minimal
in $\Supp H$, so the localized modules
$H_{\mathfrak p}$ have finite length.

Now let $M_1,\dots,M_s$ be finite $R$-modules
of finite projective dimension, and suppose
that their tensor product
\[
M=M_1\otimes_R\cdots\otimes_R M_s
\]
has dimension at most $d$. Since
\[
\Supp\Tor_i^R(M_1,\dots,M_s)\subseteq\Supp M,
\]
every multiple Tor module has dimension
at most $d$. Moreover, the derived tensor
product
\[
T=M_1\Lt\cdots\Lt M_s
\]
is perfect, so these modules vanish in
sufficiently high degrees.

We may therefore define
\[
\chi_d(M_1,\dots,M_s)
:=\sum_{i\ge0}(-1)^i
e_d\big(\Tor_i^R(M_1,\dots,M_s)\big).
\]

When the base ring needs to be specified, we write
$\chi_d^R$ and $e_d^R$.
For a nonzero finite $R$-module $H$, we also write
$e_R(H)=e(\m,H)$ for its Hilbert--Samuel multiplicity.

Some boundedness hypothesis is essential
for this alternating sum to be defined.
For instance, over the ring of dual numbers
$R=k[\varepsilon]/(\varepsilon^2)$, the
residue field has an infinite free resolution
whose differentials are multiplication by
$\varepsilon$. Thus
\[
\Tor_i^R(k,k)\cong k
\qquad\text{for every }i\ge0.
\]

For fixed $d$, the invariant $\chi_d$ is zero
if any factor is zero. It is also additive
in each variable along short exact sequences,
provided that the three modules in the sequence
and the remaining factors have finite projective
dimension, and that the tensor product involving
the middle term has dimension at most $d$.

Indeed, given a short exact sequence
$0\to M'\to M\to M''\to0$, we have
\[
\Supp M'\cup\Supp M''=\Supp M.
\]
Thus the tensor products involving $M'$
and $M''$ also have dimension at most $d$.
The assertion then follows from the long
exact sequence of multiple Tor and the
additivity of $e_d$.
When $d=0$, the invariant $\chi_0^R$ is simply
the multiple Euler characteristic $\chi^R$.

For a nonzero tensor product $M$ of dimension
$d$, put
\[
\Sigma_d=
\{\mathfrak p\in\Supp M:\dim R/\mathfrak p=d\}.
\]
The set $\Sigma_d$ consists of the minimal
primes of $\Supp M$ corresponding to its
components of dimension $d$.

\begin{teorema}[Serre's formula with multiplicities]
\label{teo:excesso}
Let $(R,\m)$ be a Noetherian local ring of
dimension $n$, and let $M_1,\dots,M_s$ be
finite $R$-modules of finite projective
dimension. Suppose that
\[
M=M_1\otimes_R\cdots\otimes_R M_s\ne0,
\qquad
d=\dim_R M,
\]
and retain the notation $\Sigma_d$ introduced
above. The following statements hold:
\begin{enumerate}
\item[\textup{(a)}]
The Euler characteristic in dimension $d$
satisfies
\[
\begin{aligned}
\chi_d(M_1,\dots,M_s)
={}&\sum_{\mathfrak p\in\Sigma_d}
e_d(R/\mathfrak p)\\
&\qquad\cdot
\chi^{R_{\mathfrak p}}
\bigl((M_1)_{\mathfrak p},\dots,
(M_s)_{\mathfrak p}\bigr).
\end{aligned}
\]

\item[\textup{(b)}]
If $R$ is Gorenstein, then the modules
$\Ext_R^j(M_1,\dots,M_s;R)$ are finite
and have dimension at most $d$, and
\[
\begin{aligned}
\sum_j(-1)^j
e_d\bigl(\Ext_R^j(M_1,\dots,M_s;R)\bigr)
&=(-1)^{n-d}\chi_d(M_1,\dots,M_s).
\end{aligned}
\]

\item[\textup{(c)}]
If $R$ is regular, then
\[
\chi_d(M_1,\dots,M_s)\ge0,
\qquad
\sum_{j=1}^s\codim_R M_j\ge n-d.
\]
If
\[
\sum_{j=1}^s\codim_R M_j>n-d,
\]
then $\chi_d(M_1,\dots,M_s)=0$.

Furthermore, if $R$ contains a field or
is of unramified mixed characteristic, the
following conditions are equivalent:
\begin{enumerate}
\item[\textup{(i)}]
$\chi_d(M_1,\dots,M_s)>0$.

\item[\textup{(ii)}]
$\displaystyle\sum_{j=1}^s\codim_R M_j=n-d$.

\item[\textup{(iii)}]
There exists a prime $\mathfrak p\in\Sigma_d$
such that
\[
\sum_{j=1}^s
\codim_{R_{\mathfrak p}}(M_j)_{\mathfrak p}
=\htp\mathfrak p.
\]
\end{enumerate}
The equivalence of \textup{(ii)} and
\textup{(iii)} holds in every characteristic.

\item[\textup{(d)}]
Suppose that $R$ is regular and that, for
every $\mathfrak p\in\Sigma_d$, the localized
modules $(M_1)_{\mathfrak p},\dots,
(M_s)_{\mathfrak p}$ are Cohen--Macaulay
and intersect properly, that is,
\[
\sum_{j=1}^s
\codim_{R_{\mathfrak p}}(M_j)_{\mathfrak p}
=\htp\mathfrak p.
\]
Then
\[
\chi_d(M_1,\dots,M_s)=e_d(M).
\]
\end{enumerate}
\end{teorema}

\begin{proof}
Since the support of every multiple Tor
module is contained in $\Supp M$, the
associativity formula gives
\[
\begin{aligned}
e_d\bigl(\Tor_i^R(M_1,\dots,M_s)\bigr)
={}&\sum_{\mathfrak p\in\Sigma_d}
e_d(R/\mathfrak p)\\
&\qquad\cdot
\length_{R_{\mathfrak p}}
\bigl(\Tor_i^R(M_1,\dots,M_s)_{\mathfrak p}\bigr).
\end{aligned}
\]
Here a prime in $\Sigma_d$ that does not
belong to the support of the corresponding
Tor module contributes zero.

Localization commutes with derived tensor
products, so there are natural isomorphisms
\[
\Tor_i^R(M_1,\dots,M_s)_{\mathfrak p}
\cong
\Tor_i^{R_{\mathfrak p}}
\bigl((M_1)_{\mathfrak p},\dots,
(M_s)_{\mathfrak p}\bigr).
\]
For $\mathfrak p\in\Sigma_d$, minimality
of $\mathfrak p$ in $\Supp M$ implies that
$M_{\mathfrak p}$ has finite length.
All the localized multiple Tor modules
therefore have finite length, and they
vanish in sufficiently high degrees because
$T_{\mathfrak p}$ is perfect.
Taking alternating sums in the preceding
multiplicity formula proves \textup{(a)}.

Suppose now that $R$ is Gorenstein.
Since $T$ is perfect, so is
$T^*=\RHom_R(T,R)$.
Localization commutes with derived Hom
from a perfect complex, so
\[
\begin{aligned}
\Supp H^j(T^*)
&\subseteq\bigcup_q\Supp H_q(T)\\
&\subseteq\bigcap_{\ell=1}^s\Supp M_\ell\\
&=\Supp M.
\end{aligned}
\]
Consequently, the cohomology modules of
$T^*$ are finite and have dimension at
most $d$.

For every $\mathfrak p\in\Sigma_d$, the
ring $R_{\mathfrak p}$ is Gorenstein local.
Since $R$ is Cohen--Macaulay, the dimension
formula
\[
\dim R_{\mathfrak p}+\dim R/\mathfrak p
=\dim R
\]
holds
\cite[Lemma~10.104.4, Tag~00NA]{Stacks}.
Hence
\[
\dim R_{\mathfrak p}
=\htp\mathfrak p=n-d.
\]
Moreover, each localized module
$(M_j)_{\mathfrak p}$ has finite projective
dimension, and their tensor product
$M_{\mathfrak p}$ has finite length.

The compatibility of derived Hom with
localization gives
\[
\begin{aligned}
\Ext_R^j(M_1,\dots,M_s;R)_{\mathfrak p}
\cong
\Ext_{R_{\mathfrak p}}^j
\bigl((M_1)_{\mathfrak p},\dots,
(M_s)_{\mathfrak p};R_{\mathfrak p}\bigr).
\end{aligned}
\]
Applying Corollary~\ref{cor:gor}\textup{(a)}
over $R_{\mathfrak p}$, we obtain
\[
\begin{aligned}
&\sum_j(-1)^j
\length_{R_{\mathfrak p}}
\bigl(\Ext_R^j(M_1,\dots,M_s;R)_{\mathfrak p}\bigr)\\
&\qquad=
(-1)^{n-d}
\chi^{R_{\mathfrak p}}
\bigl((M_1)_{\mathfrak p},\dots,
(M_s)_{\mathfrak p}\bigr).
\end{aligned}
\]
We may now apply the associativity formula
to each Ext module. Summing with alternating
signs and using \textup{(a)} gives
\[
\begin{aligned}
&\sum_j(-1)^j
e_d\bigl(\Ext_R^j(M_1,\dots,M_s;R)\bigr)\\
&\quad=
(-1)^{n-d}
\sum_{\mathfrak p\in\Sigma_d}
e_d(R/\mathfrak p)
\chi^{R_{\mathfrak p}}
\bigl((M_1)_{\mathfrak p},\dots,
(M_s)_{\mathfrak p}\bigr)\\
&\quad=(-1)^{n-d}\chi_d(M_1,\dots,M_s).
\end{aligned}
\]
This proves \textup{(b)}.

Assume next that $R$ is regular. For every
$\mathfrak p\in\Sigma_d$, the localized ring
$R_{\mathfrak p}$ is regular local, and the
tensor product of the localized modules
has finite length.
Theorem~\ref{teo:serre} therefore gives
\[
\sum_{j=1}^s
\codim_{R_{\mathfrak p}}(M_j)_{\mathfrak p}
\ge\htp\mathfrak p.
\]
The corresponding local Euler characteristic
is nonnegative in every characteristic, by
the nonnegativity result established there,
which ultimately relies on Gabber's theorem
for pairs. It vanishes whenever the displayed
inequality is strict.

If $R$ contains a field or is of unramified
mixed characteristic, then every localization
is either a regular local ring containing
a field or an unramified regular local ring
of mixed characteristic, as observed in
the proof of Theorem~\ref{teo:serre}.
In either case, the corresponding strict
positivity theorem applies.

Since $e_d(R/\mathfrak p)>0$ for every
$\mathfrak p\in\Sigma_d$, the localization
formula in \textup{(a)} gives nonnegativity
in every characteristic, as well as the
equivalence of \textup{(i)} and \textup{(iii)}
under the stated characteristic hypotheses.

It remains to relate the local properness
condition to the global codimensions.
Put $c_j=\codim_R M_j$.
By Lemma~\ref{lema:dim},
\[
\sum_{j=1}^s c_j
\ge\codim_R M=n-d.
\]
Moreover, for every $\mathfrak p\in\Sigma_d$,
we have $\htp\mathfrak p=n-d$ and
\[
\codim_{R_{\mathfrak p}}(M_j)_{\mathfrak p}
\ge c_j,
\]
because heights of primes contained in
$\mathfrak p$ are preserved by localization.
It follows that a strict global inequality
\[
\sum_{j=1}^s c_j>n-d
\]
forces a strict local inequality at every
prime in $\Sigma_d$. All the corresponding
local Euler characteristics then vanish,
and hence $\chi_d(M_1,\dots,M_s)=0$.

Conversely, suppose that
$\sum_jc_j=n-d$.
For each $j$, choose a prime
$\mathfrak p_j\in\Supp M_j$ of height $c_j$,
and let $\mathfrak q$ be a prime minimal
over $\mathfrak p_1+\cdots+\mathfrak p_s$.
By the height inequality in
Lemma~\ref{lema:dim},
\[
\htp\mathfrak q\le\sum_{j=1}^s c_j=n-d.
\]
Since $\mathfrak q$ contains every
$\mathfrak p_j$ and the supports of the
$M_j$ are closed under specialization,
\[
\mathfrak q\in\bigcap_{j=1}^s\Supp M_j
=\Supp M.
\]
Its height is therefore at least $n-d$.
We conclude that
\[
\htp\mathfrak q=n-d,
\qquad
\mathfrak q\in\Sigma_d.
\]

Each selected prime $\mathfrak p_j$ is
contained in $\mathfrak q$, and the height
of $\mathfrak p_jR_{\mathfrak q}$ is
$c_j$. Together with the preceding local
codimension inequality, this yields
\[
\codim_{R_{\mathfrak q}}(M_j)_{\mathfrak q}
=c_j.
\]
Consequently,
\[
\sum_{j=1}^s
\codim_{R_{\mathfrak q}}(M_j)_{\mathfrak q}
=\sum_{j=1}^s c_j
=\htp\mathfrak q,
\]
which proves \textup{(ii)}$\Rightarrow$\textup{(iii)}.
The reverse implication follows from
\[
\begin{aligned}
n-d
&\le\sum_{j=1}^s c_j\\
&\le\sum_{j=1}^s
\codim_{R_{\mathfrak p}}(M_j)_{\mathfrak p}\\
&=\htp\mathfrak p=n-d
\end{aligned}
\]
at a prime satisfying \textup{(iii)}.
Neither implication requires a restriction
on the characteristic, and this completes
the proof of \textup{(c)}.

Finally, under the Cohen--Macaulay and
properness hypotheses of \textup{(d)},
Theorem~\ref{teo:serre}\textup{(A4)} over
$R_{\mathfrak p}$ gives
\[
\begin{aligned}
&\chi^{R_{\mathfrak p}}
\bigl((M_1)_{\mathfrak p},\dots,
(M_s)_{\mathfrak p}\bigr)\\
&\qquad=\length_{R_{\mathfrak p}}M_{\mathfrak p}
\end{aligned}
\]
for every $\mathfrak p\in\Sigma_d$.
Substituting these identities into
\textup{(a)} and applying the associativity
formula to $M$, we obtain
\[
\begin{aligned}
\chi_d(M_1,\dots,M_s)
&=\sum_{\mathfrak p\in\Sigma_d}
e_d(R/\mathfrak p)
\length_{R_{\mathfrak p}}M_{\mathfrak p}\\
&=e_d(M).
\end{aligned}
\]
This proves \textup{(d)}.
\end{proof}

\begin{exemplo}[An excess intersection of positive dimension]
\label{ex:excesso}
Let
\[
R=k[x,y,z,w]_{(x,y,z,w)}
\]
and consider the modules
\[
M_1=R/(x,y),
\qquad
M_2=R/(x,z).
\]
Their tensor product is
\[
M=M_1\otimes_R M_2
\cong R/(x,y,z),
\]
so $\dim_R M=1$ and
\[
\Sigma_1=\{\mathfrak p\},
\qquad
\mathfrak p=(x,y,z)R.
\]
Over $R_{\mathfrak p}$, both localized
modules have codimension two. Since
\[
2+2=4>3=\htp\mathfrak p,
\]
Theorem~\ref{teo:excesso}\textup{(c)}
gives $\chi_1(M_1,M_2)=0$.

This can also be seen directly.
Tensoring the Koszul resolution of $M_1$
with $M_2$ gives the Koszul complex
\[
K_\bullet(0,y;M_2),
\]
because multiplication by $x$ is zero on
$M_2$, whereas $y$ is a nonzerodivisor
on $M_2$. Hence
\[
\Tor_i^R(M_1,M_2)
\cong
\begin{cases}
R/(x,y,z),& i=0,1,\\
0,& i\ge2.
\end{cases}
\]
The two nonzero Tor modules are isomorphic
to $k[w]_{(w)}$, and each has multiplicity
one in dimension one. Consequently,
\[
\chi_1(M_1,M_2)=1-1=0.
\]
Before localization, the corresponding
graded Tor modules are $k[w]$ in
homological degree zero and $k[w](-1)$
in homological degree one.

The Ext formula can be verified just as
explicitly. Since $M_1$ and $M_2$ are
quotients by regular sequences of length
two, Koszul duality gives
\[
\RHom_R(M_j,R)\simeq M_j[-2]
\qquad\text{for }j=1,2.
\]
Putting $T=M_1\Lt M_2$ and using the
perfectness of the two modules, we obtain
\[
\begin{aligned}
\RHom_R(T,R)
&\simeq
\RHom_R(M_1,R)\Lt\RHom_R(M_2,R)\\
&\simeq T[-4].
\end{aligned}
\]
It follows that
\[
\Ext_R^j(M_1,M_2;R)
\cong
\begin{cases}
R/(x,y,z),& j=3,4,\\
0,& \text{otherwise}.
\end{cases}
\]
In particular,
\[
\sum_j(-1)^j
e_1\bigl(\Ext_R^j(M_1,M_2;R)\bigr)
=-1+1=0,
\]
in agreement with
Theorem~\ref{teo:excesso}\textup{(b)}.
\end{exemplo}

\begin{observacao}
Theorem~\ref{teo:excesso} detects only the
components of maximal dimension
$d=\dim_R M$. Minimal components of smaller
dimension make no contribution to $e_d$.

One cannot recover their contributions
simply by replacing $d$ with a smaller
integer $d'$, since the additivity of
$e_{d'}$ requires the modules involved to
have dimension at most $d'$.

It is also important to distinguish excess
intersection from the presence of components
of non-maximal dimension. Excess is measured
by comparing the codimensions of the
localized factors with the height of the
prime under consideration, rather than by
comparing the dimensions of the components.

The next construction records the local
Euler characteristics at all minimal
components of the common support, without
restricting attention to a single
dimension-weighted multiplicity.
\end{observacao}

\subsection{Local Euler cycles}

The Euler characteristic in dimension $d$
records only the components of maximal
dimension in the common support. To retain
the local contributions of all its minimal
components, we introduce the following
cycle with respect to a fixed support.

\begin{proposicao}[Euler cycles with fixed support]
\label{prop:localcycle}
Let $R$ be a Noetherian ring and let
$Z\subseteq\operatorname{Spec}R$ be a closed
subset. Write $\operatorname{Min}(Z)$ for
the finite set of minimal primes of $Z$.
As in Remark~\ref{obs:ktheory}, let
$K_0^Z(R)$ denote the Grothendieck group
of perfect complexes with homology supported
on $Z$, with relations induced by
distinguished triangles.

There is a canonical homomorphism
\[
\operatorname{cyc}_Z\colon K_0^Z(R)
\longrightarrow
\bigoplus_{\mathfrak p\in\operatorname{Min}(Z)}
\mathbb Z[\mathfrak p]
\]
given by
\[
\operatorname{cyc}_Z([C])
=
\sum_{\mathfrak p\in\operatorname{Min}(Z)}
\left(
\sum_i(-1)^i
\length_{R_{\mathfrak p}}H_i(C_{\mathfrak p})
\right)[\mathfrak p].
\]

In particular, if $M_1,\dots,M_s$ are finite
$R$-modules of finite projective dimension,
and
\[
T=M_1\Lt\cdots\Lt M_s,
\qquad
Z=\Supp(M_1\otimes_R\cdots\otimes_R M_s),
\]
then
\[
\begin{aligned}
\operatorname{cyc}_Z([T])
={}&
\sum_{\mathfrak p\in\operatorname{Min}(Z)}
\chi^{R_{\mathfrak p}}
\bigl((M_1)_{\mathfrak p},\dots,
(M_s)_{\mathfrak p}\bigr)
[\mathfrak p].
\end{aligned}
\]

If, in addition, $R$ is local, $Z\ne\varnothing$
and $d=\dim Z$, then
\[
\begin{aligned}
\chi_d(M_1,\dots,M_s)
={}&
\sum_{\substack{
\mathfrak p\in\operatorname{Min}(Z)\\
\dim R/\mathfrak p=d}}
e_d(R/\mathfrak p)\\
&\qquad\cdot
\chi^{R_{\mathfrak p}}
\bigl((M_1)_{\mathfrak p},\dots,
(M_s)_{\mathfrak p}\bigr).
\end{aligned}
\]
Thus $\chi_d(M_1,\dots,M_s)$ is the sum
of the coefficients of the Euler cycle
over the components of dimension $d$,
weighted by their Hilbert--Samuel
multiplicities.
\end{proposicao}

\begin{proof}
Let $C$ be a perfect complex with homology
supported on $Z$, and let
$\mathfrak p\in\operatorname{Min}(Z)$.
Under the correspondence between the primes
of $R_{\mathfrak p}$ and the primes of $R$
contained in $\mathfrak p$, the minimality
of $\mathfrak p$ in $Z$ gives
\[
\Supp_{R_{\mathfrak p}}
H_i(C_{\mathfrak p})
\subseteq
\{\mathfrak pR_{\mathfrak p}\}
\]
for every $i$.
Since $C_{\mathfrak p}$ is perfect, its
homology modules are finite, have finite
length and vanish outside a finite range
of degrees. Consequently, the local Euler
characteristic
\[
\chi(C_{\mathfrak p})
=
\sum_i(-1)^i
\length_{R_{\mathfrak p}}H_i(C_{\mathfrak p})
\]
is well defined.

Given a distinguished triangle
\[
C'\longrightarrow C\longrightarrow C''
\longrightarrow C'[1]
\]
of perfect complexes with homology supported
on $Z$, localization at $\mathfrak p$
preserves the triangle.
All the terms of the associated long exact
homology sequence have finite length, and
only finitely many of them are nonzero.
Taking alternating sums gives
\[
\chi(C_{\mathfrak p})
=
\chi(C'_{\mathfrak p})
+\chi(C''_{\mathfrak p}).
\]
Thus the local Euler characteristic at
$\mathfrak p$ induces a homomorphism
\[
K_0^Z(R)\longrightarrow\mathbb Z.
\]
Together, these homomorphisms define
$\operatorname{cyc}_Z$.

For $T=M_1\Lt\cdots\Lt M_s$, compatibility
of localization with derived tensor products
gives
\[
T_{\mathfrak p}
\simeq
(M_1)_{\mathfrak p}\Lt\cdots\Lt
(M_s)_{\mathfrak p}
\]
in $D(R_{\mathfrak p})$.
It follows that
\[
\chi(T_{\mathfrak p})
=
\chi^{R_{\mathfrak p}}
\bigl((M_1)_{\mathfrak p},\dots,
(M_s)_{\mathfrak p}\bigr),
\]
which proves the asserted description of
the coefficients.

Finally, suppose that $R$ is local and
$d=\dim Z$.
Every prime $\mathfrak p\in Z$ satisfying
$\dim R/\mathfrak p=d$ is minimal in $Z$.
Hence
\[
\{\mathfrak p\in\operatorname{Min}(Z):
\dim R/\mathfrak p=d\}
=\Sigma_d,
\]
where $\Sigma_d$ is the set introduced in
the preceding subsection.
The weighted sum over the components of
dimension $d$ is therefore precisely the
localization formula of
Theorem~\ref{teo:excesso}\textup{(a)}.
\end{proof}

The construction thus records the numerical
contributions of all minimal components of
the common support, regardless of their
dimensions. In contrast, the invariant
$\chi_d$ retains only the weighted
contributions of those of maximal dimension.

When $R$ is regular and
$T=M_1\Lt\cdots\Lt M_s$ is a derived tensor
product of finite modules, all the coefficients
of $\operatorname{cyc}_Z([T])$ are nonnegative
by Theorem~\ref{teo:serre}, applied over the
regular local rings $R_{\mathfrak p}$.
Thus the resulting Euler cycle is effective.
This need not hold for arbitrary perfect
complexes, since
\[
\operatorname{cyc}_Z([C[1]])
=-\operatorname{cyc}_Z([C]).
\]

The choice of support is part of the
construction: enlarging $Z$ may change
its set of minimal primes and hence the
components recorded by $\operatorname{cyc}_Z$.
We therefore make no assertion of independence
from the chosen support, nor do we identify
these local numerical contributions with
the refined excess-intersection classes
of \cite{Ful}.

\subsection{A lower bound in arbitrary intersection dimension}

We now extend the estimate of Proposition~\ref{prop:limite}
to proper intersections of arbitrary dimension and to
unramified mixed characteristic. The proof combines the
reduction formula with superficial sections. We begin by
examining how multiplicity behaves under such a section.

\begin{lema}[A superficial section]\label{lema:superficial}
Let $(R,\m)$ be a Noetherian local ring, let $r\ge1$,
and let $H$ be a finite $R$-module of dimension at most $r$.
Suppose that $a\in\m\setminus\m^2$ has initial form acting
injectively in all sufficiently large degrees of
$\operatorname{gr}_{\m}H$. Put
$\overline R=R/(a)$ and $\mathcal{N}=0:_H a$.
Then $\mathcal{N}$ has finite length,
$\dim H/aH\le r-1$, and
\[
e_r^R(H)
=e_{r-1}^{\overline R}(H/aH)
-e_{r-1}^{\overline R}(\mathcal{N}).
\]
Moreover, if $\dim H=r$, then $\dim H/aH=r-1$.
\end{lema}

\begin{proof}
The injectivity of the initial form of $a$ in sufficiently
large degrees, together with the $\m$-adic separation of $H$,
implies that
\[
\mathcal{N}\cap\m^tH=0
\qquad(t\gg0).
\]
Indeed, a nonzero element of this intersection would have
finite filtration order at least $t$, and its initial form
would be annihilated by that of $a$. Consequently,
$\mathcal{N}$ embeds into $H/\m^tH$ for sufficiently large
$t$ and therefore has finite length.

By the Artin--Rees lemma, there is an integer $u\ge1$
such that
\[
aH\cap\m^{t+1}H
\subseteq a\m^{t+1-u}H
\qquad(t\gg0).
\]
If $av\in\m^{t+1}H$, we may thus write $v=v'+w$, where
$v'\in\m^{t+1-u}H$ and $w\in\mathcal{N}$.
If $v'\notin\m^tH$, its filtration order is an integer
$j$ satisfying $t+1-u\le j<t$. For sufficiently large
$t$, the injectivity of the initial form of $a$ in
degree $j$ implies that $av'$ has filtration order
$j+1\le t$. This contradicts the fact that
$av'=av\in\m^{t+1}H$. Hence
\[
(\m^{t+1}H:_H a)=\m^tH+\mathcal{N}
\qquad(t\gg0).
\]

Consider the map induced by multiplication by $a$,
\[
H/\m^tH\xrightarrow{\ a\ }H/\m^{t+1}H.
\]
For sufficiently large $t$, its kernel is isomorphic
to $\mathcal{N}$, since
$\mathcal{N}\cap\m^tH=0$, and its cokernel is
$H/(aH+\m^{t+1}H)$. Taking lengths gives
\[
\begin{aligned}
\length_R\big(H/(aH+\m^{t+1}H)\big)
&=\length_R(H/\m^{t+1}H)\\
&\quad-\length_R(H/\m^tH)
+\length_R\mathcal{N}.
\end{aligned}
\]

Comparing Hilbert--Samuel polynomials, we obtain
$\dim H/aH\le r-1$. If $r>1$, the difference of the
polynomials on the right has coefficient
$e_r^R(H)/(r-1)!$ in degree $r-1$, while
$e_{r-1}^{\overline R}(\mathcal{N})=0$.
If $r=1$, the finite-length correction must be
retained, and the same identity gives
\[
\length_R(H/aH)=e_1^R(H)+\length_R\mathcal{N}.
\]

Since $H/aH$ and $\mathcal{N}$ are annihilated by $a$,
their Hilbert--Samuel multiplicities over $R$ and
$\overline R$ coincide. This proves the desired formula.

Finally, if $\dim H=r$, then $e_r^R(H)>0$, and the
formula shows that
$e_{r-1}^{\overline R}(H/aH)>0$.
Consequently, $\dim H/aH=r-1$.
\end{proof}

\begin{lema}[Two-factor lower bound]\label{lema:pair-lower}
Let $(A,\mathfrak n)$ be a regular local ring containing
a field or of unramified mixed characteristic.
If $P$ and $Q$ are nonzero finite $A$-modules such that
$P\otimes_AQ$ has finite length and
$\dim P+\dim Q=\dim A$, then
\[
\chi^A(P,Q)\ge e_A(P)e_A(Q).
\]
\end{lema}

\begin{proof}
In equal characteristic, this is the case of two factors
in Proposition~\ref{prop:limite}.

In mixed characteristic, we apply Skalit
\cite[Theorem~A]{Sk}.
His theorem applies to a regular local ring $A$
containing a discrete valuation ring $A_0$ with perfect
residue field and uniformizer
$\pi\in\mathfrak n\setminus\mathfrak n^2$.
If $A$ is unramified of mixed characteristic with
residue characteristic $p$, we may take
$A_0=\mathbb Z_{(p)}$, whose residue field is
$\mathbb F_p$ and whose uniformizer is $p$.
The unramified hypothesis ensures that
$p\notin\mathfrak n^2$.

Thus all the hypotheses of Skalit's theorem are
satisfied. In particular, neither completeness of $A$
nor perfection of its residue field is required.
\end{proof}

\begin{teorema}[Theorem C: lower bound in proper intersections]
\label{teo:lower-general}
Let $(R,\m)$ be a regular local ring of dimension $n$,
containing a field or of unramified mixed characteristic.
Let $M_1,\dots,M_s$ be nonzero finite $R$-modules,
and put
\[
M=M_1\otimes_R\cdots\otimes_R M_s,
\qquad d=\dim M.
\]
If
\[
\sum_{j=1}^s\codim_R M_j=n-d,
\]
then
\[
\chi_d^R(M_1,\dots,M_s)
\ge\prod_{j=1}^s e_R(M_j).
\]
\end{teorema}

\begin{proof}
We work with the class $\mathcal C$ of regular local
rings containing a field or of unramified mixed
characteristic.
This class is closed under localization, as discussed
in the proof of Theorem~\ref{teo:serre}, and under
the faithfully flat local extension $R[t]_{\m R[t]}$.
The numerical input specific to these characteristics
is the two-factor estimate of Lemma~\ref{lema:pair-lower}.
We return to this point in
Corollary~\ref{cor:quantitative-reduction}.

We argue by induction on the number $s$ of factors,
proving the assertion for all intersection dimensions
and all rings in $\mathcal C$.
For $s=1$, the assertion follows from the definition,
since
\[
\chi_d^R(M_1)=e_R(M_1),
\qquad d=\dim M_1.
\]
Suppose that $s\ge2$ and that the assertion holds
for $s-1$ factors in arbitrary intersection dimension.
Write $c_j=\codim_R M_j$ for each $j$.

Consider first the case $d=0$. Put
\[
\begin{gathered}
W=\Supp(M_1\otimes_R\cdots\otimes_R M_{s-1}),
\qquad h=\dim M_s=n-c_s,\\
A=\{\mathfrak q\in W:\dim R/\mathfrak q=n-h\}.
\end{gathered}
\]
These are the sets and integers appearing in
Proposition~\ref{prop:reduction}.
Put $d'=n-h$.
The properness hypothesis gives
\[
\sum_{j<s}c_j=n-c_s=h.
\]
By Proposition~\ref{prop:reduction}, every prime
of $W$ has height at least $h$.

For each $j<s$, choose a prime
$\mathfrak p_j\in\Supp M_j$ of height $c_j$,
and let $\mathfrak q_0$ be minimal over
$\mathfrak p_1+\cdots+\mathfrak p_{s-1}$.
Since the supports of the $M_j$ are closed under
specialization, $\mathfrak q_0\in W$.
The height inequality of Lemma~\ref{lema:dim}
therefore gives
\[
h\le\htp\mathfrak q_0
\le\sum_{j<s}c_j=h.
\]
Consequently, $\htp\mathfrak q_0=h$, and hence
\[
\dim W=d'=n-h.
\]
Thus the intersection of the first $s-1$ factors
is itself proper, since
\[
\sum_{j<s}c_j=n-d'.
\]

For every $\mathfrak q\in A$, the pair
$(R/\mathfrak q,M_s)$ is a proper finite-length
intersection. Moreover, the localized Euler
characteristics of the first $s-1$ factors are
nonnegative by Theorem~\ref{teo:serre}.
Applying the reduction formula and the two-factor
lower bound, we obtain
\[
\begin{aligned}
\chi^R(M_1,\dots,M_s)
&=\sum_{\mathfrak q\in A}
  \chi^{R_{\mathfrak q}}
  \big((M_j)_{\mathfrak q}:j<s\big)
  \chi^R(R/\mathfrak q,M_s)\\
&\ge e_R(M_s)\sum_{\mathfrak q\in A}
  \chi^{R_{\mathfrak q}}
  \big((M_j)_{\mathfrak q}:j<s\big)
  e_R(R/\mathfrak q)\\
&=e_R(M_s)\chi_{d'}^R(M_1,\dots,M_{s-1})\\
&\ge\prod_{j=1}^s e_R(M_j).
\end{aligned}
\]
The second equality follows from
Theorem~\ref{teo:excesso}\textup{(a)}, since $A$
consists precisely of the primes $\mathfrak q\in W$
for which $\dim R/\mathfrak q=d'$.
The last inequality is the induction hypothesis
on the number of factors.
This proves the assertion when $d=0$.

Keeping $s$ fixed, we now argue by induction
on the intersection dimension.
Suppose that $d>0$ and that the assertion holds
in every smaller intersection dimension over
every ring in $\mathcal C$.

We first reduce to prime cyclic modules.
By additivity of $\chi_d^R$ in each variable,
we may choose a prime filtration of every $M_j$.
Each factor of the filtration of $M_j$ has the
form $R/\mathfrak p_j$, with
\[
\mathfrak p_j\in\Supp M_j,
\qquad
\htp\mathfrak p_j\ge c_j.
\]
At every application of additivity, the supports
of the tensor products involving the submodule
and quotient are contained in the support of
the tensor product involving the middle term.
Consequently, every tuple of prime filtration
factors has common support contained in $\Supp M$
and therefore of dimension at most $d$.

Suppose that $\htp\mathfrak p_j>c_j$ for at least
one $j$. If the common support of the corresponding
cyclic factors has dimension smaller than $d$,
their contribution to $\chi_d^R$ is zero by definition.
Otherwise, this intersection has dimension $d$ and
\[
\sum_{j=1}^s\htp\mathfrak p_j
>\sum_{j=1}^s c_j=n-d.
\]
The vanishing assertion of
Theorem~\ref{teo:excesso}\textup{(c)}
then gives
\[
\chi_d^R(R/\mathfrak p_1,\dots,R/\mathfrak p_s)=0.
\]

It remains to consider the tuples satisfying
$\htp\mathfrak p_j=c_j$ for every $j$.
By Lemma~\ref{lema:dim}, their common support
has dimension at least $d$ and hence exactly $d$.
These tuples therefore define proper intersections
of dimension $d$.

For a prime $\mathfrak p\in\Supp M_j$ of height
$c_j$, localization of the prime filtration at
$\mathfrak p$ shows that the number of occurrences
of $R/\mathfrak p$ is
$\length_{R_{\mathfrak p}}((M_j)_{\mathfrak p})$.
Indeed, $\mathfrak p$ is minimal in $\Supp M_j$,
so the only nonzero filtration factors after
localization at $\mathfrak p$ are copies of
the residue field of $R_{\mathfrak p}$.

By the associativity formula for Hilbert--Samuel
multiplicity,
\[
e_R(M_j)
=\sum_{\substack{\mathfrak p\in\Supp M_j\\
                 \htp\mathfrak p=c_j}}
\length_{R_{\mathfrak p}}((M_j)_{\mathfrak p})
\,e_R(R/\mathfrak p).
\]
Thus, once the lower bound has been established for
the proper cyclic intersections, summing it with
the corresponding filtration multiplicities gives
the desired estimate for the original modules.
We may therefore assume that
$M_j=R/\mathfrak p_j$ for every $j$.

For these cyclic factors, we shall choose a common
superficial element that lowers the intersection
dimension by one while preserving both sides of
the desired inequality.

We may assume that the residue field
$\kappa=R/\m$ is infinite.
Otherwise, replace $R$ by the faithfully flat
local extension
\[
R'=R[t]_{\m R[t]},
\]
whose maximal ideal is $\m R'$ and whose residue
field is $\kappa(t)$.
The ring $R'$ is regular and has the same dimension
as $R$. In unramified mixed characteristic,
the natural identification
\[
\frac{\m R'}{(\m R')^2}
\cong
\frac{\m}{\m^2}\otimes_\kappa\kappa(t)
\]
shows that the condition $p\notin\m^2$ is preserved,
where $p$ is the residue characteristic.
Hence $R'$ belongs to $\mathcal C$.

For every finite $R$-module $L$ and every $q\ge1$,
faithful flatness and the fact that the closed fibre
is a field give
\[
\length_{R'}\big((L/\m^qL)\otimes_RR'\big)
=\length_R(L/\m^qL).
\]
Thus the Hilbert--Samuel functions, and consequently
the dimensions and multiplicities of finite modules,
are unchanged by this extension.
Flat base change for multiple Tor
(Corollary~\ref{cor:prop}\textup{(e)})
then gives
\[
\chi_d^{R'}(M_1\otimes_RR',\dots,M_s\otimes_RR')
=\chi_d^R(M_1,\dots,M_s).
\]
The cyclic factors remain prime cyclic modules,
since their extensions are quotients by the
prime ideals $\mathfrak p_jR'$.
We may therefore work over $R'$ without changing
the desired inequality.

Write
\[
T=M_1\Lt\cdots\Lt M_s,
\qquad
G=\operatorname{gr}_{\m}R.
\]
Choose an element $a\in\m\setminus\m^2$ whose
initial form $a^*\in G_1$ acts injectively in
all sufficiently large degrees of the associated
graded modules of every $M_j$ and every nonzero
$H_i(T)$.

Such a choice is possible because only finitely
many modules are involved and the residue field
is infinite.
Indeed, the homogeneous associated primes of
these graded modules that do not contain the
irrelevant ideal $G_+$ determine finitely many
proper linear subspaces of $G_1$.
We choose a nonzero $a^*$ outside their union.

If $R$ is of unramified mixed characteristic with
residue characteristic $p$ and $n\ge2$, we also
require that $a^*$ not lie in the line spanned by
the nonzero initial form of $p$.
This is again a proper linear subspace of $G_1$,
so the additional condition is compatible with
the preceding choice.

Since $a\in\m\setminus\m^2$, it is part of a regular
system of parameters of $R$, and
$\overline R=R/(a)$ is regular local of dimension $n-1$.
If $R$ contains a field, so does $\overline R$.
In unramified mixed characteristic, our additional
choice ensures that the image of $p$ in the cotangent
space of $\overline R$ is nonzero when $n\ge2$,
so $\overline R$ is again of unramified mixed
characteristic. If $n=1$, the quotient is a field.
Thus $\overline R$ belongs to $\mathcal C$.

By Lemma~\ref{lema:superficial}, each annihilator
$0:_{M_j}a$ has finite length.
But $M_j=R/\mathfrak p_j$ is a domain of dimension
at least $d>0$. Therefore the class of $a$ in
$M_j$ cannot be zero, since otherwise
$0:_{M_j}a=M_j$ would have positive dimension.
It follows that $a$ is a nonzerodivisor on every
$M_j$.

Put $N_j=M_j/aM_j$.
By Nakayama's lemma, all the $N_j$ are nonzero.
Applying Lemma~\ref{lema:superficial} with
$r=\dim_R M_j$, and using $0:_{M_j}a=0$, gives
\[
\dim_{\overline R}N_j=\dim_R M_j-1,
\qquad
e_{\overline R}(N_j)=e_R(M_j).
\]
Moreover,
\[
N_1\otimes_{\overline R}\cdots
\otimes_{\overline R}N_s
\cong M/aM.
\]
Since $a^*$ is also filter-regular on
$\operatorname{gr}_{\m}M$, another application
of Lemma~\ref{lema:superficial}, now with $r=d$,
gives
\[
\dim_{\overline R}
(N_1\otimes_{\overline R}\cdots
\otimes_{\overline R}N_s)=d-1.
\]
In particular,
\[
\codim_{\overline R}N_j=\codim_R M_j,
\]
and hence the $N_j$ intersect properly over
$\overline R$, since
\[
\sum_{j=1}^s\codim_{\overline R}N_j
=n-d=\dim\overline R-(d-1).
\]

As $a$ is a nonzerodivisor on $R$ and on each
$M_j$, the length-one free resolution of
$\overline R$ gives
\[
M_j\Lt_R\overline R\simeq N_j.
\]
Derived base change and associativity of the
derived tensor product therefore yield
\[
T\Lt_R\overline R
\simeq
N_1\Lt_{\overline R}\cdots
\Lt_{\overline R}N_s.
\]

Tensoring the triangle associated with
multiplication by $a$ on $R$ with $T$ gives
a distinguished triangle in $D(R)$,
\[
T\xrightarrow{\ a\ }T
\longrightarrow T\Lt_R\overline R
\longrightarrow T[1].
\]
The resulting long exact homology sequence yields
short exact sequences of $\overline R$-modules
\[
\begin{aligned}
0\longrightarrow H_i(T)/aH_i(T)
&\longrightarrow H_i(T\Lt_R\overline R)\\
&\longrightarrow (0:_{H_{i-1}(T)}a)
\longrightarrow0,
\end{aligned}
\]
where $H_{-1}(T)=0$.

Since $\Supp H_i(T)\subseteq\Supp M$, all the
$H_i(T)$ have dimension at most $d$.
By Lemma~\ref{lema:superficial}, their quotients
by $a$ have dimension at most $d-1$, and their
annihilators by $a$ have finite length.
Consequently, every module in the short exact
sequences above has dimension at most $d-1$.

Applying the additive invariant
$e_{d-1}^{\overline R}$ to these sequences,
taking alternating sums, and reindexing the
annihilator terms, we obtain
\[
\begin{aligned}
\chi_{d-1}^{\overline R}(N_1,\dots,N_s)
&=\sum_i(-1)^i
\Big[
e_{d-1}^{\overline R}(H_i(T)/aH_i(T))\\
&\hspace{38mm}
-e_{d-1}^{\overline R}(0:_{H_i(T)}a)
\Big]\\
&=\sum_i(-1)^i e_d^R(H_i(T))\\
&=\chi_d^R(M_1,\dots,M_s),
\end{aligned}
\]
where the second equality follows from
Lemma~\ref{lema:superficial}.
All the sums are finite, since $T$ is perfect.

We may now apply the induction hypothesis on
the intersection dimension to the proper
intersection of the $N_j$ over $\overline R$.
It follows that
\[
\begin{aligned}
\chi_d^R(M_1,\dots,M_s)
&=\chi_{d-1}^{\overline R}(N_1,\dots,N_s)\\
&\ge\prod_{j=1}^s e_{\overline R}(N_j)\\
&=\prod_{j=1}^s e_R(M_j).
\end{aligned}
\]
This proves the assertion for prime cyclic
modules. The reduction by prime filtrations
then gives the inequality for arbitrary finite
modules, completing the proof.
\end{proof}

\begin{corolario}\label{cor:lower-finite}
Over a regular local ring containing a field or of
unramified mixed characteristic, every proper
finite-length intersection of nonzero finite modules
$M_1,\dots,M_s$ satisfies
\[
\chi^R(M_1,\dots,M_s)
\ge\prod_{j=1}^s e_R(M_j).
\]
In particular, its multiple Euler characteristic
is strictly positive.
\end{corolario}

\begin{proof}
Apply Theorem~\ref{teo:lower-general} with $d=0$,
and recall that the Hilbert--Samuel multiplicity
of every nonzero finite module is positive.
\end{proof}

\begin{corolario}[Reduction of the quantitative lower-bound problem]
\label{cor:quantitative-reduction}
The following statements are equivalent, with each
statement understood to hold over every regular
local ring $R$.
\begin{enumerate}
\item[\textup{(i)}]
For every proper finite-length intersection of
two nonzero finite $R$-modules $P,Q$,
\[
\chi^R(P,Q)\ge e_R(P)e_R(Q).
\]

\item[\textup{(ii)}]
For every $s\ge2$ and every family of nonzero
finite $R$-modules $M_1,\dots,M_s$ satisfying
\[
\sum_{j=1}^s\codim_R M_j=\dim R-d,
\qquad
d=\dim(M_1\otimes_R\cdots\otimes_R M_s),
\]
one has
\[
\chi_d^R(M_1,\dots,M_s)
\ge\prod_{j=1}^s e_R(M_j).
\]
\end{enumerate}
Moreover, in \textup{(i)} it suffices to consider
pairs of prime cyclic modules
$P=R/\mathfrak p$ and $Q=R/\mathfrak q$.
\end{corolario}

\begin{proof}
Assume \textup{(i)}.
The proof of Theorem~\ref{teo:lower-general}
then applies with $\mathcal C$ equal to the
class of all regular local rings.
Indeed, its remaining numerical inputs are
the vanishing and nonnegativity assertions of
Theorems~\ref{teo:serre} and
\ref{teo:excesso}\textup{(c)}, which hold over
every regular local ring.

Furthermore, localization, the faithfully flat
local extension used to enlarge the residue field,
and quotienting by an element of a regular system
of parameters all preserve regularity.
There is no need to impose the additional restriction
on the superficial element involving the residue
characteristic $p$.
Thus the same induction proves \textup{(ii)}.

Conversely, taking $s=2$ and $d=0$ in
\textup{(ii)} gives \textup{(i)}.

To prove the last assertion, suppose that the
two-factor estimate holds for proper
finite-length intersections of prime cyclic
modules. Let $P,Q$ be nonzero finite $R$-modules
intersecting properly with tensor product of
finite length, and choose prime filtrations
of both modules. Put
\[
c=\codim_R P,\qquad c'=\codim_R Q,
\]
so that $c+c'=\dim R$.

Every pair of filtration factors has tensor
product of finite length, and their corresponding
prime heights are at least $c$ and $c'$,
respectively.
If at least one of these inequalities is strict,
the corresponding contribution is zero by
Serre's vanishing theorem.

For the remaining pairs, the prime heights
are exactly $c$ and $c'$, so the intersections
are proper.
Applying the assumed lower bound to these
pairs and summing with their filtration
multiplicities gives
\[
\begin{aligned}
\chi^R(P,Q)
&\ge
\left(
\sum_{\substack{\mathfrak p\in\Supp P\\
                 \htp\mathfrak p=c}}
\length_{R_{\mathfrak p}}P_{\mathfrak p}
\,e_R(R/\mathfrak p)
\right)\cdot
\left(
\sum_{\substack{\mathfrak q\in\Supp Q\\
                 \htp\mathfrak q=c'}}
\length_{R_{\mathfrak q}}Q_{\mathfrak q}
\,e_R(R/\mathfrak q)
\right)\\
&=e_R(P)e_R(Q),
\end{aligned}
\]
where the last equality follows from the
associativity formula for Hilbert--Samuel
multiplicity.
\end{proof}

\begin{observacao}
Theorem~\ref{teo:lower-general} applies to arbitrary
nonzero finite modules, without an equidimensionality
hypothesis. In the dimension-reduction argument,
the correction term $e_0(0:_H a)$ must be retained
when passing from intersection dimension one to
dimension zero.

The lower bound is unconditional in equal and
unramified mixed characteristic, relying in the
latter case on Skalit's two-factor estimate.
In ramified mixed characteristic, the argument
reduces the corresponding assertion to the same
quantitative estimate for pairs.

\end{observacao}

\section{Geometric interpretation}\label{sec:geom}

We now interpret the algebraic results of
Sections~\ref{sec:serre} and~\ref{sec:ext}
in geometric terms and establish a canonical
description of the global excess algebra
associated with a family of regular immersions.

\subsection{The intersection multiplicity}

Let $X$ be a regular Noetherian scheme,
let $V_1,\dots,V_s\subseteq X$ be integral
closed subschemes, and let $Z$ be an irreducible
component of their scheme-theoretic intersection.
Write $\eta_Z$ for the generic point of $Z$
and abbreviate $\mathcal O_{X,\eta_Z}$ to
$\mathcal O_{X,Z}$.

The ring $R:=\mathcal O_{X,Z}$ is regular local
of dimension $c=\codim_X Z$.
For each $j$, put
\[
M_j:=\mathcal O_{V_j,Z}=R/\mathfrak p_j,
\qquad
c_j:=\codim_R M_j=\htp\mathfrak p_j,
\]
where $\mathfrak p_j$ is the prime ideal defining
$V_j$ at $\eta_Z$.
Since $Z$ is an irreducible component of the
intersection,
\[
M_1\otimes_R\cdots\otimes_R M_s
\cong\mathcal O_{V_1\cap\cdots\cap V_s,Z}
\]
has finite length over $R$.

We define the \emph{intersection multiplicity}
of $V_1,\dots,V_s$ along $Z$ by
\[
\begin{aligned}
i(Z;V_1,\dots,V_s)
&:=\chi^R(M_1,\dots,M_s)\\
&=\sum_{i\ge0}(-1)^i\,
\length_R\Tor_i^R
(\mathcal O_{V_1,Z},\dots,\mathcal O_{V_s,Z}).
\end{aligned}
\]
By the dimension inequality
(Theorem~\ref{teo:serre}\textup{(A1)}),
\[
\exc(Z):=\sum_{j=1}^s c_j-c\ge0.
\]
We call $\exc(Z)$ the \emph{excess} of the
intersection along $Z$.

Suppose, in particular, that $X$ is of finite
type over a field, and let $X_0$ be the irreducible
component of $X$ containing $Z$.
Since $X$ is regular, $X_0$ is the unique
irreducible component containing $Z$, and each
$V_j$ is contained in $X_0$.
In this situation,
\[
c=\dim X_0-\dim Z,
\qquad
c_j=\dim X_0-\dim V_j.
\]
The dimension inequality can therefore be
written as
\[
\dim Z\ge\dim X_0-\sum_{j=1}^s c_j,
\]
where $\dim X_0-\sum_jc_j$ is the
\emph{virtual dimension} of the intersection
in $X_0$.
The excess measures the difference between
the actual dimension of $Z$ and this
virtual dimension.

We say that the intersection is \emph{proper
along $Z$} if $\exc(Z)=0$, and \emph{in excess
along $Z$} if $\exc(Z)>0$.
For two subvarieties $V,W$ of an irreducible
variety $X$, properness along $Z$ is thus
equivalent to
\[
\dim Z=\dim V+\dim W-\dim X.
\]

The numerical multiplicities considered here
should be distinguished from the refined
intersection classes of Fulton \cite{Ful}.
For two properly intersecting subvarieties of
a smooth variety, Serre's multiplicities give
the coefficients of the classical intersection
cycle. When the successive intersections of
several subvarieties are proper, the reduction
formula of Proposition~\ref{prop:reduction}
identifies the corresponding coefficients with
the multiple Euler characteristics considered here;
compare the associativity of proper intersection
products in \cite[\S43.20, Tag~0B1K]{Stacks}.

In the presence of excess, the intersection
product in the Chow group is described by
refined intersection classes rather than
generic lengths. In the setting of the
excess intersection formula for regular
immersions, these classes involve the top
Chern class of the excess bundle
\cite[Theorem~6.3]{Ful}.
Consequently, vanishing of Serre's numerical
multiplicity along an excess component does
not imply vanishing of the corresponding
refined Chow class.

\begin{proposicao}[Geometric intersection multiplicities]
\label{prop:geom}
With the notation above, the following
statements hold:
\begin{enumerate}
\item[\textup{(a)}]
If $\exc(Z)=0$, then
\[
i(Z;V_1,\dots,V_s)\ge0,
\]
with strict inequality if $R$ contains a field
or is of unramified mixed characteristic.

Moreover, if all the modules
$\mathcal O_{V_j,Z}$ are Cohen--Macaulay, then
\[
\Tor_i^R(\mathcal O_{V_1,Z},\dots,
\mathcal O_{V_s,Z})=0
\qquad(i>0),
\]
and
\[
i(Z;V_1,\dots,V_s)
=\length_R\mathcal O_{V_1\cap\cdots\cap V_s,Z},
\]
in every characteristic.

\item[\textup{(b)}]
If $\exc(Z)>0$, then
\[
i(Z;V_1,\dots,V_s)=0
\]
in every characteristic.
\end{enumerate}
\end{proposicao}

\begin{proof}
Apply Theorem~\ref{teo:serre} to the modules
$M_1,\dots,M_s$ over $R$, noting that
\[
\sum_{j=1}^s\codim_R M_j-\dim R=\exc(Z).
\]
This gives the assertions on vanishing,
nonnegativity and strict positivity.

If the modules $\mathcal O_{V_j,Z}$ are
Cohen--Macaulay and $\exc(Z)=0$,
Proposition~\ref{prop:cm-general} gives
\[
\Tor_i^R(M_1,\dots,M_s)=0
\qquad(i>0).
\]
The multiple Euler characteristic therefore
reduces to the length of the ordinary tensor
product, which is
$\mathcal O_{V_1\cap\cdots\cap V_s,Z}$.
\end{proof}

For proper intersections in equal or unramified
mixed characteristic,
Corollary~\ref{cor:lower-finite} gives the
quantitative estimate
\[
i(Z;V_1,\dots,V_s)
\ge\prod_{j=1}^s e_R(\mathcal O_{V_j,Z}).
\]
In the graded finite-length setting,
Corollary~\ref{cor:bezout} gives equality
in this estimate.

More generally, one may localize at a point
of the intersection that is not necessarily
the generic point of an irreducible component.
The resulting tensor product may then have
positive dimension, and
Theorem~\ref{teo:excesso} expresses its
dimension-weighted Euler characteristic in
terms of the numerical multiplicities along
the components of maximal dimension.

The numerical intersection cycle
\[
\sum_Z i(Z;V_1,\dots,V_s)[Z],
\]
where the sum runs over all irreducible components
of the intersection, is effective in every
characteristic by Theorem~\ref{teo:serre}.
Its support is contained in the union of the
components along which the intersection is proper,
since the numerical multiplicities vanish
along excess components.

In equal or unramified mixed characteristic,
this support is precisely the union of the
proper components, each occurring with a
strictly positive coefficient.
If strict positivity for proper intersections
of pairs holds over every regular local ring,
the same conclusion holds in ramified mixed
characteristic by
Corollary~\ref{cor:positivity}.

\begin{observacao}[Bézout and the vertex of the cone]
\label{obs:vertice}
The formula of Corollary~\ref{cor:bezout}
admits a geometric interpretation as an
intersection multiplicity at the common
vertex of affine cones over projective
varieties.

Let $S=k[X_1,\dots,X_n]$ be endowed with the
standard grading, and put
\[
R=S_{(X_1,\dots,X_n)}.
\]
For a nonempty projective subvariety
$V_j\subseteq\mathbb P^{n-1}_k$ with homogeneous
defining ideal $\mathfrak a_j$, its affine cone is
\[
C(V_j)=\operatorname{Spec}(S/\mathfrak a_j).
\]
The corresponding local ring at the vertex is
$M_j=R/\mathfrak a_jR$, and its Hilbert--Samuel
multiplicity is
\[
e_R(M_j)=\deg V_j.
\]

Suppose that $\sum_j c_j=n$, where
$c_j=\codim_R M_j$, and that the cones
meet only at the origin, set-theoretically.
The latter condition is equivalent to
their projective bases having empty common
intersection in $\mathbb P^{n-1}_k$.
The cones then intersect properly at their
common vertex, and Corollary~\ref{cor:bezout}
gives
\[
i(0;C(V_1),\dots,C(V_s))
=\prod_{j=1}^s\deg V_j.
\]

The graded formula does not require the
defining homogeneous ideals to be prime or
radical and therefore also applies to
nonreduced cones. For example, over
$R=k[x,y]_{(x,y)}$, the modules $R/(x^2)$
and $R/(y)$ give
\[
\chi^R(R/(x^2),R/(y))
=2\cdot1=2.
\]
Thus the double line $x^2=0$ meets the line
$y=0$ at the origin with multiplicity $2$.
\end{observacao}

\subsection{The diagonal and the derived intersection}

Let $X$ be a smooth separated variety of pure
dimension $n$ over a field $k$, and let
$V_1,\dots,V_s$ be closed subschemes of $X$.
Put
\[
V=V_1\times_k\cdots\times_k V_s\subseteq X^s,
\]
and let $\Delta\colon X\to X^s$ be the diagonal
morphism, where the products are taken over $k$.

The scheme-theoretic intersection of the $V_j$
is identified, via the diagonal, with the
intersection of $V$ and $\Delta(X)$ in $X^s$.
More precisely,
\[
\Delta(V_1\cap\cdots\cap V_s)
=V\cap\Delta(X)
\]
as closed subschemes of $X^s$.

This identification has a derived counterpart.
Let $\mathrm{pr}_j\colon X^s\to X$ denote
the projection onto the $j$th factor.
Since the products are taken over a field,
the projections are flat, and there is a
natural isomorphism
\[
\mathcal O_V
\simeq
\bigotimes_{j=1}^s{}^{\mathbf L}
\mathrm{pr}_j^*\mathcal O_{V_j}.
\]
Indeed, on products of affine open subsets,
this follows from the Künneth formula applied
to tensor products over $k$ of free resolutions.

Applying $\mathbf L\Delta^*$ and using
$\mathrm{pr}_j\circ\Delta=\operatorname{id}_X$
for every $j$, we obtain
\[
\mathbf L\Delta^*\mathcal O_V
\simeq
\mathcal O_{V_1}
\Lt_{\mathcal O_X}\cdots
\Lt_{\mathcal O_X}\mathcal O_{V_s}.
\]
See also \cite[Proposition~3.2]{Finegan} for
this derived formulation in the setting of
local complete intersection subschemes.

Since $\Delta$ is a closed immersion,
$\Delta_*$ is exact. The derived projection
formula therefore gives
\[
\Delta_*\mathbf L\Delta^*\mathcal O_V
\simeq
\mathcal O_V
\Lt_{\mathcal O_{X^s}}\mathcal O_{\Delta(X)}.
\]
Taking homology sheaves, we obtain natural
isomorphisms
\[
\begin{aligned}
&\Delta_*\Tor_i^{\mathcal O_X}
(\mathcal O_{V_1},\dots,\mathcal O_{V_s})\\
&\qquad\cong
\Tor_i^{\mathcal O_{X^s}}
(\mathcal O_V,\mathcal O_{\Delta(X)})
\end{aligned}
\]
of $\mathcal O_{X^s}$-modules for every $i\ge0$.
Here the structure sheaves of the closed
subschemes are regarded as modules over the
respective ambient schemes.

These isomorphisms are the geometric counterpart
of Proposition~\ref{prop:diag}.
An intersection of several factors in $X$
is replaced by an intersection of two factors
in $X^s$, one of which is the diagonal.
Since $X$ is smooth and separated over $k$,
the diagonal is a regular closed immersion
of codimension $n(s-1)$.

\begin{observacao}[Relation with Hochschild homology]
\label{obs:hochschild}
Let $R$ be a commutative $k$-algebra, where
$k$ is a field, and let $M,N$ be $R$-modules.
Regard $M\otimes_k N$ as an $R$-bimodule via
\[
a\cdot(m\otimes n)\cdot b
=am\otimes nb.
\]
The two-factor case of
Proposition~\ref{prop:diag} then gives
\[
\Tor_i^R(M,N)
\cong HH_i(R;M\otimes_k N),
\]
since Hochschild homology with coefficients
in an $R$-bimodule $P$ is given by
\[
HH_i(R;P)
=\Tor_i^{R\otimes_k R^{\mathrm{op}}}(P,R).
\]

For an arbitrary number of factors, the
analogous construction computes multiple
Tor as ordinary Tor over $R^{\otimes_k s}$
with the diagonal module $R$.
We do not identify this construction with
any particular theory of higher Hochschild
homology.

For a smooth $k$-scheme $X$, the conormal bundle
of the diagonal
$\Delta_2\colon X\to X\times_k X$
is naturally isomorphic to $\Omega^1_{X/k}$.
In this case, the self-intersection formula
of Theorem~\ref{teo:global-excess} gives
\[
\begin{aligned}
&\Tor_i^{\mathcal O_{X\times_k X}}
(\mathcal O_{\Delta_2(X)},
 \mathcal O_{\Delta_2(X)})\\
&\qquad\cong
(\Delta_2)_*\Omega^i_{X/k},
\end{aligned}
\]
where
$\Omega^i_{X/k}=\bigwedge^i_{\mathcal O_X}\Omega^1_{X/k}$.
This recovers the description of the homology
sheaves underlying the
Hochschild--Kostant--Rosenberg theorem.
\end{observacao}

In the language of derived geometry, the
derived fibre product
\[
V_1\times_X^h\cdots\times_X^h V_s
\]
has structure sheaf given locally by the
derived tensor product
\[
\mathcal O_{V_1}
\Lt_{\mathcal O_X}\cdots
\Lt_{\mathcal O_X}\mathcal O_{V_s}.
\]
Its homotopy sheaves are the multiple Tor
sheaves, and its classical truncation is the
ordinary scheme-theoretic intersection
$V_1\cap\cdots\cap V_s$.

Associativity of the derived fibre product
retains the full derived structure of the
intermediate intersections. Replacing an
intermediate derived intersection by its
classical truncation may change the resulting
higher Tor sheaves.

If the immersions $V_j\to X$ are regular of
codimensions $c_j$, the derived intersection
has virtual dimension
\[
n-\sum_{j=1}^s c_j.
\]
This dimension can be negative even when
the ordinary scheme-theoretic intersection
is nonempty.

\subsection{Clean intersection: the excess bundle}

Let $X$ be smooth over a field, and let $V$ and $W$
be smooth closed subschemes such that
$Z=(V\cap W)_{\mathrm{red}}$ is smooth.
The intersection is \emph{clean} along $Z$ if
\[
T_Z=T_V|_Z\cap T_W|_Z
\]
inside $T_X|_Z$, where the equality is understood
fibrewise.
Equivalently, the scheme-theoretic intersection
$V\cap W$ is reduced, and hence smooth, along $Z$.

The usual \emph{excess bundle} is
\[
E=\frac{T_X|_Z}{T_V|_Z+T_W|_Z}.
\]
On each component on which the dimensions are
constant, its rank is
\[
\operatorname{rk}E
=\dim X-\dim V-\dim W+\dim Z
=\exc(Z).
\]

At the generic point of a clean intersection of
two subvarieties, one can choose a single regular
system of parameters adapted to both defining ideals.
This gives a direct computation of the corresponding
Tor modules.

\begin{proposicao}[Clean case: simultaneous local normal form]
\label{prop:limpo}
Let $(R,\m,\kappa)$ be a regular local ring of
dimension $n$, and let $I,J\subset R$ be proper
ideals such that $R/I$ and $R/J$ are regular
and $I+J=\m$.
Put
\[
c=\htp I,\qquad d=\htp J,\qquad p=c+d-n.
\]
Then $p\ge0$, and there is a regular system of
parameters of $R$ consisting of
\[
u_1,\dots,u_p,\quad
v_1,\dots,v_{c-p},\quad
w_1,\dots,w_{d-p},
\]
such that
\[
I=(u,v),\qquad J=(u,w).
\]
Moreover,
\[
\Tor_i^R(R/I,R/J)
\cong\bigwedge_\kappa^i\kappa^p
\qquad(i\ge0).
\]
Consequently,
\[
\chi^R(R/I,R/J)
=\sum_{i\ge0}(-1)^i\binom pi
=
\begin{cases}
1,&p=0,\\
0,&p>0.
\end{cases}
\]
\end{proposicao}

\begin{proof}
Write $\mathcal V=\m/\m^2$ for the cotangent space
of $R$, and let $\overline I$ and $\overline J$
denote the images of $I$ and $J$ in $\mathcal V$.

Since $R/I$ is regular, its cotangent space has
dimension $\dim R/I=n-c$. As this cotangent space
is naturally isomorphic to
$\mathcal V/\overline I$, we have
$\dim_\kappa\overline I=c$.
Similarly, $\dim_\kappa\overline J=d$.
The equality $I+J=\m$ gives
$\overline I+\overline J=\mathcal V$, and hence
\[
\dim_\kappa(\overline I\cap\overline J)
=c+d-n=p\ge0.
\]

Every element of $\overline I\cap\overline J$
can be represented by an element of $I\cap J$.
Indeed, suppose that $a\in I$ has class
$\overline a\in\overline J$.
We may write $a=b+t$, with $b\in J$ and
$t\in\m^2$.
Since $\m=I+J$, we have
\[
\m^2=\m I+\m J.
\]
Thus $t=i+j$, where $i\in\m I$ and $j\in\m J$.
It follows that
\[
a-i=b+j\in I\cap J.
\]
Since $i\in\m^2$, the class of $a-i$ in
$\mathcal V$ is still $\overline a$.

Choose elements $u_1,\dots,u_p\in I\cap J$
whose classes form a basis of
$\overline I\cap\overline J$.
Extend this basis to a basis of $\overline I$
by the classes of elements
$v_1,\dots,v_{c-p}\in I$, and to a basis of
$\overline J$ by the classes of elements
$w_1,\dots,w_{d-p}\in J$.

The classes of the resulting elements $u,v,w$
span $\mathcal V$, and their number is
\[
p+(c-p)+(d-p)=n.
\]
They therefore form a basis of $\mathcal V$,
so $u,v,w$ is a regular system of parameters
of $R$.

Consider the ideal $I'=(u,v)\subseteq I$.
Since $u,v$ form part of a regular system
of parameters, $R/I'$ is a regular local
domain of dimension $n-c$.
The natural surjection
\[
R/I'\longrightarrow R/I
\]
has prime kernel and both rings have the
same dimension.
A nonzero prime ideal in a finite-dimensional
Noetherian domain lowers the dimension of
the quotient. Consequently, $I/I'=0$,
and hence $I=(u,v)$.
The same argument gives $J=(u,w)$.

The Koszul complex $K_\bullet(u,v;R)$ is
a free resolution of $R/I$.
After tensoring with $R/J=R/(u,w)$,
we obtain
\[
\begin{aligned}
K_\bullet(u,v;R)\otimes_R R/J
\cong{}&
K_\bullet(u;R/J)\\
&\otimes_{R/J}K_\bullet(v;R/J).
\end{aligned}
\]
The elements $u_i$ act as zero on $R/J$,
so $K_\bullet(u;R/J)$ is the exterior
algebra on $(R/J)^p$, with zero differential.
On the other hand, the classes of the $v_j$
form a regular system of parameters of $R/J$.
Thus $K_\bullet(v;R/J)$ resolves
\[
R/(u,v,w)=\kappa.
\]
It follows that
\[
\Tor_i^R(R/I,R/J)
\cong\bigwedge_\kappa^i\kappa^p.
\]
The formula for the Euler characteristic is
now a consequence of the binomial identity.
\end{proof}

\begin{observacao}[Hypothesis in geometric terms]
Let $X$ be smooth over a field, and let $V,W$
be smooth closed subschemes meeting cleanly
along an irreducible component $Z$ of their
intersection.

Since the scheme-theoretic intersection is
reduced along $Z$, its local ring at the
generic point of $Z$ is a field.
Consequently, in the regular local ring
$R=\mathcal O_{X,Z}$, the defining ideals
$I,J$ of $V,W$ satisfy
\[
I+J=\m.
\]
The hypotheses of Proposition~\ref{prop:limpo}
are therefore satisfied, with
\[
p=\operatorname{rk}E=\exc(Z),
\]
where $E$ is the excess bundle.
\end{observacao}

The preceding computation gives a direct
geometric interpretation of Serre's vanishing
in the clean case.
At the generic point of $Z$, the Tor algebra
is an exterior algebra on a vector space of
dimension $p=\exc(Z)$.
Its Euler characteristic is therefore
$(1-1)^p$, which vanishes whenever $p>0$.

If $Z$ is a smooth component of a clean
scheme-theoretic intersection, Fulton's
excess intersection formula gives the refined
class
\[
c_p(E)\cap[Z]
\]
of dimension $\dim Z-p$
\cite[Theorem~6.3]{Ful}.
By contrast, Theorem~\ref{teo:excesso}
records the numerical contributions of the
components of maximal dimension through
the multiplicities $e_d$.
It does not recover the full refined
intersection class of Fulton.

The local computation extends to an arbitrary
number of regular quotients meeting at the
closed point. Its global counterpart, expressed
in terms of the conormal kernel, is given in
Theorem~\ref{teo:global-excess}.

\begin{proposicao}[$s$ regular quotients meeting at the closed point]
\label{prop:sfatores}
Let $(R,\m,\kappa)$ be a regular local ring
of dimension $n$, and let $I_1,\dots,I_s$
be proper ideals such that every $R/I_j$
is regular and
\[
I_1+\cdots+I_s=\m.
\]
Put
\[
c_j=\htp I_j,
\qquad
\varepsilon=\sum_{j=1}^s c_j-n.
\]
Then $\varepsilon\ge0$, and
\[
\Tor_i^R(R/I_1,\dots,R/I_s)
\cong\bigwedge_\kappa^i\kappa^\varepsilon
\qquad(i\ge0).
\]
In particular,
\[
\chi^R(R/I_1,\dots,R/I_s)
=
\begin{cases}
1,&\varepsilon=0,\\
0,&\varepsilon>0.
\end{cases}
\]
\end{proposicao}

\begin{proof}
As in the proof of Proposition~\ref{prop:limpo},
the image of $I_j$ in $\m/\m^2$ has dimension
$c_j$.
Choose a tuple $f_j$ of elements of $I_j$
whose classes form a basis of this image.
The entries of $f_j$ form part of a regular
system of parameters of $R$, so $R/(f_j)$
is a regular local domain of dimension $n-c_j$.

The natural surjection
\[
R/(f_j)\longrightarrow R/I_j
\]
is a surjection of domains of the same
dimension and is therefore an isomorphism.
Thus $I_j=(f_j)$, and $f_j$ is a regular
sequence.

Let $f$ be the concatenation of the tuples
$f_1,\dots,f_s$, and write
\[
C=\sum_{j=1}^s c_j.
\]
The total tensor product of the Koszul
resolutions of the modules $R/I_j$ is
$K_\bullet(f;R)$.
Since $(f)=\m$, the entries of $f$ generate
the cotangent space $\m/\m^2$.
In particular, $C\ge n$, so
$\varepsilon=C-n\ge0$.

Choose $n$ entries $x_1,\dots,x_n$ of $f$
whose classes form a basis of $\m/\m^2$.
They constitute a regular system of
parameters of $R$.
Every remaining entry $g$ of $f$ may
be written as
\[
g=\sum_{i=1}^n a_i x_i
\]
for suitable $a_i\in R$.
After reordering the entries of $f$,
subtract these linear combinations from
the remaining entries.
These operations constitute an invertible
change of the generating tuple and transform
$f$ into
\[
(x_1,\dots,x_n,0,\dots,0),
\]
with $\varepsilon$ zero entries.

The corresponding change of basis induces
an isomorphism of Koszul DG algebras
\[
K_\bullet(f;R)
\cong
K_\bullet(x;R)\otimes_R
\bigwedge_R^\bullet R^\varepsilon,
\]
where the exterior factor has zero
differential.

Since $K_\bullet(x;R)$ resolves $\kappa$,
taking homology gives
\[
\Tor_i^R(R/I_1,\dots,R/I_s)
\cong\bigwedge_\kappa^i\kappa^\varepsilon.
\]
The formula for the Euler characteristic
follows by taking the alternating sum
of the binomial coefficients
$\binom{\varepsilon}{i}$.
\end{proof}

For $s=2$, this recovers the Tor computation
of Proposition~\ref{prop:limpo}, which also
provides the simultaneous normal form
$I=(u,v)$ and $J=(u,w)$.

\begin{teorema}[Global excess algebra]
\label{teo:global-excess}
Let $X$ be a Noetherian scheme, and let
$V_j\hookrightarrow X$, $1\le j\le s$,
be regular closed immersions with ideal
sheaves $\mathcal I_j$.
Suppose that their scheme-theoretic intersection
\[
i\colon Z=V_1\cap\cdots\cap V_s
\hookrightarrow X,
\]
defined by $\mathcal I=\sum_j\mathcal I_j$,
is also a regular immersion.

Let $\mathcal K$ be the kernel of the
natural conormal map
\[
\bigoplus_{j=1}^s
(\mathcal I_j/\mathcal I_j^2)
\otimes_{\mathcal O_{V_j}}\mathcal O_Z
\longrightarrow
\mathcal I/\mathcal I^2.
\]
Then $\mathcal K$ is locally free on $Z$,
and there is a canonical isomorphism of
graded $\mathcal O_X$-algebras
\[
i_*\bigwedge_{\mathcal O_Z}^{\bullet}\mathcal K
\cong
\Tor^{\mathcal O_X}_{\bullet}
(\mathcal O_{V_1},\dots,\mathcal O_{V_s}).
\]
The multiplication on the right is induced by
the derived tensor product of the quotient
algebras.
\end{teorema}

\begin{proof}
The conormal map in the statement is surjective
because $\mathcal I=\sum_j\mathcal I_j$.
Since the immersions of the $V_j$ and of $Z$
are regular, its source and target are locally
free $\mathcal O_Z$-modules.
The kernel $\mathcal K$ is therefore locally
free on $Z$.

The quotient algebras $\mathcal O_{V_j}$
may be regarded as algebra objects in the
symmetric monoidal derived category of
$\mathcal O_X$-modules.
Their derived tensor product
\[
T=\mathcal O_{V_1}
\Lt_{\mathcal O_X}\cdots
\Lt_{\mathcal O_X}\mathcal O_{V_s}
\]
inherits a multiplication from the individual
multiplications and the symmetry of the
derived tensor product.
Consequently, its homology sheaves form a
graded-commutative algebra with degree-zero
part
\[
H_0(T)=i_*\mathcal O_Z.
\]

We describe this algebra locally.
Let $z\in Z$, and put
\[
\begin{gathered}
B=\mathcal O_{X,z},\qquad
J_j=\mathcal I_{j,z},\\
J=\sum_{j=1}^s J_j,\qquad A=B/J.
\end{gathered}
\]
Choose a regular generating sequence $f_j$
for each $J_j$, and let $f$ denote the
concatenation of these sequences, of length
$a$.

The augmented Koszul DG algebras
\[
K_\bullet(f_j;B)\longrightarrow B/J_j
\]
are bounded free resolutions whose
augmentations preserve multiplication.
Their tensor product is the Koszul DG algebra
$K_\bullet(f;B)$.
Its multiplication computes the intrinsic
product on
\[
\Tor_\bullet^B(B/J_1,\dots,B/J_s).
\]
In particular, the square of every
degree-one homology class is zero, since
the underlying graded Koszul algebra is
exterior on its degree-one free module.
This assertion remains valid in characteristic
two, where graded commutativity alone would
not imply it.

Let $\mathfrak m_B$ be the maximal ideal of
$B$, and write
\[
b=\dim_{B/\mathfrak m_B}J/\mathfrak m_BJ.
\]
Choose $b$ entries $g_1,\dots,g_b$ of $f$
whose classes form a basis of
$J/\mathfrak m_BJ$.
By Nakayama's lemma, these elements generate
$J$.

Since $Z\hookrightarrow X$ is a regular
immersion, the ideal $J$ is generated by
a regular sequence.
Any two minimal generating tuples of $J$
are related by an invertible matrix over
the local ring $B$.
It follows that $g=(g_1,\dots,g_b)$ is also
a regular sequence.

Reorder the entries of $f$ so that the
elements of $g$ occur first.
Express each remaining entry as a linear
combination of the $g_l$ and subtract
that combination.
The resulting invertible change of basis
in degree one induces an isomorphism of
DG algebras
\[
K_\bullet(f;B)
\cong
K_\bullet(g;B)\otimes_B
\bigwedge_B^\bullet B^{a-b},
\]
where the exterior factor has zero
differential.

Since $K_\bullet(g;B)$ resolves $A$,
we obtain an isomorphism of graded
$A$-algebras
\[
H_\bullet(K_\bullet(f;B))
\cong
\bigwedge_A^\bullet A^{a-b}.
\]
In particular, the homology is annihilated
by $J$ and is generated as an algebra by
its degree-one part.

Although the preceding normal form depends
on a choice of generators, its degree-one
part admits a canonical interpretation
in terms of the conormal map.

The stalk of the source of that map at $z$
identifies with
\[
\bigoplus_{j=1}^s J_j/JJ_j,
\]
since $J_j^2\subseteq JJ_j$.
The regular generating sequences $f_j$
give bases of these conormal modules over
$A$.

Write $f=(f_1,\dots,f_a)$ for the concatenated
tuple, temporarily indexing its individual
entries by a single index.
A degree-one Koszul cycle
$u=(u_1,\dots,u_a)$ satisfies
\[
\sum_{l=1}^a u_lf_l=0.
\]
Reducing its coefficients modulo $J$ gives
an element of the kernel of the conormal map
\[
\bigoplus_{j=1}^s J_j/JJ_j
\longrightarrow J/J^2.
\]
Every degree-one Koszul boundary has
coefficients in $J$.
Thus the coefficient construction induces
an $A$-linear map
\[
H_1(K_\bullet(f;B))
\longrightarrow
\ker\left(
\bigoplus_{j=1}^s J_j/JJ_j
\longrightarrow J/J^2
\right).
\]

To see that this map is an isomorphism,
identify the source of the conormal map
with $A^a$ using the bases determined
by the $f_j$, and identify its target
with $A^b$ using the basis determined by $g$.
The same invertible change of basis that
transforms the Koszul complex into its
normal form transforms the conormal map
into the projection
\[
A^b\oplus A^{a-b}\longrightarrow A^b.
\]
Its kernel is precisely the image of the
degree-one exterior factor in the Koszul
normal form.
Hence the displayed coefficient map is
an isomorphism.

We now check that this identification is
independent of the chosen regular
generating sequences.
Let $f'_j$ be another regular tuple
generating $J_j$.
There is an invertible coefficient matrix
$C=(c_{ml})$ over $B$ such that
\[
f'_{j,l}=\sum_m c_{ml}f_{j,m}.
\]
Sending the degree-one Koszul generator
$e'_l$ to $\sum_m c_{ml}e_m$ defines,
by taking exterior powers, an isomorphism
of augmented Koszul DG algebras
\[
K_\bullet(f'_j;B)
\longrightarrow K_\bullet(f_j;B).
\]
This isomorphism lifts the identity
of $B/J_j$.

Any two chain comparisons lifting that
identity are chain homotopic, so they induce
the same maps on the corresponding
derived tensor products and their homology.
Tensoring these comparisons over all the
factors also preserves multiplication.

Under the change from $f'_j$ to $f_j$,
the conormal bases transform by the same
matrix $C$ reduced modulo $J$.
The coefficient construction therefore
commutes with the comparison maps.
It is also compatible with restriction
to smaller open subsets.
Consequently, the local degree-one
identifications glue to a canonical
isomorphism
\[
\Tor_1^{\mathcal O_X}
(\mathcal O_{V_1},\dots,\mathcal O_{V_s})
\cong i_*\mathcal K.
\]

Finally, the multiplication on Tor is
intrinsic, and every local degree-one
section has square zero.
The universal property of the exterior
algebra therefore extends the inverse
of the degree-one identification to a
canonical morphism of graded
$\mathcal O_X$-algebras
\[
i_*\bigwedge_{\mathcal O_Z}^\bullet\mathcal K
\longrightarrow
\Tor_\bullet^{\mathcal O_X}
(\mathcal O_{V_1},\dots,\mathcal O_{V_s}).
\]
Away from $Z$, both sides vanish.
At every point of $Z$, the Koszul normal
form identifies this morphism with the
exterior-algebra isomorphism established
above.
It is therefore an isomorphism of
sheaves of graded algebras.
\end{proof}

\begin{observacao}
For two smooth subvarieties $V_1,V_2$ meeting
cleanly in a smooth scheme-theoretic
intersection $Z$, the bundle $\mathcal K$
of Theorem~\ref{teo:global-excess} is naturally
dual to the usual excess bundle.

Indeed, dualizing the conormal sequence
gives an exact sequence
\[
\begin{aligned}
0\longrightarrow N_{Z/X}
&\longrightarrow
N_{V_1/X}|_Z\oplus N_{V_2/X}|_Z\\
&\longrightarrow\mathcal K^\vee
\longrightarrow0.
\end{aligned}
\]
Using the tangent descriptions of the
normal bundles and the clean-intersection
condition, the cokernel identifies with
\[
\mathcal K^\vee
\cong
\frac{T_X|_Z}{T_{V_1}|_Z+T_{V_2}|_Z}
=E.
\]
Thus the homological excess intersection
formula involves the exterior powers of
the dual of the usual geometric excess
bundle.

For local complete intersection subvarieties
of a smooth complex variety whose
scheme-theoretic intersection is again a
local complete intersection, the exterior-power
description of multiple Tor sheaves is due
to Scala \cite[Theorem~3.7]{Scala}.
Finegan \cite[Theorem~3.3]{Finegan} gives a
different proof by comparison with a derived
self-intersection over an algebraically closed
field of characteristic zero.

Theorem~\ref{teo:global-excess} gives the
corresponding formula for regular closed
immersions in an arbitrary Noetherian
scheme, without requiring the ambient
scheme to be regular or to be defined
over a field.
It also makes explicit the canonical
graded-algebra structure on the multiple
Tor sheaves.

The theorem identifies the homology algebra
of the derived intersection.
It does not assert that the derived
structure sheaf is globally isomorphic
to its homology endowed with zero
differential.
For the classical excess intersection
formula and the separate question of
global formality, see \cite{Ful,ACH19}.
\end{observacao}

\begin{exemplo}[Regular immersions into a singular ambient scheme]
\label{ex:singular-ambient}
Let
\[
B=k[[u,v,w]]/(u^2)
\]
and consider the ideals
\[
J_1=(v),\qquad
J_2=(v,w),\qquad
J_3=(w).
\]
Although $B$ is not regular, the elements
$v,w$ form a regular sequence, and each
$J_j$ is generated by a regular sequence.
The same is true of their sum
\[
J=J_1+J_2+J_3=(v,w).
\]
Put
\[
A=B/J\cong k[[u]]/(u^2).
\]

The concatenated Koszul complex on the
tuple $(v,v,w,w)$ computes the multiple
Tor of the three quotient modules.
Subtracting the repeated entries gives
an isomorphism of DG algebras
\[
K_\bullet(v,v,w,w;B)
\cong
K_\bullet(v,w;B)\otimes_B
\bigwedge_B^\bullet B^2,
\]
where the exterior factor has zero
differential.
Since $K_\bullet(v,w;B)$ resolves $A$,
we obtain
\[
\Tor_\bullet^B(B/J_1,B/J_2,B/J_3)
\cong\bigwedge_A^\bullet A^2
\]
as graded $A$-algebras.

The two relations between the repeated
generators $v$ and $w$ give a basis of
the conormal kernel, in agreement with
Theorem~\ref{teo:global-excess}.
Both the ambient scheme and the
scheme-theoretic intersection are
nonreduced.
\end{exemplo}

\begin{exemplo}[Two planes in $\mathbb A^4$]
Let $x,y,z,w$ be coordinates on $\mathbb A^4_k$,
and consider the planes
\[
V=V(x,y),\qquad W=V(x,z).
\]
Their scheme-theoretic intersection is the
line
\[
Z=V(x,y,z),
\]
rather than an intersection of the
expected dimension zero.

The excess is one, and the conormal
kernel is a trivial line bundle on $Z$.
Thus Theorem~\ref{teo:global-excess}
gives
\[
\Tor_0^{\mathcal O_{\mathbb A^4_k}}
(\mathcal O_V,\mathcal O_W)
\cong\mathcal O_Z,
\]
\[
\Tor_1^{\mathcal O_{\mathbb A^4_k}}
(\mathcal O_V,\mathcal O_W)
\cong\mathcal O_Z,
\]
and all higher Tor sheaves vanish.

This recovers the computation of
Example~\ref{ex:excesso}, including the value
$\chi_1=1-1=0$ of the excess Euler
characteristic, after forgetting the internal
grading.
\end{exemplo}

\subsection{Examples}

\begin{exemplo}[Three lines in a plane]
\label{ex:motiv}
The three lines $V(x)$, $V(y)$ and $V(x+y)$
in $\mathbb A^2_k$ meet at the origin with
excess one.
Example~\ref{ex:retas} treats these lines over
$k[[x,y]]$; since completion is faithfully flat
and preserves finite-length modules and their
lengths, the same computation holds over
$k[x,y]_{(x,y)}$. Hence
$\Tor_0\cong\Tor_1\cong k$ and all higher Tor
modules vanish. Consequently, $\chi=1-1=0$,
whereas two distinct lines meet properly with
intersection multiplicity one.

Thus the ordinary scheme-theoretic
intersection remains a single reduced point,
but its contribution to the multiple Euler
characteristic is cancelled by the
degree-one Tor module.
\end{exemplo}

\begin{exemplo}[Three coordinate axes in $\mathbb A^3$]
\label{ex:eixos}
Let $R=k[x,y,z]_{(x,y,z)}$ and consider the
modules
\[
M_1=R/(y,z),\qquad
M_2=R/(x,z),\qquad
M_3=R/(x,y),
\]
corresponding to the three coordinate axes
in $\mathbb A^3_k$.
Their common intersection is the origin $Z$.
Since each axis has codimension two, we have
\[
\exc(Z)=2+2+2-3=3.
\]

Resolving $M_1$ by the Koszul complex
$K_\bullet(y,z;R)$ and tensoring with $M_2$,
we obtain $K_\bullet(y,z;S)$, where
\[
S=R/(x,z)\cong k[y]_{(y)}.
\]
The element $z$ acts as zero on $S$, while
$y$ is a nonzerodivisor on $S$.
Consequently, in $D(R)$,
\[
\begin{aligned}
M_1\Lt M_2
&\simeq K_\bullet(y;S)
\oplus K_\bullet(y;S)[1]\\
&\simeq k\oplus k[1].
\end{aligned}
\]

Similarly, the Koszul resolution of
$M_3=R/(x,y)$ gives
\[
k\Lt M_3\simeq K_\bullet(x,y;k),
\]
a complex with zero differentials.
It follows that
\[
k\Lt M_3
\simeq k\oplus k[1]^{\oplus2}\oplus k[2].
\]

By associativity of the derived tensor
product, we therefore obtain
\[
\begin{aligned}
M_1\Lt M_2\Lt M_3
&\simeq (k\oplus k[1])\Lt M_3\\
&\simeq k\oplus k[1]^{\oplus3}
\oplus k[2]^{\oplus3}\oplus k[3].
\end{aligned}
\]
In particular,
\[
\Tor_i^R(M_1,M_2,M_3)
\cong\bigwedge_k^i k^3
\qquad(i\ge0).
\]
The corresponding Poincaré polynomial is
\[
\begin{aligned}
\sum_{i\ge0}
\length_R\Tor_i^R(M_1,M_2,M_3)\,t^i
&=(1+t)(1+t)^2\\
&=(1+t)^3.
\end{aligned}
\]
Thus the nonzero Tor modules have lengths
$1,3,3,1$, and
\[
\chi^R(M_1,M_2,M_3)=1-3+3-1=0,
\]
in agreement with
Theorem~\ref{teo:serre}\textup{(A2)}.

The exponent three is precisely the excess
$\exc(Z)$.
These computations also follow from
Proposition~\ref{prop:sfatores}, since the
ideals $(y,z)$, $(x,z)$ and $(x,y)$ have
regular quotients and their sum is $\m$.
\end{exemplo}

\begin{exemplo}[Tangency]
\label{ex:tangencia}
Consider the curves
\[
V=V(y),\qquad W=V(y-x^2)
\]
in $\mathbb A^2_k$.
They meet properly at the origin $Z$,
so $\exc(Z)=0$.

Let $R=k[x,y]_{(x,y)}$.
The modules $R/(y)$ and $R/(y-x^2)$
are Cohen--Macaulay.
By Proposition~\ref{prop:geom}\textup{(a)},
their higher Tor modules vanish, and
\[
\begin{aligned}
i(Z;V,W)
&=\length_R R/(y,y-x^2)\\
&=\length_R R/(y,x^2)\\
&=2.
\end{aligned}
\]
This is the usual intersection
multiplicity of the two tangent curves.

Although the intersection is proper,
the two curves have the same tangent
line at the origin.
Thus vanishing of the higher Tor modules
does not imply geometric transversality.
\end{exemplo}

\begin{exemplo}[Numerical and refined self-intersection]
\label{ex:refined-line}
Let $L\subset\mathbb P^2_k$ be a line.
Since $L$ is a regular closed subscheme
of codimension one, its derived
self-intersection has Tor sheaves
\[
\Tor_i^{\mathcal O_{\mathbb P^2_k}}
(\mathcal O_L,\mathcal O_L)
\cong
\begin{cases}
\mathcal O_L,&i=0,\\
\mathcal O_L(-1),&i=1,\\
0,&i\ge2.
\end{cases}
\]
Here the degree-one Tor sheaf is the
conormal line bundle
\[
\mathcal I_L/\mathcal I_L^2
\cong\mathcal O_L(-1).
\]

Both nonzero Tor sheaves have generic
rank one on $L$.
More explicitly, at the generic point
$\eta$ of $L$, the local ring
\[
R=\mathcal O_{\mathbb P^2_k,\eta}
\]
is a discrete valuation ring, and
$\mathcal O_{L,\eta}=\kappa(L)$ is its
residue field.
Hence
\[
\Tor_i^R(\kappa(L),\kappa(L))
\cong
\begin{cases}
\kappa(L),&i=0,1,\\
0,&i\ge2.
\end{cases}
\]
The numerical intersection multiplicity
is therefore
\[
i(L;L,L)=1-1=0.
\]

By contrast, the refined self-intersection
class is
\[
c_1(N_{L/\mathbb P^2_k})\cap[L]
=c_1(\mathcal O_L(1))\cap[L],
\]
which has degree one in $\operatorname{CH}_0(L)$
by the self-intersection formula
\cite[Corollary~6.3]{Ful}.

This example shows that the numerical
intersection cycle does not, in general,
determine the refined intersection class.
\end{exemplo}

\section{Open questions}\label{sec:abertas}

The preceding results suggest several directions
for further investigation.
On the numerical side, the lower bound for proper
intersections has been established in equal and
unramified mixed characteristic, while the
tangent-cone criterion provides a sufficient
condition for equality in every characteristic.
On the homological side, the behaviour of
multiple Tor and multiple Ext raises questions
that cannot be answered solely in terms of
Euler characteristics.
The following problems arise naturally from
these results.

\begin{enumerate}

\item Does the lower bound of
Theorem~\ref{teo:lower-general} hold in
ramified mixed characteristic?
By Corollary~\ref{cor:quantitative-reduction},
it suffices to establish the two-factor
estimate for proper finite-length intersections
of prime cyclic modules over ramified regular
local rings.
This quantitative estimate is stronger than
strict positivity; see \cite{KSL24} for earlier
partial positivity results involving
Serre liftable modules.

\item For equidimensional factors forming a
proper finite-length intersection, does the
converse of the tangent-cone criterion in
Theorem~\ref{teo:tangent} remain valid in
mixed characteristic?
For two factors, this is the equality problem
in Skalit's conjecture
\cite[Conjecture~I]{Sk};
see also the partial results in
\cite[Theorems~C--E]{Sk}.

\item In equal characteristic, multiple Tor
satisfies rigidity by
\cite[Theorem~1.7(i)]{Cha07} and
\cite[Theorem~2.6(1)]{BCH};
see also Corollary~\ref{cor:tor-rigidity}.
The diagonal argument used to establish
rigidity relies on the existence of a
coefficient field.

To what extent do these results extend
to mixed characteristic?
More precisely, for a family of three
or more finite modules over a regular
local ring of mixed characteristic,
under what hypotheses does the vanishing
of one multiple Tor module imply the
vanishing of all subsequent ones?
Can one also deduce vanishing for the
corresponding Tor modules of subfamilies?

These questions are independent of the
Euler-characteristic conclusions of
Theorem~\ref{teo:serre}.
For two factors, ordinary Tor rigidity
holds over every regular local ring
by Lichtenbaum's theorem
\cite[Corollary~1]{Lic66}.

\item Find additional hypotheses on nonzero
finite coefficient modules $N$ of positive
dimension under which multiple Ext satisfies
rigidity properties analogous to those of
Theorem~\ref{teo:rigidez}.

The latter theorem establishes these properties
for finite-length coefficients in equal
characteristic, whereas
Example~\ref{ex:ext-rigidity}, with $N=R$,
shows that they do not extend to arbitrary
finite coefficient modules.

\item Theorem~\ref{teo:ext-extremes} determines
the first and last nonzero degrees of
multiple Ext with coefficients in the ring.
What can be said about the degrees lying
between these two extremes?
In particular, can the existence and size
of gaps among the nonzero Ext degrees be
related to the depths, dimensions and
supports of the multiple Tor modules?

\item Determine the homology of the
inclusion--exclusion complexes when no
Tor-independence hypothesis is imposed
on the family of ideals or on its proper
subfamilies.

The results of
\cite[Proposition~4.8 and Remark~4.9]{BCH}
give partial descriptions under
Tor-independence assumptions on subfamilies.
It would be interesting to understand
how the multiple Tor modules of the
various subfamilies contribute to the
homology of these complexes, and whether
their localized Euler characteristics
provide useful numerical information
about that homology.

\item\label{q:excesso}
The Euler cycle with fixed support introduced
in Proposition~\ref{prop:localcycle} records
the generic numerical multiplicities along
all minimal components, regardless of their
dimensions.
What additional information must be retained
to relate this cycle to refined intersection
classes in Chow groups?

In the setting of
Theorem~\ref{teo:global-excess}, one may
ask how the exterior-algebra description
of the multiple Tor sheaves, together with
the Chern classes of the excess bundle,
can be used to recover refined intersection
data.
Example~\ref{ex:refined-line} shows that
the numerical Euler cycle alone is
insufficient for this purpose.

\item Proposition~\ref{ex:identical-intermediate}
shows that isomorphic intermediate Tor modules
do not determine the Tor modules obtained
after adjoining the same further factor.
Which Postnikov extension classes of the
intermediate derived tensor product control
this difference?

More specifically, can these extension
classes be related explicitly to the higher
differentials in the associativity spectral
sequences?
It would also be useful to identify
hypotheses under which the relevant extension
classes, or their contributions after derived
tensoring with another factor, vanish.

\item Under what conditions is the derived
multiple intersection in
Theorem~\ref{teo:global-excess} globally formal?

The canonical exterior-algebra description
of its homology does not by itself identify
the derived structure sheaf with that
homology endowed with zero differential.
It would be interesting to relate the
obstructions to such a global identification
to the geometry of the regular immersions
and the conormal sequence.

Compare the multiple Tor formulas of
\cite{Scala,Finegan} and the formality
results for derived intersections in
\cite{ACH19}.

\item Can the Adams weight calculation used
in Theorem~\ref{teo:adams} be refined so as
to retain homological information beyond
the Euler characteristic?

In particular, it would be interesting to
investigate whether suitable filtrations
or categorical refinements of supported
perfect complexes can reflect the weight
decomposition at the level of the underlying
derived objects.
The Adams operations used in the present
paper are defined on supported $K$-groups,
rather than directly on individual Tor
modules.

\end{enumerate}

\section*{AI use statement}
During the preparation of this manuscript, the author used Claude (Anthropic) and ChatGPT (OpenAI) to assist with bibliographic research, manuscript organization, language editing, and the exploration of certain mathematical ideas.
The author independently evaluated all arguments, established and verified the results, and checked all references, taking full responsibility for the final content of the work.

\end{document}